\documentclass[smallextended,envcountsect]{svjour3}
\smartqed

\usepackage[T1]{fontenc}
\usepackage[utf8]{inputenc}
\usepackage{amsfonts,amscd,amssymb,amsmath}
\usepackage{array,mathtools,mathrsfs}
\usepackage{booktabs,longtable,multicol,multirow}
\usepackage{lscape,enumitem,microtype,comment,csquotes,etoolbox}
\usepackage{graphicx,expl3}
\usepackage{arydshln,xfrac}
\usepackage[normalem]{ulem}
\usepackage[linesnumbered,plain,lined]{algorithm2e}
\usepackage[numbers,sort&compress,square]{natbib}
\usepackage[hidelinks]{hyperref}
\usepackage{tikz,adjustbox,tcolorbox,framed,needspace}
\usetikzlibrary{shadings,arrows.meta,positioning,backgrounds}
\tcbuselibrary{listings,theorems,breakable,skins}
\usepackage{bm}

\DeclareMathSymbol{\Gamma}{\mathalpha}{operators}{"00}
\DeclareMathSymbol{\Delta}{\mathalpha}{operators}{"01}
\DeclareMathSymbol{\Theta}{\mathalpha}{operators}{"02}
\DeclareMathSymbol{\Lambda}{\mathalpha}{operators}{"03}
\DeclareMathSymbol{\Xi}{\mathalpha}{operators}{"04}
\DeclareMathSymbol{\Pi}{\mathalpha}{operators}{"05}
\DeclareMathSymbol{\Sigma}{\mathalpha}{operators}{"06}
\DeclareMathSymbol{\Upsilon}{\mathalpha}{operators}{"07}
\DeclareMathSymbol{\Phi}{\mathalpha}{operators}{"08}
\DeclareMathSymbol{\Psi}{\mathalpha}{operators}{"09}
\DeclareMathSymbol{\Omega}{\mathalpha}{operators}{"0A}

\newcommand{\mpSmallOperator}[1]{%
    \mathop{\mathchoice{\textstyle#1}{\textstyle#1}{\scriptstyle#1}{\scriptscriptstyle#1}}%
}
\providecommand{\smallsum}{\mpSmallOperator{\sum}\displaylimits}
\providecommand{\smallprod}{\mpSmallOperator{\prod}\displaylimits}
\providecommand{\smallint}{\mpSmallOperator{\int}\nolimits}

\spnewtheorem{assumption}{Assumption}{\bfseries}{\itshape}
\spnewtheorem{observation}{Observation}{\bfseries}{\itshape}
\spnewtheorem{condition}{Condition}{\bfseries}{\itshape}
\spnewtheorem{fact}{Fact}[section]{\bfseries}{\itshape}
\usepackage{cleveref}
\crefname{fact}{Fact}{Facts}
\crefname{observation}{Observation}{Observations}
\crefname{theorem}{Theorem}{Theorems}
\crefname{lemma}{Lemma}{Lemmas}
\crefname{definition}{Definition}{Definitions}
\crefname{assumption}{Assumption}{Assumptions}
\crefname{corollary}{Corollary}{Corollaries}
\crefname{equation}{Eq.}{Eqs.}
\crefname{remark}{Remark}{Remarks}
\crefname{example}{Example}{Examples}
\crefname{section}{\S}{Sections}
\crefformat{section}{\S#2#1#3}
\Crefformat{section}{\S#2#1#3}
\crefformat{subsection}{\S#2#1#3}
\Crefformat{subsection}{\S#2#1#3}
\crefformat{subsubsection}{\S#2#1#3}
\Crefformat{subsubsection}{\S#2#1#3}
\crefrangeformat{section}{\S#3#1#4--\S#5#2#6}
\Crefrangeformat{section}{\S#3#1#4--\S#5#2#6}
\crefrangeformat{subsection}{\S#3#1#4--\S#5#2#6}
\Crefrangeformat{subsection}{\S#3#1#4--\S#5#2#6}
\crefrangeformat{subsubsection}{\S#3#1#4--\S#5#2#6}
\Crefrangeformat{subsubsection}{\S#3#1#4--\S#5#2#6}
\crefmultiformat{section}{\S#2#1#3}{ and~\S#2#1#3}{, \S#2#1#3}{, and~\S#2#1#3}
\Crefmultiformat{section}{\S#2#1#3}{ and~\S#2#1#3}{, \S#2#1#3}{, and~\S#2#1#3}
\crefmultiformat{subsection}{\S#2#1#3}{ and~\S#2#1#3}{, \S#2#1#3}{, and~\S#2#1#3}
\Crefmultiformat{subsection}{\S#2#1#3}{ and~\S#2#1#3}{, \S#2#1#3}{, and~\S#2#1#3}
\crefmultiformat{subsubsection}{\S#2#1#3}{ and~\S#2#1#3}{, \S#2#1#3}{, and~\S#2#1#3}
\Crefmultiformat{subsubsection}{\S#2#1#3}{ and~\S#2#1#3}{, \S#2#1#3}{, and~\S#2#1#3}

\DeclareMathSymbol{\shortminus}{\mathbin}{AMSa}{"39}
\newcommand{\st}{\mathrm{s.t.}~}
\newcommand{\diag}{\mathrm{diag}}

\newcommand{\real}{\mathbb R}
\newcommand{\preal}{\mathbb R_{\scriptscriptstyle >0}}

\makeatletter
\DeclareRobustCommand{\intp}{\operatorname{int}\@ifnextchar\bgroup{\intp@argument}{}}
\newcommand{\intp@argument}[1]{(#1)}
\makeatother

\newcommand{\trace}{\mathrm{tr}}

\newcommand{\inv}{\mathrm{\shortminus1}}

\newcommand{\subf}{{\scriptscriptstyle F}}
\newcommand{\subl}{{\scriptscriptstyle L}}

\newcommand{\qaq}{~\quad\text{and}\quad~}

\newcommand{\argmin}[1]{\underset{#1}{\mathrm{argmin}}~}
\newcommand{\argmax}[1]{\underset{#1}{\mathrm{argmax}}~}

\newcommand{\diff}{\mathrm{d}}

\newcommand{\1}{\mathbf{1}}
\newcommand{\zero}{\mathbf{0}}

\newcommand{\inner}[2]{\langle #1,#2\rangle}

\newcommand{\IPAs}{\textsc{ipa}s}

\newcommand{\LHSCB}{\textsc{lhscb}}

\definecolor{rosemary}{RGB}{190,88,69}
\definecolor{stone}{RGB}{42,121,10}
\definecolor{deepblack}{RGB}{90,90,90}
\definecolor{rblue}{RGB}{213,231,248}
\definecolor{dblue}{RGB}{67,104,189}

\makeatletter
\def\@algocf@capt@plain{top}
\renewcommand{\algocf@makecaption@plain}[2]{\algocf@makecaption@ruled{#1}{#2}}
\makeatother
\definecolor{algobg}{RGB}{244,245,248}
\newenvironment{myalgo}[2][]{%
    \begin{figure}[!htbp]\centering
        \begin{tcolorbox}[colback=algobg,colframe=algobg,boxrule=0pt,arc=1mm,%
                left=4pt,right=4pt,top=3pt,bottom=3pt]%
            \RestyleAlgo{plain}
            \begin{algorithm}[H]%
                \caption{#2}\ifx\\#1\\\else\label{#1}\fi%
                }{%
            \end{algorithm}%
        \end{tcolorbox}%
    \end{figure}%
}
\makeatletter
\newif\ifeqalignlabel
\newenvironment{eqalign}[1]{%
    \setlength{\abovedisplayskip}{5pt}\setlength{\belowdisplayskip}{3pt}%
    \def\temp{#1}\def\tempempty{}%
    \ifx\temp\tempempty
        \eqalignlabelfalse
        \begin{equation*}\aligned[b]%
            \else
            \eqalignlabeltrue
            \equation\label{#1}\aligned[b]%
            \fi
            }{%
            \endaligned
            \ifeqalignlabel
            \endequation%
            \else
        \end{equation*}%
    \fi
    \ignorespacesafterend
}
\makeatother

\newenvironment{subalign}[1]
{\setlength{\abovedisplayskip}{5pt}\setlength{\belowdisplayskip}{3pt}\subequations\label{#1}\align}
{\endalign\endsubequations}
{]\endgroup}              %

\definecolor{deepblue}{RGB}{0,70,170}

\makeatletter
\newcommand{\myparagraph}{%
    \@startsection{paragraph}{4}{\z@}%
    {0.6ex \@plus 0.2ex \@minus 0.1ex}%
    {-0.2em}%
    {\normalfont\normalsize\bfseries}%
}
\makeatother

\definecolor{proofbg}{RGB}{247,248,250}
\tcbset{
    proofstyle/.style={breakable,enhanced jigsaw,colback=proofbg,colframe=proofbg,%
            boxrule=0pt,arc=0.5mm,left=4pt,right=4pt,top=3pt,bottom=3pt,%
            before skip=5pt,after skip=5pt},
}
\makeatletter
\newcommand{\myqed}{\hfill$\blacksquare$}
\newif\ifuseproofbg
\ifx\useproofbgpref\undefined\useproofbgfalse\else\useproofbgpref\fi
\ifuseproofbg
    \newenvironment{proofbgshade}{%
        \MakeFramed{%
            \advance\hsize-\width
            \FrameRestore
            \predisplaypenalty=0
            \postdisplaypenalty=0
        }%
    }{\endMakeFramed}
    \newenvironment{myproof}[1][Proof]{%
        \begin{proofbgshade}%
            \noindent\textit{#1.}~\ignorespaces%
            }{\myqed%
        \end{proofbgshade}}
    \newenvironment{myproofwt}[1][Proof]{%
        \begin{proofbgshade}%
            \myparagraph{#1}\ignorespaces%
            }{\myqed%
        \end{proofbgshade}}
\else
    \newenvironment{myproof}[1][Proof]{%

        \noindent\textit{#1.}~\ignorespaces%
    }{\myqed%

        \aftergroup\@afterindentfalse\aftergroup\@afterheading}
    \newenvironment{myproofwt}[1][Proof]{%
        \myparagraph{#1}\ignorespaces%
    }{\myqed%

        \aftergroup\@afterindentfalse\aftergroup\@afterheading}
\fi
\makeatother

\let\oldequation\equation
\let\endoldequation\endequation
\renewenvironment{equation}
{\setlength{\abovedisplayskip}{5pt}\setlength{\belowdisplayskip}{3pt}\oldequation}
{\endoldequation}

\everydisplay{\setlength{\abovedisplayskip}{5pt}\setlength{\belowdisplayskip}{3pt}}

\makeatletter
\newcommand\NoIndentNext{\@afterindentfalse\@afterheading}
\makeatother
\newcommand{\NoIndentAfter}[1]{\AfterEndEnvironment{#1}{\NoIndentNext}}
\forcsvlist{\NoIndentAfter}{theorem,fact,myproof,lemma,proposition,corollary,definition,remark,proof,condition,assumption,example,myalgo}
\allowdisplaybreaks

\makeatletter
\def\thm@space@setup{%
    \thm@preskip=0.3\baselineskip
    \thm@postskip=\thm@preskip
}
\makeatother

\ExplSyntaxOn
\clist_map_inline:nn {a,b,c,d,e,f,g,h,i,j,k,l,m,n,o,p,q,r,s,t,u,v,w,x,y,z}
{
    \cs_set:cpn {#1} {\mathbf{#1}}
    \cs_set:cpn {tl#1} {\mathbf{\tilde{#1}}}
}
\cs_set_eq:NN \tilc \tlc
\ExplSyntaxOff

\ExplSyntaxOn
\clist_map_inline:nn {A,B,C,D,E,F,G,H,I,J,K,L,M,N,O,P,Q,R,S,T,U,V,W,X,Y,Z}
{
    \cs_set:cpn {c#1} {\mathcal{#1}}
    \cs_set:cpn {bb#1} {\mathbb{#1}}
    \cs_set:cpn {vb#1} {\vmathbb{#1}}
    \cs_set:cpn {vvb#1} {\vvmathbb{#1}}
    \cs_set:cpn {b#1} {\mathbf{#1}}
    \cs_set:cpn {r#1} {\mathscr{#1}}
}
\ExplSyntaxOff

\ExplSyntaxOn
\clist_map_inline:nn {alpha,Beta,beta,Gamma,gamma,Delta,delta,Epsilon,epsilon,Zeta,zeta,Theta,theta,Iota,iota,Kappa,kappa,Lambda,lambda,Mu,mu,Nu,nu,Xi,xi,Omicron,omicron,Pi,pi,Rho,rho,Sigma,sigma,Tau,tau,Upsilon,upsilon,Phi,phi,Chi,chi,Psi,psi,Omega,omega}
{
    \cs_set:cpn {b#1} {\boldsymbol{\use:c{#1}}}
}
\ExplSyntaxOff

\makeatother

\usepackage[a4paper,textwidth=145mm,textheight=204mm,centering]{geometry}

\hypersetup{
    colorlinks,
    pdftitle={Interior-point algorithms for Lindahl equilibria with private and public goods},
    pdfauthor={Chuwen Zhang, Xiaohong Chen, Yinyu Ye},
    linkcolor={dblue},
    citecolor={rosemary},
    urlcolor={rosemary}
}
\setlist[itemize]{leftmargin=*,label=$\bullet$}
\setlist[enumerate]{label=$(\arabic*)$,leftmargin=*}

\makeatletter
\renewcommand{\@biblabel}[1]{#1.}
\renewcommand{\remark}{\@spthm{remark}{\remarkname}{\bfseries}{\itshape}}
\makeatother
\usepackage{etoc}
\etocstandardlines
\etocsettocstyle{\section*{\contentsname}\small}{}

\renewcommand{\squareforqed}{\ensuremath{\blacksquare}}
\renewenvironment{myproof}[1][Proof]
{%

    \addvspace{7pt plus 2pt minus 4pt}\noindent\textit{#1}\enspace\ignorespaces}
{\myqed%

    \addvspace{7pt plus 2pt minus 4pt}}

\SetAlFnt{\small}
\allowdisplaybreaks[4]

\title{Interior-point algorithms for approximating Lindahl equilibria\\with private and public goods}
\titlerunning{Interior-point algorithms for approximating Lindahl equilibria}
\author{Chuwen Zhang \and Xiaohong Chen \and Yinyu Ye}
\authorrunning{Zhang et al.}
\institute{
    Chuwen Zhang \at
    School of Information Management and Engineering, Shanghai University of Finance and Economics, China \\
    \email{chuwzhang@gmail.com}
    \and
    Xiaohong Chen \at
    Cowles Foundation for Research in Economics, Department of Economics, Yale University, USA \\
    \email{xiaohong.chen@yale.edu}
    \and
    Yinyu Ye \at
    Department of Management Science and Engineering, Stanford University (Emeritus), USA \\
    Antai College of Economics and Management, Shanghai Jiao Tong University \\
    \email{yyye@stanford.edu}
}
\date{\today}

\begin{document}
\maketitle
\begin{abstract}
Due to the rapid development of artificial intelligence, there has been a surge of interest in computing efficient resource allocation in the presence of public goods. This paper presents novel convex optimization approaches for approximating Lindahl equilibria in economies containing both private and public goods.
We show that two interior-point algorithms can be used to construct approximate equilibria from their outputs with complexity guarantees. Each step of either algorithm can be decomposed into a planner's and the agents' operations: the planner uses information collected from the agents to update common economic states, after which the agents update their own. The first algorithm is a new dual regularized Newton algorithm that only updates the price system, whose iteration complexity depends on economic primitives such as the substitution elasticity and variation of the Slutsky matrix. The second one uses the conic representation of the preferences and applies existing primal-dual interior-point algorithms to the linear conic formulation of the Lindahl equilibrium problem. We show that the first algorithm, taking advantage of the economic structure, can sometimes provide an improvement over the second one when the number of agents grows large.

\space
\end{abstract}

\etocdepthtag.toc{main}
\etocsettocdepth{subsection}
\etocsettagdepth{appendix}{none}
\tableofcontents

\section{Introduction}\label{sec.intro}

Many of the goods that drive economic activity today have both a private and a public side.
This mixture is omnipresent in the recent development of artificial intelligence (AI).
For example, a large language model benefits all of its users, whether it is privately owned or released as open-source software.
While the trained model is non-rival among users with access to it, the capability each user draws from it depends on the tokens that user consumes \citep{bergemannEconomicsLargeLanguage2025}.
Moreover, training the next generation of a model occupies the same computational resources as serving the inference requests of its users.
This two-sided nature of AI, and of similar technologies, motivates the question studied in this paper:
\emph{How can we compute an efficient allocation of resources in an economy involving both private and public goods?}

It is well known that Pareto-optimal allocation can be achieved through Arrow-Debreu competitive equilibrium \citep{arrowExistenceEquilibriumCompetitive1954} in a market economy with goods that are privately consumed by the agents.
Such an equilibrium consists of the optimal allocation for each agent and its supporting market price for each good, where the allocation matches the agents' self-interested consumption at the market price. Hence, no player can unilaterally improve their allocations without making at least one other player worse off.
Extensive research has examined the computational complexity of finding the equilibrium; see for example \cite{jainPolynomialTimeAlgorithm2007,chenSettlingComplexityArrowDebreu2009,vaziraniMarketEquilibriumSeparable2011,gargStronglyPolynomialAlgorithm2023} and many others.

A well-studied special case of the Arrow-Debreu equilibrium is the Fisher model, in which each agent holds a fixed share of the aggregate wealth rather than arbitrary private ownership. If the preferences are homothetic over the goods (the term will be made precise in the next section), finding the optimal allocation reduces to a convex optimization problem, which subsequently proved to be tractable via both combinatorial methods and interior-point algorithms \citep{devanurMarketEquilibriumPrimaldual2008,yePathArrowDebreu2008}. In the primal space, the optimal allocation maximizes a social objective \citep{eisenbergConsensusSubjectiveProbabilities1959}, namely, the weighted Nash social welfare.
This welfare criterion yields a proportionally fair allocation \citep{varianEquityEnvyEfficiency1974,kellyChargingRateControl1997}.
In the dual space, equilibrium prices minimize a convex function, which may serve as a Lyapunov function for governing price adjustment processes \citep{birnbaumDistributedAlgorithmsGradient2011,gaoFirstorderMethodsLargescale2020,chenAcceleratedPriceAdjustment2025}.

In the presence of public goods, however, the machinery developed for private economies can cause inefficiency if such goods are erroneously treated as private ones \citep{samuelsonPureTheoryPublic1954,samuelsonAspectsPublicExpenditure1958}.
This is because the purchase of one agent benefits the others as well, an externality that results in underprovision of public goods.
A way to circumvent this difficulty is to impose personalized prices over the public ones, the Lindahl taxes \citep{lindahlJustTaxationPositive1958}.
The economic state therein consists of the private consumption of each agent, the level of public provision, and an extended price system carrying both the market price for the private goods and the Lindahl taxes personalized for each agent.
The associated equilibrium concept, the Lindahl equilibrium, has since been recognized by economists \citep{samuelsonAspectsPublicExpenditure1958,foleyLindahlsSolutionCore1970,robertsLindahlSolutionEconomies1974} as the natural extension of Arrow-Debreu competitive equilibrium.

For economies with pure public goods, recent work has established convex duality results for the Lindahl equilibrium under fixed wealth and homothetic preferences \citep{kroerComputingLindahlEquilibrium2025,taoFisherMeetsLindahl2026}. The general notion of Lindahl equilibrium, however, accommodates both private and public goods, and even \emph{impure} goods \citep{foleyLindahlsSolutionCore1970,milleronTheoryValuePublic1972,cherchyeCollectiveModelHousehold2007}. Designing optimal resource allocations in such contexts requires balancing public provision against private consumption delicately. To the best of our knowleadge, even leaving aside the incentive and implementation issues \citep{grovesExistenceEfficientIncentive1980,walkerSimpleIncentiveCompatible1981,tianImplementationLindahlCorrespondence1989},
the hardness of computing a Lindahl equilibrium involving both public and priviate goods remains unsolved.

\subsection{Challenges and our Contributions}
This paper aims to develop a unified framework for approximating a Lindahl equilibrium in a general economy with both private and public goods, allowing conic constraints to model production and supply-side dependency \citep{foleyLindahlsSolutionCore1970,milleronTheoryValuePublic1972}.
Because of the known algorithmic difficulty of computing an equilibrium under price-dependent wealth \cite{chenSettlingComplexityArrowDebreu2009,papadimitriouImpossibilityTheoremPriceadjustment2010}, we focus on a mixed economy with fixed wealth in this work. While approximate a market equilibrium has been studied in pure private \cite{codenottiComputationMarketEquilibria2007,yePathArrowDebreu2008} and pure public economies \cite{kroerComputingLindahlEquilibrium2025}, due to the supply-side dependency of private and public goods, no approximate notion has been thoroughly discussed for such a general setting.
\subsubsection{Convex formulation for Lindahl equilibrium}

We first present the Lindahl equilibrium model under general homothetic preferences.
The equilibrium achieves efficiency on both the consumption and production sides. In particular, no feasible reallocation can improve the welfare of any agent without reducing that of another agent or increasing public expenditure. Next, we show that the equilibrium can be reformulated into a convex optimization problem, in which the objective function represents a social objective of the planner to balance the welfare of the agents against the cost of public good provision.
A primal-dual solution of it forms an equilibrium allocation and its supporting price system.
Hence, our results extend the convex formulations for private-only economies, including the Eisenberg-Gale convex program \citep{eisenbergConsensusSubjectiveProbabilities1959}, and the models with economies of scale in production \citep{jainMarketEquilibriaHomothetic2005}, as well as the convex programs for pure public-good allocations \citep{kroerComputingLindahlEquilibrium2025,taoFisherMeetsLindahl2026}.

\subsubsection{Analysis of homothetic preferences}
We present a conjugate duality theory for homothetic preferences to facilitate the computational analysis of a Lindahl equilibrium with both public and private goods. Our analysis extends the recent work \citep{zhangSecondorderTatonnementDecentralized2025} for additive utilities to more general preferences. We discuss two separate cases:
\begin{enumerate}
    \item For single-valued demand, we show that Lipschitz-type conditions are closely related to boundedness and variation of the Allen-Uzawa elasticity \citep{allenMathematicalAnalysisEconomists1938,uzawaProductionFunctionsConstant1962}. In addition, we derive a stronger curvature bound, also known as the barrier-compatible condition \citep{nesterovLecturesConvexOptimization2018}, which is related to the variation of elasticity measured through the Slutsky matrix.
          These conditions hold after scaling by the price system.
    \item For general homothetic demand, we introduce a conic model to describe the level sets of the utility function, capable of handling non-smooth demand correspondences, such as those from homogeneous piecewise linear utilities arising from revealed preference theory \citep{afriatConstructionUtilityFunctions1967,varianNonparametricApproachDemand1982}.
\end{enumerate}
As a consequence, the convex program for a Lindahl equilibrium with public and private goods is either a nonlinear optimization problem with \emph{scaled} smoothness and conic constraints, or can be reformulated into a linear conic program over non-symmetric cones.

\subsubsection{Interior-point algorithms for approximating Lindahl equilibrium}
We solve these problems by developing interior-point algorithms (\IPAs).
For case $(1)$, we propose a dual regularized Newton algorithm for single-valued demand that only updates the price system, which is a path-following algorithm utilizing quadratic regularization in the Newton steps \citep{mishchenkoRegularizedNewtonMethod2023,doikovGradientRegularizationNewton2024,jiangNonconvexityUniversalTrustregion2025}.
Under a scaled Lipschitz condition, the worst-case number of Newton steps is $\cO(\tfrac{1}{\sqrt{\epsilon}})$.
Under the stronger curvature bound, the complexity reduces to $\cO(\log(\tfrac1\epsilon))$.
For case $(2)$, assuming that each preference cone admits a logarithmically homogeneous self-concordant barrier ($\LHSCB$) function, we can apply existing primal-dual interior-point algorithms (e.g., \cite{skajaaHomogeneousInteriorpointAlgorithm2015,pappInteriorpointAlgorithmsFull2025}) to the linear conic formulation with a complexity of $\cO(\log\tfrac{1}{\epsilon})$. We demonstrate the pros and cons of the two approaches when agents have constant elasticity of substitution (CES) utility functions. Compared to the more ``standard'' primal-dual algorithm, the dual regularized Newton algorithm has a smaller dependence on the number of agents $m$.

The key challenge is to recover from the output of the \IPAs{} an approximate Lindahl equilibrium with explicit bounds on each agent's budget imbalance and relative utility shortfall, as well as on the planner's excess cost. To do so, we connect approximate Lindahl equilibria to a specific approximate Karush-Kuhn-Tucker (KKT) point under conic constraints. Our construction is motivated from \citep{haeserOptimalityConditionComplexity2019,heNewtoncgBasedBarrier2023,dvurechenskyHessianBarrierAlgorithms2024}. For the primal-dual algorithm, we can easily achieve so from the primal-dual solution when complementarity gap becomes sufficiently small. For the dual regularized Newton algorithm, as we only work in the dual space, we utilize the price system and the information for the proximity measure to recover approximate equilibrium allocation.

Computationally, both algorithms require solving Newton systems.
Indeed, if an economy has $n$ goods and $m$ agents, it takes $\Theta(mn)$ variables to encode the Lindahl equilibrium, so that factorizing the system needs $\cO(m^3)$ arithmetic operations \citep{yePathArrowDebreu2008,potraWeightedComplementarityProblemsa2012}.
Motivated by the ideas in stochastic programming \cite{zhaoLogbarrierMethodBenders2001,berkelaarPrimaldualDecompositionAlgorithm2005}, we can leverage the block structure of the problem: each step of either algorithm can be decomposed into distributed updates by the agents followed by a collective one by a planner.
This reduces to $\cO(m)$ arithmetic operations, matching the second-order price adjustment process \citep{zhangSecondorderTatonnementDecentralized2025}, and improves previous primal-dual interior-point algorithms for the pure private economy \citep{yePathArrowDebreu2008,potraWeightedComplementarityProblemsa2012}. Hence, both algorithms can be implemented just like a group of collaborating AI agents.

\subsection{Related work}\label{sec.related.work}

Our work closely connects to the literature on convex optimization formulations for private-only or public-only economies.
For economies with private goods only, \citet{eisenbergConsensusSubjectiveProbabilities1959} characterize linear Fisher equilibria through a convex program maximizing the weighted Nash social welfare.
\citet{jainEisenbergGaleMarkets2010} formalize the broader class of Eisenberg-Gale markets, whose equilibria are captured by convex programs with budget-weighted logarithmic utility objectives, and develop strongly polynomial combinatorial methods for several subclasses.
Production of the goods is incorporated into the convex-programming approach in \cite{jainMarketEquilibriaHomothetic2005} using the concept of trading cones to model simultaneous consumption at differentiated prices.

For economies with public goods only, \citet{kroerComputingLindahlEquilibrium2025} develop convex formulations and methods for linear utilities, with and without funding caps.
\citet{brandtCoordinatingCharitableDonations2025} characterize equilibrium charitable donations under Leontief preferences; see also \cite{brandtOptimalBudgetAggregation2025} for the study of related public-budget aggregation questions.
\citet{taoFisherMeetsLindahl2026} establish a duality between pure-public Lindahl markets and pure-private Fisher markets. In a concluding remark, they asked whether an economy with both private and public goods can be reduced to an equivalent Fisher market. Hence, our work complements these previous results by providing a unified convex optimization formulation for a more general setting.

Our results echo the work of \citet{eisenbergAggregationUtilityFunctions1961}, which certifies that the market demand function can be integrable just like a single agent's demand under homotheticity of the preferences, which was not guaranteed by concavity alone \citep{sonnenscheinWalrasIdentityContinuity1973}.
Furthermore, the Lipschitz properties under scale metric for demand functions were first studied in the second-order price adjustment methods \cite{zhangSecondorderTatonnementDecentralized2025} for private-only economies with additive homogenous utility functions.
Compared to the classical results in \cite{eisenbergAggregationUtilityFunctions1961}, our development is simpler by utilizing Fenchel-Legendre conjugate functions, while providing a clean connection to concepts for substitution elasticities and does not require additivity of utility as in \cite{zhangSecondorderTatonnementDecentralized2025}.
As a byproduct, we also provide an example of the barrier-compatible condition \citep{nesterovLecturesConvexOptimization2018}. The characterization through Slutsky matrix is new.
Following the same spirit, the conic model developed here applies uniformly to homothetic preferences, including those with nonsmooth or set-valued demand.
In particular, we show that linear utilities yields polyhedral preference cones, connecting this approach with earlier interior-point and weighted-complementarity formulations for linear Fisher markets \citep{yePathArrowDebreu2008,potraWeightedComplementarityProblemsa2012}.

The dual regularized Newton algorithm is loosely motivated from \cite{zhangSecondorderTatonnementDecentralized2025,mishchenkoRegularizedNewtonMethod2023,doikovGradientRegularizationNewton2024,jiangNonconvexityUniversalTrustregion2025}. The novel ingredient here is the usage of the proximity metric as the size of regularization, which may have separate interests for other applications.
Barrier-type methods are also considered in \cite{haeserOptimalityConditionComplexity2019,dvurechenskyHessianBarrierAlgorithms2024,heNewtoncgBasedBarrier2023} for nonconvex optimization problems over cones.

\subsection{Organization and notations}

\myparagraph{Organization.}
The rest of this paper is organized as follows.
In \S\ref{sec.preliminaries}, we set up the general economy with private and public goods, define the Lindahl equilibrium under homothetic preferences, derive the associated social objective optimization problems, and illustrate them on several production models.
In \S\ref{sec.demand.homothetic}, we develop the individual-level duality and present the analyses for single-valued demand (\S\ref{sec.demand.homothetic.smoothness}), and the conic model of preferences that covers general demand correspondences (\S\ref{sec.correspondence.preference.cone}).
Building on the first approach, we present in \S\ref{sec.method0} the dual regularized Newton algorithm, together with its convergence analysis and the efficient computation of the Newton systems.
Building on the second, we present in \S\ref{sec.interior.point.method.conic} the primal-dual algorithm for the conic model of preferences.
We compare in \S\ref{sec.comparison.ces} the two approaches for CES utility. Section \ref{sec.conclusion} concludes the paper.

\myparagraph{Notations.}
Denote $\bbN,\bbR$ {as the sets of natural and real numbers}, respectively.
For a real number $a\in \real$, we let $[a]_+ = \max\{a, 0\}$ be the non-negative part of $a$.
For any $n$-dimensional vector $\s = [s_1; ...; s_n] \in \real^n$, $[\s]^p$ denotes the element-wise powers: $[\s]^p = [(s_1)^p; ...; (s_n)^p].$
We use its capital letter to denote the corresponding diagonal matrix; that is, $\bS=\diag(\s)$ and $\bS_i=\diag(\s_i)$.
The operator norm for some operator $\bA: \real^n \to \real^n$ is denoted by $\|\bA\| := \sup_{\|\p\|\le 1} \|\bA\p\|_*$, $\|\cdot\|_*$ being the dual norm. If $\bA$ is self-adjoint, $\lambda_{\min}(\bA),\lambda_{\max}(\bA)$ refer to its minimum and maximum eigenvalues. If further $\bA$ is {positive definite}, $\|\p\|_\bA = \sqrt{\inner{\p}{\bA\p}}$ refers to its {induced norm} and $\|\p\|^*_{\bA} = \sqrt{\inner{\p}{\bA^\inv\p}}$ to its dual norm.
For two functions $g: \bbE_1 \to \bbE_2$ and $f: \bbE_2 \to \bbE_3$, we denote by $f\circ g: \bbE_1 \to \bbE_3$ the composition of $f$ and $g$, i.e., $f\circ g(x) = f(g(x))$.
For a $p$-th order differentiable function $f$, let $\nabla^p f(\cdot)[\h_1, ..., \h_p]$ be the $p$-th order directional differential along $(\h_1, ..., \h_p)$. If all the directions are identical, we write $\nabla^p f(\cdot)[\h]^{\otimes p}$ for simplicity.

\space
\section{Lindahl equilibrium under homothetic preferences}\label{sec.preliminaries}

We now offer a formal definition of an economy with both private and public goods and of the Lindahl \begingroup equilibrium\endgroup, where we specialize it to the case where agents' incomes are fixed and their preferences are homothetic. Then, we show that the Lindahl equilibrium can be characterized as the solution to a convex optimization problem.

\subsection{Lindahl equilibrium}\label{sec.lindahl.preliminaries}
Consider an economy with $m$ agents and $n$ divisible goods.
Every agent $i\in[m]$ has a preference relation $\succeq_i$ over all $j \in [n]$ goods. With no loss of generality, we let the first $n-d$ goods be private, and each agent $i \in [m]$ may consume $s_{ij}$ units of each private good $j \in F = \{1, ..., n-d\}$.
In comparison, the last $d$ goods are public, and each $j\in L = \{n-d+1, ..., n\}$ has a common provision $y_j\in\real_+$ available for everyone.\footnote{The symbols $F$ and $L$ are mnemonics for Fisher and Lindahl, respectively.  }
Thus, the allocation of private and public goods for agent $i$ is summarized by a vector $\x_i = [\s_i; \y]\in \real_+^n$.
Each unit of private consumption of $j$ costs $\pi_j$, and each unit of public consumption of $j$ costs a personalized (Lindahl) price $t_{ij}$.
Consequently, the payment for $\x_i$ includes a bill for the private goods $\inner{\bpi}{\s_i}$ and the lump-sum tax $\inner{\t_i}{\y}$, which is used to finance the public good. We make the following assumption.
\begin{assumption}\label{asm.regular.preferences}
    Each agent $i\in[m]$ satisfies the following conditions:
    \begin{itemize}
        \item The agent has a Walrasian budget with fixed income $w_i>0$:
              \begin{eqalign}{}
                  \cB_i(\p_i):=\left\{\x_i\in\real_+^n:\inner{\p_i}{\x_i}\le w_i\right\}.
              \end{eqalign}
        \item The preference $\succeq_i$ is continuous, locally nonsatiated, convex, weakly monotone, and homothetic; that is, for $\x_i,\x_i'\in\real_+^n$, we have
              \begin{eqalign}{}
                  \x_i\ge\x_i'&\Longrightarrow\x_i\succeq_i\x_i',\qquad\forall\x_i,\x_i'\in\real_+^n,\\
                  \x_i\succeq_i\x_i'&\Longrightarrow\alpha\x_i\succeq_i\alpha\x_i',\qquad\forall\alpha>0.
              \end{eqalign}
    \end{itemize}
\end{assumption}
For simplicity, we normalize the total initial supply of each private good to one unit and the marginal cost of each public good to one.
Furthermore, we assume that in the production sector there is a single planner (e.g., the government or a public-service provider), or an equivalent one that aggregates the producers properly.
The planner may utilize the residual of the private goods (i.e., $\1-\smallsum_{i\in[m]}\s_i$) as inputs for public-good production.
Thus, we say that an allocation $\z=(\s_1,\ldots,\s_m,\y)$ is feasible with respect to the \emph{production cone} $\cC$ that represents all technologically feasible production plans:
\begin{eqalign}{}
    \left[\r(\z); \y\right] \in \cC, \quad \text{where} \quad \r(\z) = \1 - \smallsum_{i\in[m]}\s_i.
\end{eqalign}
In the sequel, we make the following assumption.
\begin{assumption}\label{asm.production.technology}
    The production cone $\cC\subseteq\real^n$ satisfies the following conditions:
    \begin{enumerate}
        \item The set $\cC$ is a \emph{proper cone} in $\real^n$, i.e., it is convex, closed, pointed, and full-dimensional.
        \item There exists strictly positive production plans:
              \begin{eqalign}{eq.production.strict.feasibility}
                  \intp{\cC}\cap\left(\real^{n-d}\times\preal^d\right)\ne\emptyset.
              \end{eqalign}
        \item Without public or extra private inputs, private goods cannot be generated freely:
              \begin{eqalign}{eq.production.no.free.output}
                  \cC\cap\left(-\real_+^{n-d}\times\{\zero\}\right)=\{\zero\}.
              \end{eqalign}
    \end{enumerate}
\end{assumption}
The assumption above ensures that the allocation plan can only be provided in a consistent way.
By \eqref{eq.production.strict.feasibility}, it is possible to provide public goods simultaneously. While \eqref{eq.production.no.free.output} rules out the possibility of providing unlimited private goods. Indeed, if it does not hold, there exists some $[-\a;\zero]\in\cC, \a\in\real_+^{n-d}$ such that $\beta [-\a;\zero]\in\cC$ for any $\beta>0$, which means we can produce arbitrarily large amounts of private goods.

To finance the public-good production, the planner bears any ``after-tax'' debt -- any remaining monetary shortfall apart from the personalized tax payments from the agents. Specifically, given a price system $\q = (\bpi, \t_1, ..., \t_m)$, such a fiscal shortfall (per unit) reads,
\begin{eqalign}{}
    \u(\q) = \1-\smallsum_{i\in[m]}\t_i,
\end{eqalign}
which can be seen as the residual of prices for public goods.
The ideal economic state, the Lindahl equilibrium, is defined as follows.
\begin{definition}[Lindahl equilibrium]\label{def.lindahl.equilibrium}
    Suppose that \Cref{asm.regular.preferences,asm.production.technology} hold. A Lindahl equilibrium is a pair of allocation $\z^*=(\s_1^*,\ldots,\s_m^*,\y^*)$ and nonnegative price system $\q^*=(\bpi^*,\t_1^*,\ldots,\t_m^*)$ satisfying the following conditions:
    \begin{enumerate}
        \item For each $i\in[m]$, the allocation is $\succeq_i$-maximizing over its budget set:
              \begin{eqalign}{eq.lindahl.preference.support}
                  [\s_i^*;\y^*]&\in\cB_i([\bpi^*;\t_i^*]),\\
                  [\s_i^*;\y^*]&\succeq_i[\s_i;\y],\qquad\forall[\s_i;\y]\in\cB_i([\bpi^*;\t_i^*]).
              \end{eqalign}
        \item The allocation is feasible, $[\r(\z^*);\y^*] \in \cC$, and is cost-minimizing: $\forall [\r;\y]\in\cC$,
              \begin{eqalign}{eq.lindahl.production.support}
                  \inner{\bpi^*}{\r(\z^*)}+\inner{\u(\q^*)}{\y^*}\le\inner{\bpi^*}{\r}+\inner{\u(\q^*)}{\y}.
              \end{eqalign}
    \end{enumerate}
\end{definition}
The definition above is adapted from \cite[\S 4]{foleyLindahlsSolutionCore1970}, which allows endowments of private goods and price-dependent wealth.
Condition \eqref{eq.lindahl.preference.support} implies that any bundle strictly preferred to $[\s_i^*;\y^*]$ costs more.
To be precise, our notation of the production set $\cC$ is slightly different from the convention in microeconomics (e.g., \cite{starrGeneralEquilibriumTheory1997}), in which any negative coordinates are usually regarded as inputs of the production sector and the positives as outputs.
We will see in later sections that our definition preserves certain ``symmetry'' in the convex optimization framework (cf. \Cref{sec.examples}).
Similar to \cite{foleyLindahlsSolutionCore1970,robertsLindahlSolutionEconomies1974} and many others, condition \eqref{eq.lindahl.production.support} is termed cost-minimizing because it solves the following problem for the planner given the price system $\q^*$:
\begin{equation}\label{eq.production.conic.problem}
    [\r(\z^*);\y^*]\in\argmin{[\r;\y]\in\cC}\left\{\inner{\bpi^*}{\r}+\inner{\u(\q^*)}{\y}\right\}.
\end{equation}
Thus, at the equilibrium, the net value of unused private goods (i.e., inefficiency of the private goods) and the ``after-tax'' debt of public goods are minimized. For the same reason, we have the following equivalent characterization of Lindahl equilibrium involving the dual cone $\cC_*$ in the space of prices.
\begin{theorem}\label{thm.lindahl.characterization}
    An allocation $\z^*=(\s_1^*,\ldots,\s_m^*,\y^*)$ and a price system $\q^*=(\bpi^*,\t_1^*,\ldots,\t_m^*)$ form a Lindahl equilibrium if and only if
    \begin{subalign}{eq.lindahl.equilibrium}
        \forall i\in[m], &\quad [\s_i^*;\y^*] \;\textrm{satisfies}\; \begingroup\eqref{eq.lindahl.preference.support}\endgroup, \\
        \label{eq.lindahl.complementarity}\cC&\ni[\r(\z^*);\y^*]\perp[\bpi^*;\u(\q^*)]\in\cC_*,
    \end{subalign}
    where $\cC_*$ is the dual cone of $\cC$, defined by
    \begin{eqalign}{}
        \cC_*:=\left\{[\bpi; \u]\in\real^n:\inner{\bpi}{\r}+\inner{\u}{\y}\ge0,\quad\forall[\r;\y]\in\cC\right\}.
    \end{eqalign}
\end{theorem}
The proof is immediate as \eqref{eq.lindahl.complementarity} follows from the interpretation \eqref{eq.production.conic.problem}. Generally, it is impossible to obtain an exact Lindahl equilibrium in finite time.
For a numerical scheme, we consider the following notion of approximate Lindahl equilibrium.
\begin{definition}[Approximate Lindahl equilibrium]\label{def.method0.approximate.equilibrium}
    Let $\z=(\s_1,\ldots,\s_m,\y)$ and $\q=(\bpi,\t_1,\ldots,\t_m)$ be nonnegative allocation and price vectors, and let $\epsilon_1,\epsilon_2\ge0$.
    The pair $(\z,\q)$ is an $(\epsilon_1,\epsilon_2)$-approximate Lindahl equilibrium if
    \begin{eqalign}{}
        \forall i\in[m],\qquad \left|\inner{\p_i}{\x_i}-w_i\right|&\le\epsilon_1, \quad (1-\epsilon_2)u_i(\x')\le u_i(\x_i)\quad\forall\x'\in\cB_i(\p_i),\\
        &[\1-\smallsum_{i\in[m]}\s_i;\y]\in\cC,\qquad [\bpi;\1-\smallsum_{i\in[m]}\t_i]\in\cC_*,\\
        &\inner{\1-\smallsum_{i\in[m]}\s_i}{\bpi}+\inner{\y}{\1-\smallsum_{i\in[m]}\t_i}\le\epsilon_2.
    \end{eqalign}
\end{definition}
Here $\x_i=[\s_i;\y]$ and $\p_i=[\bpi;\t_i]$ share the same public provision and private-good market prices across agents.
The first two conditions bound absolute budget error by $\epsilon_1$ and relative utility shortfall by $\epsilon_2$.
The last two conditions require exact feasibility, while allowing a small deviation in the complementarity -- the planner's cost.

\subsection{Homothetic preference and demand correspondence}\label{sec.individual.demand}

In general, Lindahl equilibrium can be defined under the Arrow-Debreu framework \citep{arrowExistenceEquilibriumCompetitive1954}, where price-dependent endowments and private ownerships are allowed \cite{milleronTheoryValuePublic1972,robertsLindahlSolutionEconomies1974,mooreGeneralEquilibriumWelfare2007}.
To our interest here, we focus on homothetic preferences with incomes that are exogeneous to prices, in which case there is an individual-level duality between the allocation and price. Recall the allocation and set of prices for some $i\in[m]$,
\begin{eqalign}{}
    \x_i:=[\s_i;\y]\in\real_+^n,\qquad\p_i:=[\bpi;\t_i]\in\real_+^n.
\end{eqalign}
At equilibrium, the allocation $\x_i$ must be affordable and $\succeq_i$-maximizing over its budget set.
Under homothetic preferences, the following fact is well-known (see, for example, \cite{mas-colellMicroeconomicTheory1995,chambersRevealedPreferenceTheory2016}).
\begin{fact}\label{fact.homogeneous.utility}
    Under \Cref{asm.regular.preferences}, each preference relation $\succeq_i$ admits a utility representation $u_i:\real_+^n\mapsto\real_+$ that is continuous, concave, nondecreasing, and homogeneous of degree one.
\end{fact}
Thus, given a price $\p_i$, any $\succeq_i$-maximizing allocation is an instance of the Walrasian demand
\begin{eqalign}{}
    \x_i(\p_i):=\argmax{\x_i\in\cB_i(\p_i)}~u_i(\x_i),
\end{eqalign}
which may be set-valued. By \Cref{asm.regular.preferences}, the demand exhausts its budget: $\inner{\p_i}{\bar\x_i}=w_i$ for any $\bar \x_i \in \x_i(\p_i)$.
Motivated by \cite{zhangSecondorderTatonnementDecentralized2025}, we consider the negative logarithmic utility:
\begin{eqalign}{}
    v_i(\x_i):=\begin{cases}-\log u_i(\x_i),&u_i(\x_i)>0,\\+\infty,&u_i(\x_i)=0.\end{cases}
\end{eqalign}
\begingroup
We extend $v_i$ by $+\infty$ outside $\real_+^n$ and take its subdifferential in the ambient space $\real^n$.
\endgroup
It is a simple matter to see that each function $v_i$ is proper, convex, and logarithmically homogeneous: for every $\alpha>0$, $v_i(\alpha\x_i)=v_i(\x_i)-\log\alpha$. We also introduce the Fenchel-Legendre conjugate function defined in the dual space (price space):
\begin{equation}\label{eq.def.conjugate}
    v_{i,*}(\p_i):=\sup_{\x_i\in\real_+^n}\left\{-v_i(\x_i)-\inner{\p_i}{\x_i}\right\},
\end{equation}
which is also convex and logarithmically homogeneous (see \citet{nesterovSelfscaledBarriersInteriorpoint1997}).
Because of homotheticity, the demand correspondence (constrained by the budget) can be equivalently characterized by the subdifferential of the Fenchel-Legendre conjugate function.
\begin{lemma}\label{lem.individual.conjugacy}
    For each $i\in[m]$ and any $\p_i\in\real_+^n$, the budget is fully utilized at the demand correspondence
    \begin{eqalign}{}
        \inner{\p_i}{\bar \x_i}=w_i,\qquad\forall\bar\x_i\in\x_i(\p_i).
    \end{eqalign}
    The demand has the equivalent characterizations
    \begin{eqalign}{eq.full.conjugate.demand}
        \x_i(\p_i)&
        =\argmin{\x_i\in\cB_i(\p_i)}v_i(\x_i)=\argmin{\x_i\in\real_+^n}\Big\{w_iv_i(\x_i)+\inner{\p_i}{\x_i}\Big\}.
    \end{eqalign}
    Furthermore, the following results hold:
    \begin{eqalign}{eq.full.conjugate.minimum}
        {\inf_{\x_i\in\real_+^n}}\Big\{w_iv_i(\x_i)+\inner{\p_i}{\x_i}\Big\}&=-w_i\left(v_{i,*}(\p_i)-\log\tfrac1{w_i}\right),
    \end{eqalign}
    and for any $\bar\x_i\in\x_i(\p_i)$,
    \begin{eqalign}{eq.individual.conjugacy}
        v_i(\bar\x_i)+v_{i,*}\left(\tfrac1{w_i}\p_i\right)=-1,\quad -\tfrac1{w_i}\p_i\in\partial v_i(\bar\x_i),\quad \partial v_{i,*}\left(\tfrac1{w_i}\p_i\right)=-\x_i(\p_i).
    \end{eqalign}
\end{lemma}
We will find the facts \eqref{eq.full.conjugate.demand}-\eqref{eq.individual.conjugacy} useful; e.g., the condition for demand correspondence is equivalent to
\begin{eqalign}{}
    \zero\in \partial v_i(\x_i)+\tfrac{1}{w_i}\p_i,\quad i\in[m].
\end{eqalign}
We later extend it to define perturbed demand.
For homothetic preferences, it is useful to introduce the expenditure shares. Consider a pair of price and the demand $(\p_i, \bar\x_i)$ for agent $i$, we are interested in the following set that represents the percentage of the total expenditure on each good,
\begin{eqalign}{}
    \bgamma_i(\p_i):= \left.\left\{\tfrac{\bP\bar\x_i}{w_i} ~\right|~\bar\x_i \in \x_i(\p_i)\right\}.
\end{eqalign}
We show that this quantity is related to the Hicksian expenditure function.
\begin{lemma}\label{lem.individual.expenditure.share}
    For each $i\in[m]$, define the logarithmic transformation of unit-expenditure function
    \begin{equation}\label{eq.individual.log.unit.expenditure}
        e_i(\p_i):=\log\left({\inf_{\x_i\in\real_+^n}}\Big\{\inner{\p_i}{\x_i}:u_i(\x_i)\ge1\Big\}\right).
    \end{equation}
    Then, the function $e_i$ is concave\footnote{At boundary prices, the infimum need not be attained, and we use the convention $\log 0=-\infty$.}.
    Besides, the following holds
    \begin{subalign}{eq.individual.expenditure.first.order}
        \label{eq.individual.expenditure.conjugate}
        v_{i,*}(\p_i)&=-1-e_i(\p_i),\\
        \label{eq.individual.expenditure.share.subgradient}
        \bgamma_i(\p_i)&=-\bP_i\,\partial(-e_i)(\p_i) \subseteq \Delta_n{,\qquad\p_i\in\preal^n},
    \end{subalign}
    where $\Delta_n$ is the $n$-dimensional simplex.
\end{lemma}
If further $e_i$ is continuously differentiable, we see $\bgamma_i(\p_i)=\nabla_{\log\p_i}e_i(\p_i)$; it measure the marginal changes in the prices under the the logarithmic scale.
Now we have shown that there is a certain notion of duality for each agent.
Further properties for homothetic preferences will be reported in \Cref{sec.demand.homothetic}.
For the moment, let us come back to the Lindahl equilibrium at the aggregate level.
By the facts here, we next show that \eqref{eq.lindahl.equilibrium} can be reformulated as a convex optimization problem.
We then give examples of $\cC$ and relate this formulation to competitive equilibrium with private goods \citep{devanurMarketEquilibriumPrimaldual2008,yePathArrowDebreu2008} and to Lindahl equilibrium with public goods \citep{fainCoreParticipatoryBudgeting2016}.

\subsection{Social optimization problems and approximation of Lindahl equilibrium}

Motivated by \Cref{lem.individual.conjugacy}, consider the following social objective function of the allocation $\z = (\s_1,\ldots,\s_m,\y)$, in the same spirit as the Eisenberg-Gale aggregation of preferences \citep{eisenbergConsensusSubjectiveProbabilities1959}:
\begin{eqalign}{eq.primal.objective}
    \varphi(\z)&:=\inner{\1}{\y}+\smallsum_{i\in[m]}w_iv_i(\x_i)\\
    &=\inner{\1}{\y}-\log\left(\smallprod_{i\in[m]}u_i(\x_i)^{w_i}\right),
\end{eqalign}
the latter term of which is the logarithm of the weighted Nash social welfare (we reverse the sign for convenience).
Thus, for efficiency purposes, a planner who balance the public expenditure and the Nash welfare must solve the following Primal Social Optimization (\textsc{pso}) problem:
\begin{equation*}\label{eq.primal.problem}
    \tag{\textsc{pso}}
    \begin{aligned}
        \min_{\z\in\cZ} ~ & \varphi(\z)
    \end{aligned}
\end{equation*}
where $\cZ$ is the set of all feasible allocations:
\begin{eqalign}{}
    \cZ&:=\left\{\z=(\s_1,\ldots,\s_m,\y):\y\in\real_+^d,~\forall i\in[m],\s_i\in\real_+^{n-d}, ~\left[\1-\smallsum_{i\in[m]}\s_i;\y\right]\in\cC\right\}.
\end{eqalign}
\begin{lemma}\label{lem.primal.feasibility.attainment}
    Under \Cref{asm.production.technology,asm.regular.preferences}, the following hold:
    \begin{enumerate}
        \item\label{item.primal.slater} Problem \eqref{eq.primal.problem} satisfies Slater's condition.
        \item\label{item.primal.sublevel} The objective $\varphi$ is bounded below on $\cZ$ and has compact sublevel sets:
              \begin{eqalign}{}
                  \inf_{\z\in\cZ}\varphi(\z)&>-\infty, \qaq\left\{\z\in\cZ:\varphi(\z)\le\alpha\right\}&\text{ is compact},\qquad\forall\alpha\in\real.
              \end{eqalign}
    \end{enumerate}
    Consequently, \eqref{eq.primal.problem} attains a finite optimal value.
\end{lemma}
\begin{theorem}\label{thm.primal.equilibrium}
    Under \Cref{asm.production.technology,asm.regular.preferences}, an allocation-price pair $(\z,\q)$ is a Lindahl equilibrium if and only if $\z$ solves \eqref{eq.primal.problem}, in which $[\bpi;\u(\q)]$ is an optimal dual multiplier to the conic constraint, and $-\tfrac1{w_i}\p_i\in\partial v_i(\x_i)$ for every $i\in[m]$.
\end{theorem}
As we assume $\cC$ is a cone, using \Cref{lem.individual.conjugacy}, there is a dual social objective of $\q = (\bpi,\t_1,\ldots,\t_m)$ in price space:
\begin{eqalign}{eq.price.objective}
    \varphi_*(\q)&:=\inner{\1}{\bpi}+\smallsum_{i\in[m]}w_iv_{i,*}\left(\tfrac1{w_i}\p_i\right).
\end{eqalign}
In price space, we also have the Dual Social Optimization (\textsc{dso}) problem:
\begin{equation*}\label{eq.price.problem}
    \tag{\textsc{dso}}
    \begin{aligned}
        \min_{\q\in\cD} & ~\varphi_*(\q)
    \end{aligned}
\end{equation*}
where $\cD$ is the set of all feasible prices:
\begin{eqalign}{}
    \cD&:=\left\{\q=(\bpi,\t_1,\ldots,\t_m):\bpi\in\real_+^{n-d},~\forall i\in[m],\t_i\in\real_+^d,~\left[\bpi; \1 - \smallsum_{i\in[m]}\t_i\right]\in\cC_*\right\}.
\end{eqalign}
We have the following in lemma parallel to \Cref{lem.primal.feasibility.attainment}.
\begin{lemma}\label{lem.dual.strict.feasibility}
    Under \Cref{asm.production.technology,asm.regular.preferences}, problem \eqref{eq.price.problem} satisfies Slater's condition.
\end{lemma}
\begin{corollary}\label{thm.primal.dual.value}
    \begingroup
    Under \Cref{asm.production.technology,asm.regular.preferences}, problem \eqref{eq.price.problem} attains a finite optimal value equal to the negative of the optimal value of \eqref{eq.primal.problem}.
    \endgroup
\end{corollary}
While obtaining a Lindahl equilibrium is a matter of solving a convex optimization problem, it is still early to call such a task easy.

\subsection{Examples of the production set}\label{sec.examples}
Now we consider some specific examples of interest in the literature.

\subsubsection{Independent private and public production}\label{sec.example.independent}
Consider the case $\cC$ is a product cone, i.e., the nonnegative orthant,
\begin{eqalign}{}
    \cC:=\real_+^{n-d}\times\real_+^d.
\end{eqalign}
Thus, the production set is self-scaled \citep{nesterovSelfscaledBarriersInteriorpoint1997,gulerBarrierFunctionsInterior1996}, $\cC_*=\cC$, and the complementarity condition \Cref{eq.lindahl.complementarity} becomes
\begin{eqalign}{}
    \real_+^n&\ni\begin{bmatrix}\1-\smallsum_{i\in[m]}\s_i^*\\ \y^*\end{bmatrix}\perp\begin{bmatrix}\bpi^*\\ \1 - \smallsum_{i\in[m]}\t_i^*\end{bmatrix}\in\real_+^n.
\end{eqalign}
So we may provide as much public good $\y$ as needed while keeping the private consumption $\sum_{i\in[m]}\s_i$ below one unit; the private and public production are independent on the supply side.
The above example unifies many existing results on the computation of Lindahl equilibrium.
Suppose all goods are private, so that $d=0$ and $\x_i=\s_i$ for every $i\in[m]$.
We arrive at the standard Walrasian equilibrium in a private-goods economy.
If every preference relation $\succeq_i$ is also homothetic, the primal optimization problem reduces to
\begin{eqalign}{}
    \max ~& \log\left(\smallprod_{i\in[m]}\left(u_i(\s_i)\right)^{w_i}\right)\\
    \st~ & \1-\sum_{i\in[m]}\s_i \in \real_+^{n},\quad \s_i\in\real_+^n,\ i\in[m].
\end{eqalign}
This recovers the Eisenberg-Gale program \citep{eisenbergConsensusSubjectiveProbabilities1959}; the dual problem gives the potential function considered in \cite{zhangSecondorderTatonnementDecentralized2025} without Lindahl prices:
\begin{eqalign}{}
    \min_{\bpi\in\real_+^{n}} ~& \inner{\1}{\bpi}+\sum_{i\in[m]}w_iv_{i,*}\left(\tfrac1{w_i}\bpi\right).
\end{eqalign}
On the other hand, if the economy only contains public goods, i.e., $d=n$, our results generalize the convex program presented in \cite{fainCoreParticipatoryBudgeting2016}. There exist alternative convex programs that can be used to solve the same problem if the utility functions are linear \citep{shmyrevAlgorithmFindingEquilibrium2009,kroerComputingLindahlEquilibrium2025,taoFisherMeetsLindahl2026}.

\subsubsection{Production with fixed technology}\label{sec.example.fixed.technology}
Let us consider the case where there might be a tradeoff between provision of public and private goods; e.g., the public good must be produced from private goods using a fixed technology (e.g., \citet{mas-colellMicroeconomicTheory1995}).
Formally, let the technology be presented as a nonnegative matrix $\bC\in\real_+^{(n-d)\times d}$ so that the production set is given by
\begin{eqalign}{}
    \cC:=\left\{[\r;\y]\in\real^{n-d}\times\real_+^d:\r-\bC\y\ge\zero\right\}.
\end{eqalign}
For the allocation $\z=(\s_1,\ldots,\s_m,\y)$, the membership $[\r(\z);\y]\in\cC$ is equivalent to
\begin{eqalign}{}
    \sum_{i\in[m]}\s_i+\bC\y\le\1.
\end{eqalign}
Let us write the dual cone. Note that
\begin{eqalign}{}
    [\bpi;\u]\in\cC_*&\Longleftrightarrow\inf_{[\r;\y]\in\cC}\left\{\inner{\bpi}{\r}+\inner{\u}{\y}\right\}\ge0.
\end{eqalign}
By noting $\inner{\bpi}{\r}+\inner{\u}{\y}=\inner{\bpi}{\r-\bC\y}+\inner{\bC^\top\bpi+\u}{\y}$, we have
\begin{eqalign}{}
    \cC_*=\left\{[\bpi;\u]\in\real^n:\bpi\ge\zero,\ \bC^\top\bpi+\u\ge\zero\right\}.
\end{eqalign}
Therefore the complementarity condition for Lindahl equilibrium is given by
\begin{eqalign}{}
    \real_+^{n-d} \ni \bpi^*\perp\left(\1-\smallsum_{i\in[m]}\s_i^*-\bC\y^*\right) \in \real_+^{n-d},\qquad \real_+^d \ni \y^*\perp\left(\1 + \bC^\top\bpi^*-\smallsum_{i\in[m]}\t_i^*\right) \in \real_+^d.
\end{eqalign}
Compared to the independent case, more tax payments are needed to compensate for public provision, as providing public goods also incurs the opportunity cost of the private inputs $\bC\y^*$, valued at the market price $\bpi^*$.

\subsubsection{Impure goods}\label{sec.example.impure.goods}
In reality, a good can often be both private and public. We call good $j \in [n]$ \emph{impure} if its consumption has both individually consumed and commonly provided components.
For example, consider an AI service where each user consumes inference tokens individually, while the trained model is shared by all users with access to it.
For model $j$, let $s_{ij}$ denote the computational resources used to serve user $i$'s tokens and measure the common provision $y_j$ in units of the same resource used for training.
Thus, the intersection of private goods $F$ and public goods $L$ is non-empty,
\begin{eqalign}{}
    F\cup L&=[n],\qquad F\cap L\ne\emptyset.
\end{eqalign}
If there is one unit of this resource available for this model, this falls into the category of fixed technology, i.e.,
\begin{eqalign}{}
    \y&\le \r=\1-\smallsum_{i\in[m]}\s_i.
\end{eqalign}
But still, the consumption $[\s_i; \y]$ will be separately charged; the budget is as before $\cB_i = \left\{\x_i:\inner{\bpi}{\s_i}+\inner{\t_i}{\y}\le w_i\right\}.$
Thus, the equilibrium condition remains
\begin{eqalign}{}
    \cC&\ni[\r;\y]\perp[\bpi;\u]\in\cC_*.
\end{eqalign}
If $y_j^*>0$, this condition gives $\sum_{i\in[m]}t_{ij}^*=1+\pi_j^*$, so the users' Lindahl prices cover both the unit cost of public provision and the value of the resources forgone for inference.
Consequently, the equilibrium characterization and the optimization problems remain unchanged except for a slightly different commodity space in the dimension of $|F|+|L|$ (previously, it was $n$). Note that except for AI applications, the impure goods are common \citep{browningEfficientIntraHouseholdAllocations1998,cherchyeCollectiveModelHousehold2007}. Empirically, it is sometimes very hard to tell whether a good is impure or not from the data that records the consumption.
\space

\section{Demand under homothetic preferences}\label{sec.demand.homothetic}
To analyze the efficiency of computing a Lindahl equilibrium, we need to impose further meaningful restrictions on the market.
As the social objective \eqref{eq.primal.objective} aggregates agents' preferences, we continue the investigation of demand correspondence following \Cref{sec.individual.demand}.
In \Cref{sec.demand.homothetic.smoothness}, we consider the case where the demand correspondence is single-valued and is smooth under a scaled metric.
Now, we provide examples of demand correspondences.
In \Cref{ex.substitution.elasticity} we could see \Cref{asm.individual.primal.scaled.regularity} is true if a certain notion of elasticity is bounded and has a bounded variation.
In \Cref{sec.correspondence.preference.cone}, we treat general demand correspondences by leveraging the conic structure of homothetic preferences.
Next, we show how to construct a conic model for utilities arising from Afriat-Varian rationalization \Cref{ex.plc.homothetic}.
In the following, we shall suppress the index $i$ for the sake of notations.

\subsection{Single-valued demand and smoothness under a scaled metric}\label{sec.demand.homothetic.smoothness}
We begin with the case where the demand correspondence $\x(\cdot)$ is single-valued. We require additional differentiability of the conjugate function $v_*$ as stated below.
\begin{assumption}[Differentiability in the price space]\label{asm.utility.regular}
    The conjugate function $v_*(\p)$ is three times continuously differentiable on $\preal^n$.
\end{assumption}
The above assumption is equivalent to say that the demand is twice continuously differentiable in the price space. If so, by \Cref{lem.individual.conjugacy} the demand becomes the gradient of $v_*$:
\begin{eqalign}{eq.individual.conjugacy.repeated}
    \nabla v_*(\p)=-\tfrac1w\x(\p).
\end{eqalign}
Let \emph{scaled} Hessian of $v_*$ and the Hessian of $e$ in the logarithmic prices be defined as follows
\begin{equation}\label{eq.individual.scaled.hessians}
    \bB_{v_*}:=\bP\nabla^2v_*(\p)\bP,
    \quad
    \bG :=\nabla_{\log\p}^2e.
\end{equation}
We have the following result.
\begin{lemma}\label{lem.individual.dual.curvature}
    Suppose \Cref{asm.regular.preferences,asm.utility.regular} hold.
    For any $\p\in\preal^n$, it holds that
    \begin{eqalign}{eq.individual.expenditure.hessian}
        \bG=\nabla_{\log\p}\bgamma=\bGamma-\bB_{v_*},\quad \bB_{v_*}\1=\bgamma.
    \end{eqalign}
\end{lemma}
If in addition $v$ is twice differentiable at some $\x(\p)$, then we also have $\nabla v(\x(\p))=-\tfrac1w\p$.
We may also define a \emph{scaled} Hessian in the primal space similar to $\bB_{v_*}$.
The following lemma reveals a certain symmetry between the primal and dual Hessians.
\begin{lemma}\label{lem.individual.primal.dual.curvature}
    Suppose \Cref{asm.regular.preferences,asm.utility.regular} hold.
    Let $\bB_v:=\bX\nabla^2v(\x)\bX$.
    If $\p\in\preal^n$ and $\x(\p)\in\preal^n$, and in addition $v$ is twice continuously differentiable in a neighborhood of $\x(\p)$, the following identity hold:
    \begin{eqalign}{eq.individual.utility.share.simplex}
        \bB_v\1&=\bgamma.
    \end{eqalign}
    Furthermore,
    \begin{subalign}{eq.individual.primal.dual.curvature}
        \label{eq.individual.primal.dual.hessian}
        \nabla^2v_*&=\frac{1}{w^2}\left(\nabla^2v\right)^\inv,
        &
        \nabla^2v&=\frac{1}{w^2}\left(\nabla^2v_*\right)^\inv,\\
        \label{eq.individual.primal.dual.scaled.hessian}
        \bB_{v_*}&=\bGamma\bB_v^\inv\bGamma,
        &
        \bB_v&=\bGamma\bB_{v_*}^\inv\bGamma.
    \end{subalign}
\end{lemma}

\begin{remark}\label{ex.individual.primal.dual.differentiability}
    In general, differentiability of either $v$ or $v_*$ does not imply differentiability of the other.
    For example, consider the Leontief utility in two goods:
    \begin{eqalign}{}
        u(\x)&:=\min\{x_1,x_2\},\qquad v(\x)=\max\{-\log x_1,-\log x_2\}.
    \end{eqalign}
    For $\p\in\preal^2$, the conjugate function reads:
    \begin{eqalign}{eq.dual.leontief}
        v_*(\p)&=\sup_{t>0}\left\{\log t-(p_1+p_2)t\right\}=-1-\log(p_1+p_2).
    \end{eqalign}
    Thus $v_*$ is infinitely differentiable on $\preal^2$, while $v$ is nondifferentiable along the diagonal $x_1=x_2>0$.
    It is also possible to find an example in the reverse direction. For example, consider the linear utility where two goods are equally valued:
    \begin{eqalign}{}
        u(\x)&:= x_1 + x_2,\qquad v(\x)=-\log(x_1 + x_2),
    \end{eqalign}
    which are both infinitely differentiable on $\preal^2$.
    However, for $\p\in\preal^2$, the conjugate function is
    \begin{eqalign}{}
        v_*(\p)&=-1-\log\left(\min\{p_1,p_2\}\right).
    \end{eqalign}
    Hence $v_*$ is nondifferentiable whenever $p_1=p_2>0$.
\end{remark}

\subsubsection{Lipschitzian and curvature conditions under a scaled metric}
In general, the demand cannot be Lipschitz continuous under Euclidean geometry (for example, see \eqref{eq.dual.leontief}).
To this end, we consider the case where the derivatives are bounded after locally scaled by the prices.
Namely, for any positive integer $t$ for which $v_*$ is $t$ times differentiable, consider the following constant:
\begin{eqalign}{eq.individual.scaled.constants}
    T_{v_*,t}&:=\sup_{\p\in\preal^n}\sup_{\b_1,\ldots,\b_t\in\real^n\setminus\{\zero\}}\frac{\left|\nabla^t v_*(\p)[\b_1,\ldots,\b_t]\right|}{\|\bP^\inv\b_1\|\cdots\|\bP^\inv\b_t\|}.
\end{eqalign}
That is, for any $\b_1,\ldots,\b_t\in\real^n$, it holds that
\begin{eqalign}{eq.individual.scaled.directional.derivatives}
    \left|\nabla^t v_*(\p)[\b_1,\ldots,\b_t]\right|&\le T_{v_*,t}\|\bP^\inv\b_1\|\cdots\|\bP^\inv\b_t\|.
\end{eqalign}
This bound is analogous to standard Lipschitz bounds (e.g., \citet[\S 2]{nesterovLecturesConvexOptimization2018}), except that the directions are measured in the local metric $\|\bP^\inv\cdot\|$.
We say that $v_*$ is order-$t$ scaled Lipschitz continuous (SLC) if $T_{v_*,t}<\infty$. In particular, we impose the following condition for $t=3$.
\begin{assumption}\label{asm.individual.primal.scaled.regularity}
    The dual scaled derivative constant satisfies $T_{v_*,3}<\infty$.
\end{assumption}
As a consequence, we have the following theorem.
\begin{theorem}[Scaled Lipschitz continuity of the dual gradient]\label{thm.individual.primal.scaled.lipschitz}
    Under \Cref{asm.utility.regular,asm.individual.primal.scaled.regularity}, for $\p\in\preal^n$ and $\varrho:=\|\bP^\inv\b\|<1$,
    \begin{eqalign}{eq.individual.dual.slc}
        \left\|\bP\left(\nabla v_*(\p+\b)-\nabla v_*(\p)-\nabla^2v_*(\p)\b\right)\right\|&\le\frac{T_{v_*,3}\varrho^2}{2(1-\varrho)}.
    \end{eqalign}
\end{theorem}
It is sometimes possible to obtain a stronger bound based on the curvature of $v_*$. But again, it hold in a scaled metric.
\begin{assumption}[Curvature bound]\label{asm.method0.curvature}
    There exists $0\le c_{v_*}<\infty$ such that, for all $\p\in\preal^n$ and $\b,\b'\in\real^n$,
    \begin{eqalign}{eq.method0.individual.curvature}
        \left|\nabla^3v_*(\p)[\b,\b,\b']\right|&\le c_{v_*}\nabla^2v_*(\p)[\b,\b]\|\bP^\inv\b'\|.
    \end{eqalign}
\end{assumption}
\begin{theorem}[Curvature bounds for the dual Hessian]\label{thm.individual.curvature.segment}
    Suppose that \Cref{asm.utility.regular,asm.method0.curvature} hold.
    For $\p\in\preal^n$ and $\b\in\real^n$ with $\varrho:=\|\bP^\inv\b\|<1$,
    \begin{eqalign}{eq.individual.curvature.hessian}
        (1-\varrho)^{c_{v_*}}\nabla^2v_*(\p)&\preceq\nabla^2v_*(\p+\b)\preceq(1-\varrho)^{-c_{v_*}}\nabla^2v_*(\p),
    \end{eqalign}
    and
    \begin{eqalign}{eq.individual.curvature.gradient}
        \left\|\bP\big(\nabla v_*(\p+\b)-\nabla v_*(\p)-\nabla^2v_*(\p)\b\big)\right\|&\le\frac{c_{v_*}}{2(1-\varrho)^{c_{v_*}+1}}\nabla^2v_*(\p)[\b,\b].
    \end{eqalign}
\end{theorem}
Similar conditions have been investigated in \citep{nesterovInteriorpointPolynomialAlgorithms1994,kortanekPolynomialBarrierAlgorithm1993,andersenHomogeneousAlgorithmMonotone1999,doikovMinimizingQuasiSelfConcordantFunctions2026}. In fact, the condition \eqref{eq.method0.individual.curvature} is also known as the barrier-compatible condition for convex functions; see, for example, \cite[\S 5.4.6]{nesterovLecturesConvexOptimization2018}. However, here we would like to keep the name as the curvature bound, as it closely connects to the curvature of substitution elasticity (the Slutsky matrix) shown later.
Note that it is possible that \Cref{asm.individual.primal.scaled.regularity} holds but \Cref{asm.method0.curvature} does not. This is illustrated in the following remark.
\begin{remark}\label{rem.individual.slc.without.curvature}
    Consider the utility for two goods,
    \begin{eqalign}{eq.individual.slc.example.utility}
        u(\x)&:=\left((x_1+x_2)^{\tfrac43}-|x_1-x_2|^{\tfrac43}\right)^{\tfrac34}.
    \end{eqalign}
    This utility is continuous, concave, nondecreasing, and homogeneous of degree one, with conjugate
    \begin{eqalign}{eq.individual.slc.example.conjugate}
        v_*(\p)&=-1-\tfrac14\log\left(\tfrac{p_1p_2(p_1^2+p_2^2)}{2}\right).
    \end{eqalign}
    It satisfies $T_{v_*,3}\le8$, but \eqref{eq.method0.individual.curvature} does not hold for any finite $c_{v_*}$.
\end{remark}
We leave the proof to \Cref{sec.appendix.proof.individual.slc.without.curvature}.
Next, we show they are closely related to the Allen-Uzawa elasticity.

\subsubsection{Elasticity of substitution}\label{ex.substitution.elasticity}
The elasticity of substitution is the standard economic measure of how readily an agent rearranges consumption when prices changes.
The concept goes back to \citet{hicksTheoryWages1932} in the study of a growing economy.
For two goods $j$ and $k$, Hicksian elasticity measures how responsive the consumed ratio is to the price ratio (cf. \citet[\S 3.D.5]{mas-colellMicroeconomicTheory1995}),
\begin{eqalign}{}
    \sigma_{jk}&:=-\tfrac{\diff\log\left(x_j(\p)/x_k(\p)\right)}{\diff\log\left(p_j/p_k\right)}
    =-\tfrac{\partial x_j(\p)/x_k(\p)}{\partial (p_j/p_k)}\tfrac{p_j/p_k}{x_j(\p)/x_k(\p)}.
\end{eqalign}
With more than two goods, however, this notion is not as useful, since the ratio of any pair of goods also responds to the prices of the remaining ones.
For that reason, different generalizations of Hicksian elasticity have been proposed \cite{blackorbyWillRealElasticity1989,blackorbyMorishimaGrossElasticity2007} for surveys and comparisons.
Among the many, the Allen-Uzawa elasticity is one of the most popular choices \citep{allenMathematicalAnalysisEconomists1938,uzawaProductionFunctionsConstant1962}.
Recall that $e(\p)$ is the log unit expenditure defined in \eqref{eq.individual.log.unit.expenditure}.
Since $u$ is homogeneous of degree one, the expenditure function at utility $\theta>0$ is
\begin{eqalign}{}
    \inf_{\x\in\real_+^n}\Big\{\inner{\p}{\x}:u(\x)\ge\theta\Big\}
    &=\theta\exp(e(\p)).
\end{eqalign}
The Allen-Uzawa elasticity \citep[Eq.~9]{uzawaProductionFunctionsConstant1962} for the pair of goods $(j,k)$ is defined as follows,
\begin{eqalign}{}
    \Sigma_{jk}(\p)
    &=\frac{\exp(e(\p))\,\partial_{jk}\exp(e(\p))}
    {\partial_j\exp(e(\p))\,\partial_k\exp(e(\p))}.
\end{eqalign}
When $\bgamma(\p)>\zero$, by \eqref{eq.individual.expenditure.share.subgradient}, we note $\nabla e(\p)=\bP^\inv\bgamma(\p)>\zero$, and so,
\begin{equation}\label{eq.individual.substitution.elasticity.matrix}
    \bSigma(\p)=\1\1^\top+
    \diag(\nabla e(\p))^\inv\,\nabla^2e(\p)\,\diag(\nabla e(\p))^\inv.
\end{equation}
The following lemma relates $\bSigma(\p)$ to the Hessian $\bG=\nabla_{\log\p}^2e$ in \eqref{eq.individual.scaled.hessians}.
\begin{lemma}\label{lem.individual.substitution.elasticity.share}
    Suppose that \Cref{asm.utility.regular} holds, then for every $\p\in\preal^n$ with $\x(\p)\in\preal^n$\footnote{\begingroup Without loss of generality, we assume that every component of demand is positive, i.e., $\x(\p)\in\preal^n$. This can be generalized by restricting to the subset of positive entries.\endgroup}, the following holds for the Allen-Uzawa matrix \eqref{eq.individual.substitution.elasticity.matrix} and Hessian matrix $\bG$,
    \begin{eqalign}{eq.individual.substitution.elasticity.share}
        \bG&=\bGamma+\bGamma\bSigma\bGamma-\bgamma\bgamma^\top,\qquad\bGamma=\diag(\bgamma).
    \end{eqalign}
\end{lemma}
Thus, by \eqref{eq.individual.substitution.elasticity.share}, it is not hard to observe that Allen-Uzawa elasticity (by $\bSigma$) is relevant to the smoothness properties studied above.
We introduce the following notation
\begin{eqalign}{eq.individual.substitution.weighted}
    \bOmega&:=\bP\nabla^2 e(\p)\bP+\bgamma\bgamma^\top
    =\exp(-e(\p))\,\bP\nabla^2\!\exp(e(\p))\bP,
\end{eqalign}
and so,
\begin{eqalign}{}
    \bG&=\bGamma+\bOmega-\bgamma\bgamma^\top,
\end{eqalign}
which holds even when some expenditure shares vanish.
When $\bgamma(\p)>\zero$, we also have $\bOmega=\bGamma\bSigma\bGamma$.
Furthermore, it is also interesting to consider the following quantity
\begin{eqalign}{eq.individual.slutsky}
    \bS&:=\exp(-e(\p))\nabla^2\exp(e(\p))=\bP^\inv\bOmega\bP^\inv\preceq\zero.
\end{eqalign}
The matrix $\bS$ is the so-called Slutsky matrix \cite{mas-colellMicroeconomicTheory1995} (normalized by the budget $w$).
Then, let us define the following constants for $t$-order derivatives of the logarithmic price,
\begin{equation}\label{eq.individual.share.constants}
    \begin{aligned}
        G_t & :=\sup_{\p\in\intp{\Delta_n}}\sup_{\|\b_1\|=\cdots=\|\b_t\|=1}\left|\nabla_{\log\p}^t e(\p)[\b_1,\ldots,\b_t]\right|,\qquad t\ge1,
    \end{aligned}
\end{equation}
and
\begin{eqalign}{}
    \begin{aligned}
        \Omega_0 & :=\sup_{\p\in\intp{\Delta_n}}\|\bOmega(\p)\|,                                                                                             \\
        \Omega_t & :=\sup_{\p\in\intp{\Delta_n}}\sup_{\|\b_1\|=\cdots=\|\b_t\|=1}\left\|\nabla_{\log\p}^t\bOmega(\p)[\b_1,\ldots,\b_t]\right\|,\qquad t\ge1.
    \end{aligned}
\end{eqalign}
These constants and the ones for order-$t$ scaled Lipschitz continuity are closely connected.
\begin{theorem}[Elasticity characterization of the scaled derivatives]\label{thm.elasticity.characterization}
    Suppose that \Cref{asm.utility.regular} holds, the following hold.
    \begin{enumerate}
        \item\label{item.elasticity.scaled.order}
              The constants for scaled derivatives satisfy
              \begin{eqalign}{eq.individual.scaled.order.comparison}
                  T_{v_*,2}&\le\tfrac{\sqrt n}{2}T_{v_*,3}.
              \end{eqalign}
        \item\label{item.elasticity.expenditure} The constants for scaled derivatives and expenditure satisfy
              \begin{subalign}{eq.individual.share.equivalence}
                  T_{v_*,1} &\le 1, \quad T_{v_*,2}\le1+G_2,\quad
                  G_2\le 1+T_{v_*,2},\label{eq.individual.share.second.comparison}\\
                  T_{v_*,3}&\le G_3+3T_{v_*,2}+T_{v_*,1},\quad
                  G_3\le T_{v_*,3}+3T_{v_*,2}+T_{v_*,1}.\label{eq.individual.share.third.comparison}
              \end{subalign}
        \item\label{item.elasticity.omega} The constants for the expenditure and elasticity satisfy:
              \begin{eqalign}{eq.individual.omega.equivalence}
                  G_2&\le\Omega_0+1,\qquad \Omega_0\le G_2+1,\\
                  G_3&\le\Omega_1+3G_2,\qquad \Omega_1\le G_3+3G_2.
              \end{eqalign}
        \item\label{item.elasticity.omega.bound} The elasticity constants satisfy
              \begin{eqalign}{eq.individual.omega.1a}
                  \Omega_0&\le1+\sqrt{2\Omega_1}.
              \end{eqalign}
    \end{enumerate}
\end{theorem}
\begin{remark}
    Indeed, in the sense quantified by the theorem, order-$2$ scaled Lipschitz continuity of $v_*$ is equivalent to boundedness of $\bOmega$, the elasticity scaled by expenditure shares.
    Furthermore, in view of parts~\ref{item.elasticity.omega} and~\ref{item.elasticity.omega.bound}, we see that order-$3$ scaled Lipschitz continuity of $v_*$ is equivalent to boundedness of the derivative of $\bOmega$ with respect to logarithmic prices.
\end{remark}
We obtain the following theorem giving the sufficient and necessary condition for \Cref{asm.method0.curvature}, which ensures the variation of Slutsky matrix is bounded by itself for any price perturbation $\b$ that ensures the same wealth level.
\begin{theorem}\label{thm.method0.elasticity.curvature}
    Suppose that \Cref{asm.utility.regular} holds.
    Then \Cref{asm.method0.curvature} holds if and only if there exists $0\le L<\infty$ such that, for every $\p\in\preal^n$ and every $\b\in\real^n$ satisfying $\inner{\x(\p)}{\b}=0$,
    \begin{eqalign}{eq.slutsky.scalar}
        \left\|\nabla_{\log\p}\big(\bS[\b,\b]\big)\right\|&\le -L\bS[\b,\b],\qquad \forall \p\in\preal^n.
    \end{eqalign}
    In particular, if the curvature bound \eqref{eq.method0.individual.curvature} holds, then \eqref{eq.slutsky.scalar} holds with $L=c_{v_*}$.
    Conversely, if \eqref{eq.slutsky.scalar} holds with constant $L$, then $\Omega_0\le L$ and \eqref{eq.method0.individual.curvature} holds with
    \begin{eqalign}{eq.slutsky.constant}
        c_{v_*}&=\max\{2,L\}+2\sqrt L.
    \end{eqalign}
\end{theorem}

\subsection{Conic model and perturbed demand function}\label{sec.correspondence.preference.cone}

We now turn to preferences for which demand may be set-valued.
In fact, the model here applies uniformly to \emph{any} homothetic utility function, and is particularly useful for cases arising from Revealed Preference Theory.
To begin with, since $u$ is concave and positively homogeneous, its hypograph is a convex cone. Thus, we consider the lifted primal and dual variables,
\begin{eqalign}{eq.prefcone.lift}
    \widehat \x := [\x;\theta]\in\real_+^n\times\real_+, \quad \widehat \p := [\p;-\lambda]\in\real_+^n\times\real.
\end{eqalign}
The preference cone $\cU$ and its dual cone $\cU_*$ can be introduced in the following,
\begin{eqalign}{eq.correspondence.preference.cone}
    \cU&:=\Big\{\widehat \x\in\real_+^n\times\real_+:0\le\theta\le u(\x)\Big\},\\
    \cU_*&:=\Big\{\widehat \p\in\real_+^n\times\real:\inner{\widehat \p}{\widehat \x}\ge0,\ \forall\,\widehat \x\in\cU\Big\}.
\end{eqalign}
The following result is immediate.
\begin{lemma}\label{lem.correspondence.scalar.lift}
    For any $\p\in\real_+^n$, if $\widehat \p =[\p;-\lambda]\in\cU_*$, then
    \begin{subalign}{eq.correspondence.scalar.lift}
        \label{eq.correspondence.scalar.lift.cone}
        \lambda u(\x)&\le\inner{\p}{\x},\quad \forall\x\in\real_+^n,\\
        \label{eq.correspondence.scalar.lift.expenditure}
        \lambda&\le \exp(e(\p)),\\
        \label{eq.correspondence.conjugate.lift}
        {\inf_{\substack{\lambda>0\\{}[\p;-\lambda]\in\cU_*}}\Big\{-\log\lambda+\log w-1\Big\}}&=v_*\left(\tfrac1w\p\right).
    \end{subalign}
\end{lemma}
The result also clarifies the economic meaning of the two extra coordinates in \eqref{eq.prefcone.lift}.
On the primal side, $\widehat \x\in\cU$ means that the bundle $\x$ delivers utility at least $\theta$.
On the dual side, the membership $\widehat \p\in\cU_*$ means that, at the price $\p$, one extra unit of utility cannot be bought at a cost less than $\lambda$, for which $\lambda$ is bounded above by $\exp(e(\p))$.
\subsubsection{Barrier and perturbed demand}
As $\cU$ is homogeneous, we make the following assumption.
\begin{assumption}\label{asm.preference.cone.barrier}
    For each $i\in[m]$, there exists a $\vartheta_{U_i}$-$\LHSCB$ function $U_i:\intp{\cU_i}\to\real$ for $\cU_i$.
\end{assumption}
Now, using the preference cone and its barrier $U$, we can easily construct a perturbed single-valued demand that is sufficiently close to the original Walrasian demand correspondence. We use the term \enquote{perturbed} since it may be regarded as a perturbed best response function, cf. \citet{hofbauerGlobalConvergenceStochastic2002}. Specifically, recall that the demand correspondence solves the following problem (see \Cref{lem.individual.conjugacy}):
\begin{eqalign}{}
    \x(\p) &\underset{\eqref{eq.full.conjugate.demand}}{=} \argmin{\x\in\real_+^n} \Big\{\inner{\p}{\x}-w\log(u(\x))\Big\}.
\end{eqalign}
Equivalently, for any $\x^*\in\x(\p)$,
\begin{eqalign}{}
    [\x^*;u(\x^*)] &\in \argmin{\widehat\x=[\x;\theta]\in\cU} \Big\{\inner{\p}{\x}-w\log\theta\Big\}.
\end{eqalign}
It becomes natural to consider the $\mu$-barrier-perturbed demand:
\begin{eqalign}{eq.correspondence.individual.barrier.problem}
    \widehat\x^\#(\p) =~& \argmin{\widehat\x=[\x;\theta]\in\intp{\cU}}\Big\{\inner{\p}{\x}-w\log\theta+\mu U(\widehat\x)\Big\}.
\end{eqalign}
where $\mu > 0$ is a small perturbation parameter. In doing so, we denote by $\x^\#$ the perturbed demand function, and set $\lambda^\#:=\tfrac{w}{\theta^\#}$ and $\widehat\p^\#:=[\p;-\lambda^\#]$.
By the lemma below, we see that the demand is indeed perturbed and is provably close to the original.
\begin{lemma}[Barrier-perturbed demand]\label{lem.correspondence.central.demand}
    {For every $\p\in\preal^n$ and $\mu>0$, problem \eqref{eq.correspondence.individual.barrier.problem} has a unique minimizer $\widehat\x^\#$.}
    Moreover, let $\x^*\in\x(\p)$; then
    \begin{subalign}{eq.correspondence.central.demand.bounds}
        \label{eq.correspondence.central.expenditure}
        \inner{\p}{\x^\#}&=w+\mu\vartheta,\\
        \label{eq.correspondence.central.utility.ratio}
        \tfrac{w}{w+\mu\vartheta}u(\x^*)&\le u\left(\tfrac{w}{w+\mu\vartheta}\x^\#\right)\le u(\x^*),\\
        \label{eq.correspondence.central.log.gap}
        0&\le v\left(\tfrac{w}{w+\mu\vartheta}\x^\#\right)-v(\x^*)\le\log\left(1+\tfrac{\mu\vartheta}{w}\right).
    \end{subalign}
\end{lemma}

\subsubsection{Homogeneous piecewise linear utility}\label{ex.plc.homothetic}
In many applications, the utility function cannot be known a priori and should be empirically estimated.
For example, consider when the preference relation $\succeq$ is revealed through a finite dataset of $K$ price-demand pairs,
\begin{eqalign}{}
    \bXi&:=\left\{(\p_k,\x_k)\right\}_{k\in[K]},
\end{eqalign}
where each $\x_k$ is a utility-maximizing bundle (for some $u$) at the price $\p_k$.
As the parametric form of $u$ is not observable, imposing one, be it linear, Leontief, or CES, incurs the risk of misspecification \citep{varianGoodnessoffitOptimizingModels1990,halevyParametricRecoverabilityPreferences2018}.
We may instead estimate or test $u$ through the revealed preference approach non-parametrically.
For example, \begingroup consistency of the data with unique utility-maximizing choices\endgroup{} is testable by the Strong Axiom of Revealed Preference (SARP).
Even then, SARP alone does not guarantee differentiability of $u$ or of $\x$  \citep{chiapporiRevealedPreferencesDifferentiable1987,chambersRevealedPreferenceTheory2016}.
By \citet[Theorem~2]{varianNonParametricTestsConsumer1983}, locally nonsatiated homothetic preferences rationalize $\bXi$ if and only if the data satisfy the Homothetic Axiom of Revealed Preference (HARP).
Even when demand is set-valued, HARP is equivalent to the existence of multipliers $\lambda_k>0$, $k\in[K]$, satisfying the homogeneous Afriat inequalities:\footnote{
    Suppose here $\p_k,\x_k\in\real_+^n$ and $\inner{\p_k}{\x_k}>0$ for every $k\in[K]$.}
\begin{eqalign}{}
    \lambda_{k'}\inner{\p_{k'}}{\x_{k'}}&\le\lambda_k\inner{\p_k}{\x_{k'}},\qquad k,k'\in[K].
\end{eqalign}
For any such multipliers, setting $\a_k=\lambda_k\p_k$ yields a homogeneous piecewise linear concave (PLC) utility that rationalizes $\bXi$,
\begin{eqalign}{eq.plc.homothetic}
    u(\x)=\min_{k\in[K]} \inner{\a_k}{\x},\qquad\a_k\in\real_+^n.
\end{eqalign}
Indeed, for any bundle $\x$ affordable at observation $k$, the homogeneous Afriat inequalities imply
\begin{eqalign}{}
    u(\x)&\le\lambda_k\inner{\p_k}{\x}\le\lambda_k\inner{\p_k}{\x_k}=u(\x_k).
\end{eqalign}
Such a utility is suitable to apply the conic model.
\begin{lemma}[Preference cone of a PLC utility]\label{lem.plc.preference.cone}
    For the utility \eqref{eq.plc.homothetic} with $\a_k\in\real_+^n$, the preference cone and its dual can be written as
    \begin{eqalign}{eq.plc.dual.cone}
        \cU&=\left\{\widehat \x=[\x;\theta]\in\real_+^n\times\real_+:\inner{\a_k}{\x}-\theta\ge0,\ k\in[K]\right\},\\
        \cU_*&=\left\{\widehat \p=[\p;-\lambda]\in\real_+^n\times\real:\exists\balpha\in\real_+^K,\ \smallsum_{k\in[K]}\alpha_k\a_k\le\p,\ \smallsum_{k\in[K]}\alpha_k\ge\lambda\right\}.
    \end{eqalign}
    Moreover,
    \begin{eqalign}{eq.plc.barrier}
        U(\widehat \x)&=-\smallsum_{k\in[K]}\log\left(\inner{\a_k}{\x}-\theta\right)-\smallsum_{j\in[n]}\log x_j-\log\theta
    \end{eqalign}
    is a $\vartheta$-$\LHSCB$ for $\cU$ with $\vartheta=K+n+1$.
\end{lemma}
While the barrier function for the primal space is explicit, finding one for the dual space is more complicated\footnote{It is still possible to do so, see \citet{nesterovInteriorpointPolynomialAlgorithms1994} for more details.}.
If $K=1$, the Homogeneous PLC utility reduces to the linear utility. We have the following simplified result.
\begin{fact}[Preference cone of a linear utility]\label{fact.linear.preference.cone}
    For $u(\x)=\inner{\c}{\x}$ with $\c\in\real_+^n$, the preference cone and its dual are
    \begin{eqalign}{}
        \cU&=\left\{\widehat \x=[\x;\theta]\in\real_+^n\times\real_+:\theta\le\inner{\c}{\x}\right\},\\
        \cU_*&=\left\{\widehat \p=[\p;-\lambda]\in\real_+^n\times\real:\lambda\c\le\p\right\},
    \end{eqalign}
    and $U(\widehat \x)=-\log\left(\inner{\c}{\x}-\theta\right)-\smallsum_{j\in[n]}\log x_j-\log\theta$ is a $(n+2)$-$\LHSCB$ for $\cU$.
\end{fact}
Hence, the formulation used in the study of weighted complementarity problems \citep{yePathArrowDebreu2008,potraWeightedComplementarityProblemsa2012} can be seen as a special case of the conic model.
\space
\section{The dual regularized Newton algorithm under scaled smoothness}\label{sec.method0}
In this section, we develop a dual regularized Newton algorithm for approximating a Lindahl equilibrium by solving \eqref{eq.price.problem}, the social optimization problem in price space.
We consider the single-valued demand functions of \Cref{sec.demand.homothetic.smoothness}.
The algorithm updates only the price variables and requires gradient and Hessian evaluations of $v_{1,*},\ldots,v_{m,*}$ and the production barrier $B_*$.
At termination, we recover the allocation from the final prices.
To establish the approximation guarantee, we show how a specific set of approximate KKT conditions for \eqref{eq.price.problem} yields an approximate Lindahl equilibrium.
Finally, we discuss how to decompose each Newton step into independent computations by the agents and an $n$-dimensional linear system by the planner.

\subsection{Setup}\label{sec.method0.setup}
For convenience, recall that the price system $\q$ and the allocation $\z$ are defined as
\begin{eqalign}{}
    \q&:=(\bpi,\t_1,\ldots,\t_m)\in\real_+^{M},\qquad M:=md + n-d,\\
    \z&:=(\s_1,\ldots,\s_m,\y)\in\real_+^{N},\qquad N:=m(n-d)+d.
\end{eqalign}
We also write
\begin{eqalign}{}
    \bD:=\diag(\q).
\end{eqalign}
We will repeatedly use the block structure of the social objective. To simplify the notation, we index the blocks of $(\z,\q)$ and related quantities as follows.
\begin{itemize}
    \item For variables with the same block structure as $\q$, we use $0$ for the shared variables (the common private prices) and $i$ for the variables belonging to agent $i$ (the personalized public prices). Thus, $\q_0=\bpi$ and $\q_i=\t_i$ for $i\in[m]$.
    \item For the individual variables of agent $i\in[m]$, we use $F$ for the private goods and $L$ for the public goods. Thus, $(\p_i)_{\subf}=\bpi$ and $(\p_i)_{\subl}=\t_i$.
\end{itemize}
With $\r(\z):=\1-\smallsum_i\s_i$ and $\u(\q):=\1-\smallsum_i\t_i$, we use the shorthand
\begin{eqalign}{eq.method0.production.maps}
    \delta(\z)&=[\r(\z);\y],\qquad \zeta(\q)=[\bpi;\u(\q)].
\end{eqalign}
Throughout this section, we make the following assumption.
\begin{assumption}\label{asm.method0.regularity}
    \Cref{asm.production.technology,asm.regular.preferences,asm.utility.regular} hold.
    The cone $\cC_*$ admits a $\vartheta_B$-logarithmically homogeneous self-concordant barrier $B_*:\intp{\cC_*}\to\real$ with $\vartheta_B>0$, whose gradient and Hessian can be evaluated.
\end{assumption}
For the examples in \Cref{sec.examples}, it is straightforward to construct such a barrier.
For example, recall the case in which private and public production are interdependent (cf. \Cref{sec.example.fixed.technology}). An $n$-\LHSCB{} is given by
\begin{eqalign}{}
    B_*([\bpi;\u])&=-\inner{\1}{\log\bpi}-\inner{\1}{\log(\u+\bC^\top\bpi)}.
\end{eqalign}
For every $\v=\zeta(\q)=[\bpi;\1-\smallsum_i\t_i]\in\intp{\cC_*}$, we have \citep{nesterovInteriorpointPolynomialAlgorithms1994}
\begin{eqalign}{}
    B_*(t\v)&=B_*(\v)-\vartheta_B\log t,\quad t>0,\qquad -\nabla B_*(\v)\in\intp{\cC},\quad \inner{-\nabla B_*(\v)}{\v}=\vartheta_B.
\end{eqalign}
The social objective function $\varphi_*$ inherits the following properties from the individual functions $v_{i,*}$.
\begin{corollary}[Properties of the social objective]\label{lem.method0.social.slc}
    If each $v_{i,*}$ satisfies \Cref{asm.individual.primal.scaled.regularity}, then for every $\h,\h'\in\real^M$,
    \begin{eqalign}{eq.method0.social.constant}
        \left|\nabla^3\varphi_*(\q)[\h,\h,\h']\right|&\le T_{\varphi_*}\|\bD^\inv\h\|^2\|\bD^\inv\h'\|,\qquad
        T_{\varphi_*}:=\smallsum_{i\in[m]}w_iT_{v_{i,*},3}.
    \end{eqalign}
    Consequently, for $\rho:=\|\bD^\inv\h\|<1$ and $\q_+:=\q+\h$,
    \begin{eqalign}{eq.method0.social.gradient.remainder}
        \left\|\bD\left(\nabla\varphi_*(\q_+)-\nabla\varphi_*(\q)-\nabla^2\varphi_*(\q)\h\right)\right\|&\le\tfrac{T_{\varphi_*}\rho^2}{2(1-\rho)}.
    \end{eqalign}
    If each $v_{i,*}$ satisfies \Cref{asm.method0.curvature}, then for every $\h,\h'\in\real^M$,
    \begin{eqalign}{eq.method0.social.curvature}
        \left|\nabla^3\varphi_*(\q)[\h,\h,\h']\right|&\le c_{\varphi_*}\nabla^2\varphi_*(\q)[\h,\h]\|\bD^\inv\h'\|,\qquad c_{\varphi_*}:=\max\left\{2,\max_{i\in[m]}c_{v_{i,*}}\right\}.
    \end{eqalign}
\end{corollary}

\subsubsection{Barrier problem and central path}
We consider the set of strictly feasible prices
\begin{eqalign}{}
    \intp{\cD}&=\{\q\in\preal^M:\zeta(\q)\in\intp{\cC_*}\}.
\end{eqalign}
By \Cref{lem.dual.strict.feasibility}, the above set is nonempty.
We use the barrier function
\begin{eqalign}{eq.method0.dual.barrier}
    \Phi(\q)&:=B_*(\zeta(\q))-\inner{\1}{\log\bpi}-\smallsum_{i\in[m]}\inner{\1}{\log\t_i}.
\end{eqalign}
This is a $\vartheta_\Phi$-self-concordant barrier with $\vartheta_\Phi:=\vartheta_B+M$ \citep{nesterovInteriorpointPolynomialAlgorithms1994}.
In particular, we have
\begin{eqalign}{eq.method0.metric}
    \|\nabla\Phi(\q)\|_{(\nabla^2\Phi(\q))^\inv}&\le\sqrt{\vartheta_\Phi},\qquad
    \nabla^2\Phi(\q)\succeq\bD^{-2}.
\end{eqalign}
Note that $\Phi$ need not be logarithmically homogeneous in $\q$.
For $\mu>0$, we consider the barrier-regularized problem in the price space
\begin{eqalign}{eq.method0.central.path}
    f_\mu(\q)&:=\varphi_*(\q)+\mu\Phi(\q),\qquad
    \q_\mu:=\argmin{\q\in\intp{\cD}}f_\mu(\q).
\end{eqalign}
We repeatedly use the locally scaled gradient and Hessian of $f_\mu$ and the Hessian of $\Phi$, denoted respectively by
\begin{eqalign}{eq.method0.scaled.gradient.hessian}
    \g_{\mu}(\q)&:=\bD\nabla f_\mu(\q),\quad
    \bH_{\mu}(\q):=\bD\nabla^2 f_\mu(\q)\bD,\quad
    \bW(\q):=\nabla^2\Phi(\q).
\end{eqalign}
We suppress $\q$ if no confusion arises. First note that problem \eqref{eq.method0.central.path} is well-defined.
\begin{lemma}\label{lem.method0.barrier.attainment}
    Under \Cref{asm.method0.regularity}, $\q_\mu$ exists and is unique for every $\mu>0$.
\end{lemma}
The proof is given in \Cref{sec.appendix.proof.method0.barrier.attainment}.
As customary, we refer to the set of solutions $\{\q_\mu:\mu>0\}$ as the central path.
By \eqref{eq.method0.metric}, $\|\bD^\inv\h\|\le\|\h\|_{\bW}$.
To measure proximity to $\q_\mu$, we define a neighborhood of the central path by
\begin{eqalign}{eq.method0.scaled.proximity}
    \cQ(\mu,Q)&:=\{\q\in\intp{\cD}:\chi(\q,\mu)\le Q\},\qquad
    \chi(\q,\mu)=\tfrac1\mu\|\nabla f_\mu(\q)\|_{\bW^\inv}.
\end{eqalign}
Here $Q>0$ is the radius of the neighborhood.

\subsection{Overview of the algorithm}\label{sec.method0.overview}
In \Cref{alg.method0.short.step}, we present a regularized Newton algorithm that only updates the price system $\q$, which is also a path-following scheme since we also keep a homotopy parameter $\mu$.
At termination, we recover the allocation $\z$ using the price system $\q$, and the information that used to compute the proximity measure.
\begin{myalgo}[alg.method0.short.step]{The dual regularized Newton algorithm}
    \small
    \KwIn{$0<\epsilon<1$, $\mu^0>\tfrac{\epsilon}{\beta}$ with $\beta$ as in \eqref{eq.method0.cutoff}, and either $T_{\varphi_*}$ or $c_{\varphi_*}$ from \Cref{lem.method0.social.slc}.}
    \tcp{Initialization}
    Obtain $\q^0\in\cQ(\mu^0,\tfrac18)$ as in \Cref{sec.method0.short.initialization} and set $(\q,\mu)\gets(\q^0,\mu^0)$\;
    \tcp{Main phase}
    \While{$\mu>\tfrac{\epsilon}{\beta}$}{
        Set $\mu\gets\sigma\mu$ by \eqref{eq.method0.short.step.factor} and compute $\h$ and $\chi$ by \eqref{eq.method0.residual}\;
        \While{$\chi>\tfrac18$}{
            Choose $\alpha$ as in \Cref{thm.method0.short.step}\;
            Solve \eqref{eq.method0.scaled.newton.direction} for $\d$ and update $\q\gets\q+\bD\d$\;
            Recompute $\h$ and $\chi$ by \eqref{eq.method0.residual}\;
        }
    }
    Recover $\z$ by \eqref{eq.method0.recovery}\;
    \KwOut{The allocation $\z$ and the price system $\q$.}
\end{myalgo}
We introduce the main ingredients in order.

\subsubsection{Initialization}\label{sec.method0.short.initialization}
The first step of the algorithm is to construct a strictly feasible point $\q^0$
so that $\q^0 \in \cQ(\mu^0,\tfrac18)$, which is nontrivial since $\varphi_*$ need not be self-concordant. We consider the auxiliary problem
\begin{eqalign}{eq.method0.auxiliary.problem}
    \min_{\q\in{\intp{\cD}}}~\psi(\q):=~&\inner{\1}{\bpi} + \mu^0\Phi(\q).
\end{eqalign}
Since the linear objective $\inner{\1}{\bpi}$ has bounded sublevel sets on $\cD$, problem \eqref{eq.method0.auxiliary.problem} has a unique minimizer for every $\mu^0>0$ \citep{nesterovInteriorpointPolynomialAlgorithms1994}, and can be solved efficiently \citep{nesterovInteriorpointPolynomialAlgorithms1994,dvurechenskyImprovedGlobalPerformance2025}.
In fact, a very mild approximation with a large $\mu^0$ readily provides an initial point for the main phase.
\begin{lemma}\label{lem.method0.initialization}
    Let $0<Q<1$ and $\mu^0\ge\tfrac{2\smallsum_{i\in[m]}w_i}{Q}$. If \eqref{eq.method0.auxiliary.problem} is solved to the accuracy
    \begingroup
    \begin{eqalign}{eq.method0.auxiliary.accuracy}
        \left\|\nabla\psi(\q^0)\right\|_{(\nabla^2\Phi(\q^0))^\inv}&\le\tfrac{\mu^0Q}{2},
    \end{eqalign}
    \endgroup
    then $\q^0\in\cQ(\mu^0,Q)$.
\end{lemma}
\begin{remark}
    In some cases, the auxiliary problem has a closed-form solution.
    For example, consider the case in which public production is independent of the private sector (cf. \Cref{sec.example.independent}). Take the standard logarithmic barrier
    \begin{eqalign}{}
        B_*([\bpi;\u])&=-\inner{\1}{\log\bpi}-\inner{\1}{\log\u}.
    \end{eqalign}
    The first-order conditions of \eqref{eq.method0.auxiliary.problem} are
    \begin{eqalign}{}
        \nabla_{\t_i}\psi(\q)&=\mu^0\left(\diag(\u(\q))^\inv\1-\diag(\t_i)^\inv\1\right)=\zero,\quad i\in[m],\\
        \nabla_{\bpi}\psi(\q)&=\1-2\mu^0\diag(\bpi)^\inv\1=\zero.
    \end{eqalign}
    We therefore set
    \begin{eqalign}{}
        \t_i^0&:=\tfrac1{m+1}\1,\quad i\in[m],\qquad \bpi^0:=2\mu^0\1.
    \end{eqalign}
    Then $\zeta(\q^0)=[2\mu^0\1;\tfrac1{m+1}\1]\in\intp{\cC_*}$ and $\nabla\psi(\q^0)=\zero$.
    Therefore, if $\mu^0\ge\tfrac{\smallsum_{i\in[m]}w_i}{Q}$, then
    \begin{eqalign}{}
        {\chi}(\q^0,\mu^0)\le\tfrac{\smallsum_{i\in[m]}w_i}{\mu^0}\le Q.
    \end{eqalign}
    A similar procedure for a private economy is discussed in \cite{zhangSecondorderTatonnementDecentralized2025}.
\end{remark}

\subsubsection{Main phase}
In the main phase, we follow the central path and stop if $\mu$ is sufficiently small. Starting from $\q\in\cQ(\mu,\tfrac18)$, we reduce the barrier coefficient by
\begin{eqalign}{eq.method0.short.step.factor}
    \mu&\leftarrow\sigma\mu,\qquad \sigma:=1-\tfrac1{128\sqrt{\vartheta_\Phi}}.
\end{eqalign}
We compute $\chi=\chi(\q,\mu)$ as defined by \eqref{eq.method0.scaled.proximity}, the evaluation of which can be done via solving a linear system, viz.
\begin{eqalign}{eq.method0.residual}
    \mu\bW\h&=\nabla f_\mu(\q),
\end{eqalign}
and so $\chi(\q,\mu):=\|\h\|_{\bW}$.
If $\chi>\tfrac18$, we choose the regularization parameter $\alpha$ based on the current proximity level and solve the regularized Newton equation
\begin{eqalign}{eq.update}
    \left(\nabla^2 f_\mu(\q)+\alpha\bW\right)\Delta\q&=-\nabla f_\mu(\q).
\end{eqalign}
We then update $\q\leftarrow\q+\Delta\q$.
Note that the regularization $\alpha$ amounts to replacing $\mu$ by $\mu+\alpha$ in company with the Hessian $\bH$.
Indeed, writing $\Delta\q=\bD\d$ and using \eqref{eq.method0.scaled.gradient.hessian}, we obtain
\begin{eqalign}{eq.method0.scaled.newton.direction}
    \bH_{\mu+\alpha}(\q)\d&=-\g_\mu(\q).
\end{eqalign}
We keep $\mu$ fixed and repeat the Newton step until $\q\in\cQ(\mu,\tfrac18)$ again. We terminate the main phase once $\mu\le\tfrac{\epsilon}{\beta}$,
where
\begin{eqalign}{eq.method0.cutoff}
    \beta&:=\max\left\{\tfrac98\left(\tfrac{n-d}{m}+d\right),\ \vartheta_B+\tfrac18\sqrt{\vartheta_B}\right\}.
\end{eqalign}
We have the following result for iteration complexity.
\begin{theorem}[Iteration complexity of \Cref{alg.method0.short.step}]\label{thm.method0.short.step}
    Suppose that \Cref{asm.method0.regularity} holds, $0<\epsilon<1$, $\mu^0>\tfrac{\epsilon}{\beta}$ and $\q^0\in\cQ(\mu^0,\tfrac18)$.
    Let $N_\epsilon$ be the number of regularized Newton steps in the main phase of \Cref{alg.method0.short.step}.
    \begin{enumerate}
        \item If each $v_{i,*}$ satisfies \Cref{asm.individual.primal.scaled.regularity} and we choose $\alpha=4\max\left\{\mu\chi,\sqrt{(T_{\varphi_*}+2\mu)\mu\chi}\right\}$,
              then
              \begin{eqalign}{eq.method0.short.step.complexity}
                  N_\epsilon&=\cO\left(\sqrt{\vartheta_\Phi}\left(1+\log\tfrac{\beta\mu^0}{\epsilon}
                      +\sqrt{\tfrac{\beta T_{\varphi_*}}{\epsilon}}\right)\right).
              \end{eqalign}
        \item If each $v_{i,*}$ satisfies \Cref{asm.method0.curvature} and we choose $\alpha=4c_{\varphi_*}\mu\chi$,
              then
              \begin{eqalign}{eq.method0.short.step.curvature.complexity}
                  N_\epsilon&=\cO\left(c_{\varphi_*}\sqrt{\vartheta_\Phi}
                  \left(1+\log\tfrac{\beta\mu^0}{\epsilon}\right)\right).
              \end{eqalign}
    \end{enumerate}
    The number of auxiliary systems \eqref{eq.method0.residual} solved in the main phase satisfies the same bounds.
\end{theorem}

\subsubsection{Recovering the allocation}
After we terminate at $\mu\le\tfrac{\epsilon}{\beta}$, we recover the equilibrium allocation using the price system $\q$, and the information $(\mu, \h)$ used to compute the proximity measure.
Let $\nabla\zeta\in\real^{M\times n}$ be the matrix whose columns are the gradients of the components of $\zeta$.
By \eqref{eq.method0.dual.barrier}, we have
\begin{eqalign}{eq.def.method0.vAPhi}
    \bW(\q)&=\bD^{-2}+(\nabla\zeta)\nabla^2B_*(\v)(\nabla\zeta)^\top,\qquad \v=\zeta(\q).
\end{eqalign}
Thus, in view of \eqref{eq.method0.residual}, $\chi(\q,\mu)$ bounds both $\|\bD^\inv\h\|$ and $\|(\nabla\zeta)^\top\h\|_{\nabla^2B_*(\v)}$. We will later see that the first term controls individual budget errors and the second ensures production feasibility and controls the planner's cost.
Notice that $(\nabla\zeta)^\top\h=[\h_0;-\smallsum_i\h_i]$.
We employ the following rules to recover the allocation.
\begin{eqalign}{eq.method0.recovery}
    [\r;\y]&:=-\mu\left(\nabla B_*(\v)-\nabla^2B_*(\v)(\nabla\zeta)^\top\h\right),\\
    \s_i&:=-w_i(\nabla v_{i,*}(\p_i))_{\subf}+\tfrac1m\left(\1-\r+\smallsum_{j\in[m]}w_j(\nabla v_{j,*}(\p_j))_{\subf}\right),\\
    \x_i&:=[\s_i;\y],\qquad i\in[m].
\end{eqalign}
We have the following estimate on the approximation error.
\begin{theorem}\label{thm.method0.recovery}
    Suppose that the hypotheses of either part of \Cref{thm.method0.short.step} hold.
    If the allocation is obtained by \eqref{eq.method0.recovery}, the pair $(\z,\q)$ is an $(\epsilon,\epsilon)$-approximate Lindahl equilibrium.
\end{theorem}

\subsubsection{Computing Newton steps}\label{sec.dual.newton}
Since $\q\in\real^M$, where $M=(n-d)+md$, solving \eqref{eq.method0.scaled.newton.direction} as a dense system requires $\cO(M^3)$ arithmetic operations.
As $M$ scales linearly in $m$ when $d>0$, it might be too costly to compute such a step.
In \Cref{sec.method0.newton.system}, we show that, given the gradient and Hessian evaluations of $v_{1,*},\ldots,v_{m,*}$ and $B_*$, each regularized Newton system can be solved in $\cO\big(m(d^3+nd(n-d)+(n-d)^2)+n^3\big)$ arithmetic operations.
If $d=\Theta(n-d)$, this bound reduces to $\cO(md^3+n^3)$.
Thus, for fixed $n$ and $d>0$, we have reduced the cubic dependence on $m$ to a linear one.

\subsection{\texorpdfstring{Proof of \Cref{thm.method0.short.step}}{Proof of the iteration bound}}\label{sec.method0.convergence}
We first consider $\q\in\cQ(\mu,\tfrac18)$ and a reduction to $\mu_+=\sigma\mu$, where $\sigma$ is given by \eqref{eq.method0.short.step.factor}.
By construction, the algorithm starts with $\q^0\in\cQ(\mu^0,\tfrac18)$.
\begin{lemma}[Bounds on the barrier parameter]\label{lem.method0.terminal.mu}
    Let $\mu^0>\tfrac{\epsilon}{\beta}$. For either choice of $\alpha$ in \Cref{thm.method0.short.step}, we have $\tfrac{127}{128}\le\sigma<1$.
    After finitely many reductions, the barrier parameter is fixed at a value $\mu$ satisfying
    \begin{eqalign}{eq.method0.terminal.mu}
        \tfrac{\sigma\epsilon}{\beta}&<\mu\le\tfrac{\epsilon}{\beta}.
    \end{eqalign}
\end{lemma}
\begin{myproof}
    It is apparent that $\vartheta_\Phi\ge1$. By \eqref{eq.method0.short.step.factor},
    \begin{eqalign}{}
        0<1-\sigma&=\tfrac1{128\sqrt{\vartheta_\Phi}}\le\tfrac1{128}.
    \end{eqalign}
    Since $\sigma$ is constant, after finitely many reductions, we arrive at some $\mu_+\le\tfrac{\epsilon}{\beta}$. At the last reduction, $\mu>\tfrac{\epsilon}{\beta}$, so we must have
    \begin{eqalign}{}
        \tfrac{\sigma\epsilon}{\beta}&<\sigma\mu=\mu_+\le\tfrac{\epsilon}{\beta}.
    \end{eqalign}
    The proof is complete.
\end{myproof}
We need two estimates for one regularized Newton step at a fixed $\mu$.
First, we bound the length of the step to ensure that the price system remains strictly feasible.
Second, we relate the decrease in $f_\mu$ to the proximity measure after the step.
By summing these decreases, we can bound the number of Newton steps needed to come back to $\cQ(\mu,\tfrac18)$.
\begin{lemma}\label{lem.method0.short.step}
    For either choice of $\alpha$ in \Cref{thm.method0.short.step},
    let $\q\in\intp{\cD}$ with $\chi=\chi(\q,\mu)>\tfrac18$ and take the regularized Newton step $\q_+=\q+\Delta\q$ given by \eqref{eq.update}. The following conditions hold:
    \begin{enumerate}
        \item The step $\Delta\q$ is bounded and $\q_+$ remains feasible, \begin{eqalign}{}
                  \|\Delta\q\|_{\bW}\le\tfrac14\qaq\q_+\in\intp{\cD}.
              \end{eqalign}
        \item Writing $\chi_+=\chi(\q_+,\mu)$, we have
              \begin{eqalign}{eq.method0.recentering.bound}
                  f_\mu(\q)-f_\mu(\q_+)&\ge\tfrac12\alpha\|\Delta\q\|_{\bW}^2
                  \ge\frac{\mu^2\chi_+^2}{8\alpha}.
              \end{eqalign}
    \end{enumerate}
\end{lemma}
The proof of this lemma is relegated to \Cref{sec.appendix.proof.method0.short.step}.
The rest of the proof is structured separately for the two statements of \Cref{thm.method0.short.step}.
For each statement, we show that, after the reduction of $\mu$, the iterate comes back to the neighborhood of the central path.
Hence, we have to calculate the number of reductions to reach $\mu\le\tfrac{\epsilon}{\beta}$ (say $J$) and the number of Newton steps needed after each reduction.

\subsubsection{Proof of statement (1)}
If we only assume that each $v_{i,*}$ satisfies \Cref{asm.individual.primal.scaled.regularity}, the number of Newton steps needed to recenter the iterate depends on the barrier parameter $\mu$.
We first give the following result, the proof of which is relegated to \Cref{sec.appendix.proof.method0.recentering}.
\begin{lemma}\label{lem.method0.recentering}
    Suppose that each $v_{i,*}$ satisfies \Cref{asm.individual.primal.scaled.regularity} and choose $\alpha$ as in statement~(1) of \Cref{thm.method0.short.step}.
    \begin{enumerate}
        \item If $\q\in\cQ(\mu,\tfrac18)$, then $\q\in\cQ(\mu_+,\tfrac16)$.
        \item If $\q\in\cQ(\mu_+,\tfrac16)$, then the iterate comes back to $\cQ(\mu_+,\tfrac18)$ after at most
              \begin{eqalign}{}
                  1+16\sqrt{8\left(2+\tfrac{T_{\varphi_*}}{\mu_+}\right)}
              \end{eqalign}
              Newton steps at $\mu_+$.
    \end{enumerate}
\end{lemma}
Now, we are ready to prove the statement.
\begin{myproof}[Proof of statement (1)]
    Writing $\mu^j$ for the barrier parameter after $j$ reductions, we have $\mu^j=\sigma^j\mu^0$. Since $\sigma$ is constant, the number of reductions is
    \begin{eqalign}{eq.method0.reductions}
        J&=\left\lceil\frac{\log\tfrac{\beta\mu^0}{\epsilon}}{-\log\sigma}\right\rceil.
    \end{eqalign}
    By \Cref{lem.method0.recentering}, after the $j$th reduction, we need at most
    \begin{eqalign}{}
        1+16\sqrt{8\left(2+\tfrac{T_{\varphi_*}}{\mu^j}\right)}
        &\le65+16\sqrt{\tfrac{8T_{\varphi_*}}{\mu^j}}
    \end{eqalign}
    Newton steps to come back to $\cQ(\mu^j,\tfrac18)$.
    Summing over the $J$ reductions and using $\mu^J=\sigma^{J-j}\mu^j$, we obtain
    \begin{eqalign}{eq.method0.short.step.iterations}
        N_\epsilon&\le65J+16\sqrt{\tfrac{8T_{\varphi_*}}{\mu^J}}\sum_{j=1}^J\sqrt\sigma^{J-j}\\
        &\underset{\eqref{eq.method0.terminal.mu}}{\le}65J+\tfrac{16}{1-\sqrt\sigma}\sqrt{\tfrac{8\beta T_{\varphi_*}}{\sigma\epsilon}}.
    \end{eqalign}
    Since $-\log\sigma\ge1-\sigma$ and $1-\sqrt\sigma\ge\tfrac12(1-\sigma)$, we have
    \begin{eqalign}{}
        J&\le1+\tfrac1{1-\sigma}\log\tfrac{\beta\mu^0}{\epsilon}
        \underset{\eqref{eq.method0.short.step.factor}}{=}1+128\sqrt{\vartheta_\Phi}\log\tfrac{\beta\mu^0}{\epsilon},\\
        \tfrac1{1-\sqrt\sigma}&\le\tfrac2{1-\sigma}=256\sqrt{\vartheta_\Phi}.
    \end{eqalign}
    In view of \eqref{eq.method0.short.step.iterations} and $\sigma\ge\tfrac{127}{128}$, this proves \eqref{eq.method0.short.step.complexity}.
\end{myproof}

\subsubsection{Proof of statement (2)}
Under the curvature conditions, we can bound the number of Newton steps needed to recenter the iterate independently of $\mu$.
Indeed, we have the following result, the proof of which is relegated to \Cref{sec.appendix.proof.method0.curvature.recentering}.
\begin{lemma}\label{lem.method0.curvature.recentering}
    Suppose that each $v_{i,*}$ satisfies \Cref{asm.method0.curvature} and choose $\alpha$ as in statement~(2) of \Cref{thm.method0.short.step}.
    \begin{enumerate}
        \item If $\q\in\cQ(\mu,\tfrac18)$, then $\q\in\cQ(\mu_+,\tfrac16)$.
        \item If $\q\in\cQ(\mu_+,\tfrac16)$, then the iterate comes back to $\cQ(\mu_+,\tfrac18)$ after at most $1+16c_{\varphi_*}$ Newton steps at $\mu_+$.
    \end{enumerate}
\end{lemma}
Now, we are ready to prove the statement.
\begin{myproof}[Proof of statement (2)]
    By \Cref{lem.method0.curvature.recentering}, each reduction and at most $1+16c_{\varphi_*}$ Newton steps bring the iterate back to $\cQ(\mu_+,\tfrac18)$.
    Since $\sigma$ is constant, the number of reductions is again given by \eqref{eq.method0.reductions}.
    Using $-\log\sigma\ge1-\sigma$, we obtain
    \begin{eqalign}{eq.method0.short.step.curvature.iterations}
        N_\epsilon&\le(1+16c_{\varphi_*})J
        \le(1+16c_{\varphi_*})\left(1+\tfrac1{1-\sigma}\log\tfrac{\beta\mu^0}{\epsilon}\right)\\
        &\underset{\eqref{eq.method0.short.step.factor}}{=}(1+16c_{\varphi_*})\left(1+128\sqrt{\vartheta_\Phi}\log\tfrac{\beta\mu^0}{\epsilon}\right).
    \end{eqalign}
    In view of \eqref{eq.method0.short.step.curvature.iterations} and $c_{\varphi_*}\ge2$, this proves \eqref{eq.method0.short.step.curvature.complexity}.
    After $j$ reductions and at most $(1+16c_{\varphi_*})j$ Newton steps, we obtain $\q\in\cQ(\mu^j,\tfrac18)$.
\end{myproof}
In either case, after the last reduction and the subsequent Newton steps, we obtain $\q\in\cQ(\mu,\tfrac18)$ for some $\mu\le\tfrac{\epsilon}{\beta}$ by \eqref{eq.method0.terminal.mu}.
We solve \eqref{eq.method0.residual} to compute the proximity measure $\chi(\q,\mu)$ once after each reduction, and once after each Newton step.
Hence, the total number of such systems solved in the main phase is $J+N_\epsilon$.
In view of \eqref{eq.method0.reductions}, this proves the last assertion of \Cref{thm.method0.short.step}.

\subsection{\texorpdfstring{Proof of \Cref{thm.method0.recovery}}{Proof of the approximate equilibrium theorem}}\label{sec.method0.recovery.proof}

Let us recall the objective function in \eqref{eq.price.problem},
\begin{eqalign}{}
    \varphi_*(\q)&=\inner{\1}{\bpi}+\smallsum_{i\in[m]}w_i v_{i,*}(\tfrac{\p_i}{w_i}),\qquad \p_i=[\bpi;\t_i].
\end{eqalign}
By \Cref{thm.lindahl.characterization,lem.individual.conjugacy}, a Lindahl equilibrium at positive prices is characterized by
\begin{eqalign}{}
    \x_i+w_i\nabla v_{i,*}(\p_i)&=\zero,\qquad i\in[m],\\
    \cC\ni\delta(\z)&\perp\zeta(\q)\in\cC_*,
\end{eqalign}
where $\x_i=[\s_i;\y]$.
The crux of the proof is to show that the allocation $\x_i$ recovered by \eqref{eq.method0.recovery} dominates the demand $-w_i\nabla v_{i,*}(\p_i)$ componentwise, and the value of the difference at $\p_i$ is bounded.
Since the demand exhausts the budget, this value is precisely $\inner{\p_i}{\x_i}-w_i$.
Thus, for the pair $(\z,\q)$ returned by \Cref{alg.method0.short.step}, we consider the following approximate KKT conditions:
\begin{subalign}{eq.method0.recovery.targets}
    \delta(\z)\in\intp{\cC},\qquad \zeta(\q)&\in\intp{\cC_*},\label{eq.method0.recovery.target.feasibility}\\
    {\x_i+w_i\nabla v_{i,*}(\p_i)}&\ge\zero,\qquad i\in[m],\label{eq.method0.recovery.target.demand}\\
    0\le\inner{\p_i}{{\x_i+w_i\nabla v_{i,*}(\p_i)}}&\le\epsilon,\qquad i\in[m],\label{eq.method0.recovery.target.budget}\\
    0\le\inner{\delta(\z)}{\zeta(\q)}&\le\epsilon.\label{eq.method0.recovery.target.supply}
\end{subalign}
These conditions are motivated by the approximate optimality conditions for non-Lipschitz conic optimization problems \citep{heNewtoncgBasedBarrier2023,dvurechenskyHessianBarrierAlgorithms2024}.
We first establish primal-dual feasibility in \Cref{sec.method0.recovery.feasibility}.
Next, we prove \eqref{eq.method0.recovery.target.demand} in \Cref{sec.method0.recovery.individual}.
Finally, in \Cref{sec.method0.recovery.complementarity}, we bound each agent's budget error and the planner's excess cost.

\subsubsection{Primal-dual feasibility}\label{sec.method0.recovery.feasibility}
At termination, $\q\in\intp{\cD}$, so $\v=\zeta(\q)\in\intp{\cC_*}$.
By \eqref{eq.def.method0.vAPhi}, \eqref{eq.method0.residual} and the stopping test,
\begin{eqalign}{eq.method0.recovery.step.bounds}
    \|\bD^\inv\h\|^2+\|(\nabla\zeta)^\top\h\|_{\nabla^2B_*(\v)}^2&=\chi(\q,\mu)^2\le\tfrac1{64}.
\end{eqalign}
The private allocations in \eqref{eq.method0.recovery} sum to $\1-\r$, so
\begin{eqalign}{eq.method0.recovery.primal.variable}
    \delta(\z)&=[\r;\y]=-\mu\left(\nabla B_*(\v)-\nabla^2B_*(\v)(\nabla\zeta)^\top\h\right).
\end{eqalign}
The conjugate barrier
\begin{eqalign}{eq.method0.recovery.conjugate.barrier}
    B(\a)&:=\sup_{\v\in\intp{\cC_*}}\left\{-\inner{\a}{\v}-B_*(\v)\right\},\qquad\a\in\intp{\cC},
\end{eqalign}
is a $\vartheta_B$-\LHSCB{} for $\cC$ \citep{nesterovInteriorpointPolynomialAlgorithms1994}.
By logarithmic homogeneity and conjugacy (cf. \cite{nesterovSelfscaledBarriersInteriorpoint1997}),
\begin{eqalign}{eq.method0.recovery.conjugate.scaling}
    \nabla^2B(-\mu\nabla B_*(\v))&=\mu^{-2}\nabla^2B(-\nabla B_*(\v))
    =\mu^{-2}\left(\nabla^2B_*(\v)\right)^\inv.
\end{eqalign}
By \eqref{eq.method0.recovery.primal.variable} and \eqref{eq.method0.recovery.step.bounds},
\begin{eqalign}{}
    \left\|\delta(\z)+\mu\nabla B_*(\v)\right\|_{(\nabla^2B_*(\v))^\inv}
    &=\mu\|(\nabla\zeta)^\top\h\|_{\nabla^2B_*(\v)}\le\tfrac18\mu<\mu.
\end{eqalign}
Thus $\delta(\z)$ lies in the Dikin ellipsoid of $B$ centered at $-\mu\nabla B_*(\v)$, and hence in $\intp{\cC}$, proving \eqref{eq.method0.recovery.target.feasibility}. \myqed

\subsubsection{Individual-level primal feasibility}\label{sec.method0.recovery.individual}
Define the demand residual
\begin{eqalign}{eq.defin.remainders}
    \e_\delta&:=\nabla\varphi_*(\q)-\nabla\zeta\delta(\z).
\end{eqalign}
By the block structure of $\nabla\zeta$ and \eqref{eq.price.objective},
\begin{eqalign}{eq.method0.recovery.individual.blocks}
    \nabla\zeta\delta(\z)&=[\r;-\y;\ldots;-\y],\\
    (\e_\delta)_i&=\y+w_i(\nabla v_{i,*}(\p_i))_{\subl},\qquad i\in[m],\\
    (\e_\delta)_0&=\1+\smallsum_{i\in[m]}w_i(\nabla v_{i,*}(\p_i))_{\subf}-\r.
\end{eqalign}
Substituting \eqref{eq.method0.recovery.primal.variable} into \eqref{eq.defin.remainders}, we obtain
\begin{eqalign}{eq.method0.recovery.newton.identity}
    \e_\delta&=\nabla\varphi_*(\q)+\mu\nabla\zeta\left(\nabla B_*(\v)-\nabla^2B_*(\v)(\nabla\zeta)^\top\h\right)\\
    &=\nabla f_\mu(\q)+\mu\bD^\inv\1-\mu\nabla\zeta\nabla^2B_*(\v)(\nabla\zeta)^\top\h\\
    &\underset{\eqref{eq.method0.residual}}{=}\mu\bD^\inv(\1+\bD^\inv\h).
\end{eqalign}
Since $\|\bD^\inv\h\|_\infty\le\tfrac18$ by \eqref{eq.method0.recovery.step.bounds}, we have
\begin{eqalign}{eq.method0.recovery.slack.positive}
    \tfrac78\mu\1&\le\bD\e_\delta\le\tfrac98\mu\1.
\end{eqalign}
Thus $\e_\delta>\zero$.
In view of \eqref{eq.method0.recovery.individual.blocks} and \eqref{eq.method0.recovery}, each agent's residual satisfies
\begin{eqalign}{eq.method0.recovery.individual.positive}
    \x_i+w_i\nabla v_{i,*}(\p_i)&=\begin{bmatrix}\tfrac1m(\e_\delta)_0\\(\e_\delta)_i\end{bmatrix}>\zero,\qquad i\in[m].
\end{eqalign}
This proves \eqref{eq.method0.recovery.target.demand}.
Since $-w_i\nabla v_{i,*}(\p_i)\ge\zero$ by \Cref{lem.individual.euler}, we also have $\z\in\real_+^N$. \myqed

\subsubsection{Complementarity and budget}\label{sec.method0.recovery.complementarity}
By logarithmic homogeneity of $B_*$ and \Cref{lem.individual.euler}, we have
\begin{eqalign}{eq.method0.recovery.euler.identities}
    \inner{\v}{\nabla B_*(\v)}&=-\vartheta_B,\qquad \nabla^2B_*(\v)\v=-\nabla B_*(\v),\\
    \inner{\p_i}{\nabla v_{i,*}(\p_i)}&=-1,\qquad i\in[m].
\end{eqalign}
In particular, $\|\v\|_{\nabla^2B_*(\v)}^2=\vartheta_B$.
By feasibility, \eqref{eq.method0.recovery.primal.variable} and \eqref{eq.method0.recovery.step.bounds},
\begin{eqalign}{eq.method0.recovery.production.complementarity}
    0\le\inner{\delta(\z)}{\zeta(\q)}
    &=\mu\vartheta_B+\mu\inner{\v}{\nabla^2B_*(\v)(\nabla\zeta)^\top\h}\\
    &\le\mu\left(\vartheta_B+\sqrt{\vartheta_B}\|(\nabla\zeta)^\top\h\|_{\nabla^2B_*(\v)}\right)\\
    &\le\mu\left(\vartheta_B+\tfrac18\sqrt{\vartheta_B}\right)\le\mu\beta.
\end{eqalign}
Similarly, by \eqref{eq.method0.recovery.individual.positive} and \eqref{eq.method0.recovery.euler.identities}, for every $i\in[m]$,
\begin{eqalign}{eq.method0.recovery.individual.complementarity}
    0\le\inner{\p_i}{\x_i}-w_i
    &=\inner{\p_i}{\x_i+w_i\nabla v_{i,*}(\p_i)}\\
    &=\tfrac1m\inner{\bpi}{(\e_\delta)_0}+\inner{\t_i}{(\e_\delta)_i}\\
    &\underset{\eqref{eq.method0.recovery.slack.positive}}{\le}
    \tfrac98\mu\left(\tfrac{n-d}{m}+d\right)\le\mu\beta.
\end{eqalign}
By \eqref{eq.method0.cutoff} and \eqref{eq.method0.terminal.mu}, both errors are at most $\mu\beta\le\epsilon$.
This proves \eqref{eq.method0.recovery.target.budget} and \eqref{eq.method0.recovery.target.supply}. \myqed

\begin{myproof}[Proof of \Cref{thm.method0.recovery}]
    By \Cref{lem.individual.conjugacy}, $-w_i\nabla v_{i,*}(\p_i)$ maximizes $u_i$ over $\cB_i(\p_i)$.
    Since $\x_i$ dominates this demand by \eqref{eq.method0.recovery.target.demand}, monotonicity implies $u_i(\x_i)\ge u_i(\x')$ for every $\x'\in\cB_i(\p_i)$.
    Together with feasibility in \eqref{eq.method0.recovery.target.feasibility} and the bounds in \eqref{eq.method0.recovery.production.complementarity} and \eqref{eq.method0.recovery.individual.complementarity}, this proves the claim.
\end{myproof}

\subsection{Computing the Newton systems}\label{sec.method0.newton.system}
Write $\bA=\bD\nabla\zeta\in\real^{M\times n}$.
By \eqref{eq.method0.dual.barrier} and \eqref{eq.method0.scaled.gradient.hessian},
\begin{eqalign}{}
    \g_{\mu}&=\bD\nabla\varphi_*+\mu\bA\nabla B_*-\mu\1,\\
    \bH_{\mu+\alpha}&=\bG_{\mu+\alpha}+(\mu+\alpha)\bA\nabla^2B_*\bA^\top,\\
    \bG_{\mu+\alpha}&:=\bD\nabla^2\varphi_*\bD+(\mu+\alpha)\bI.
\end{eqalign}
With the auxiliary vector $\blambda:=(\mu+\alpha)\nabla^2B_*\bA^\top\d\in\real^n$, \eqref{eq.method0.scaled.newton.direction} is equivalent to
\begin{eqalign}{}
    \begin{bmatrix}
        \bG_{\mu+\alpha} & \bA                                                 \\
        \bA^\top         & -\tfrac{1}{\mu+\alpha}\left(\nabla^2B_*\right)^\inv
    \end{bmatrix}
    \begin{bmatrix}\d\\\blambda\end{bmatrix}
    &=\begin{bmatrix}-\g_{\mu}\\\zero\end{bmatrix}.
\end{eqalign}
Since $\bG_{\mu+\alpha}\succeq(\mu+\alpha)\bI$ and $\nabla^2B_*\succ\zero$, the augmented system has a unique solution (see, for example, \citet{benziNumericalSolutionSaddle2005}).
We eliminate $\d$ from the first block and solve for $\blambda$ in the second block.
Define
\begin{eqalign}{}
    \bM&:=\tfrac{1}{\mu+\alpha}\left(\nabla^2B_*\right)^\inv+\bA^\top\bG_{\mu+\alpha}^\inv\bA.
\end{eqalign}
We then compute
\begin{eqalign}{eq.method0.newton.condensed.system}
    \bM\blambda&=-\bA^\top\bG_{\mu+\alpha}^\inv\g_{\mu},\\
    \d&=-\bG_{\mu+\alpha}^\inv\left(\g_{\mu}+\bA\blambda\right).
\end{eqalign}
The matrix $\bM$ is positive definite and has dimension $n$, independent of the number of agents.

\subsubsection{Decomposing the inverse operators}\label{sec.method0.inverse.newton}\label{sec.method0.decentralized}
\begin{figure}[!htbp]
    \centering
    \resizebox{0.8\linewidth}{!}{%
        \begin{tikzpicture}[
            operation/.style={draw=black!60,fill=black!2,rounded corners=2pt,align=center,inner xsep=5pt,inner ysep=6pt,minimum height=2.8cm,font=\small},
            flow/.style={-{Stealth[length=2mm]},semithick}
            ]
            \node[operation] (agents) {
                \textbf{Agent operations}\\[6pt]
                Compute $\bQ_i,{\bJ_i},{\bK_i},\a_i,\b_i$\\[3pt]
                by \eqref{eq.method0.local.blocks}
            };
            \node[operation,right=0.9cm of agents] (planner) {
                \textbf{planner (collective) operations}\\[6pt]
                Collect $\bQ,{\bJ},\bT,\a,\b$ by \eqref{eq.method0.aggregation}\\[3pt]
                Solve for $\blambda$ by \eqref{eq.method0.collective.solve}\\[3pt]
                Recover $\d_0$ by \eqref{eq.method0.common.direction.recovery}
            };
            \node[operation,right=1.5cm of planner] (recovery) {
                \textbf{Recovery}\\[6pt]
                Recover $\d_i$ by \eqref{eq.method0.agent.direction.recovery}
            };
            \draw[flow] (agents.east) -- node[above,font=\scriptsize] {send} (planner.west);
            \draw[flow] (planner.east) -- node[above,font=\scriptsize] {broadcast} node[below,font=\scriptsize] {$[\blambda_{\subl};\d_0]$} (recovery.west);
        \end{tikzpicture}%
    }
    \caption{Agent and planner operations for one regularized Newton direction.}
    \label{fig.method0.agent.planner}
\end{figure}
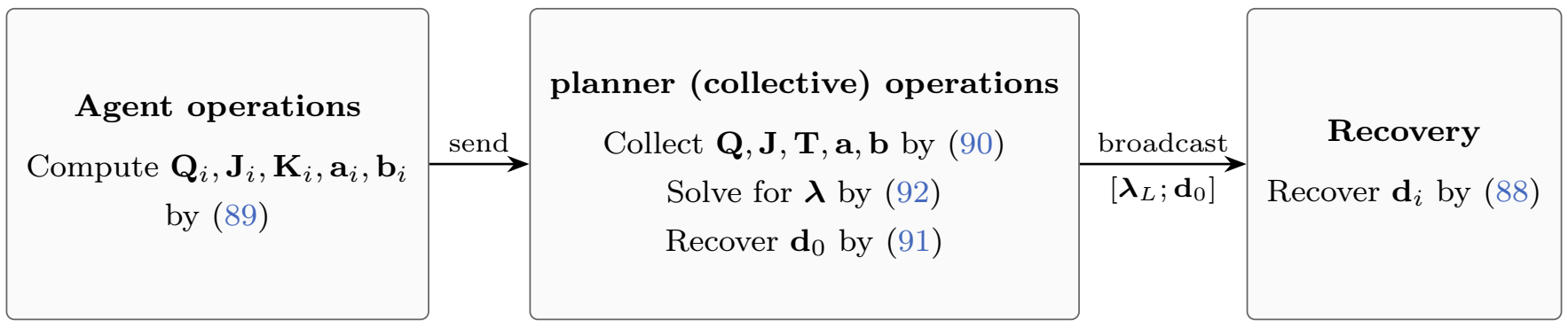

The key operations in \eqref{eq.method0.newton.condensed.system} involve the inverse operator $\bG_{\mu+\alpha}^\inv$.
We will take advantage of its block structure to form both $\bM$ and the right-hand side.
\begingroup
Following \eqref{eq.individual.scaled.hessians}, write
\begin{eqalign}{}
    \bPi&:=\diag(\bpi),\qquad \bT_i:=\diag(\t_i),\qquad \bP_i:=\diag(\p_i),\\
    \bB_{v_{i,*}}&:=\bP_i\nabla^2v_{i,*}(\p_i)\bP_i.
\end{eqalign}
Logarithmic homogeneity and \eqref{eq.price.objective} imply
\begin{eqalign}{}
    \nabla^2\left[w_i v_{i,*}\left(\tfrac1{w_i}\p_i\right)\right]&=\tfrac1{w_i}\nabla^2v_{i,*}\left(\tfrac1{w_i}\p_i\right)=w_i\nabla^2v_{i,*}(\p_i).
\end{eqalign}
Thus, the matrix $\bG_{\mu+\alpha}$ has the block arrow form
\endgroup
\begin{eqalign}{}
    \bG_{\mu+\alpha}&=
    \begin{bmatrix}
        \bL_0  & \bR_1^\top & \cdots & \bR_m^\top \\
        \bR_1  & \bL_1      & \cdots & \zero      \\
        \vdots & \vdots     & \ddots & \vdots     \\
        \bR_m  & \zero      & \cdots & \bL_m
    \end{bmatrix},
    \quad\text{where}\quad
    \left\{
    \begin{array}{l}
        \bL_i:={w_i(\bB_{v_{i,*}})_{\subl\subl}}+(\mu+\alpha)\bI, \\[2pt]
        \bR_i:={w_i(\bB_{v_{i,*}})_{\subl\subf}},                 \\[2pt]
        \bL_0:={\smallsum_{i\in[m]}w_i(\bB_{v_{i,*}})_{\subf\subf}}+(\mu+\alpha)\bI.
    \end{array}\right.
\end{eqalign}
Here, $\bL_i\in\real^{d\times d}$, $\bR_i\in\real^{d\times(n-d)}$, and $\bL_0\in\real^{(n-d)\times(n-d)}$ are the personalized public, cross public-private, and common private price blocks, respectively.
Using the same ordering, the matrix $\bA$ and the auxiliary vector $\blambda$ are partitioned as
\begin{eqalign}{}
    \bA&=\bD\nabla\zeta=
    \begin{bmatrix}
        \bPi   & \zero  \\
        \zero  & -\bT_1 \\
        \vdots & \vdots \\
        \zero  & -\bT_m
    \end{bmatrix},\qquad \blambda=\begin{bmatrix}\blambda_{\subf}\\\blambda_{\subl}\end{bmatrix}\in\real^{n-d}\times\real^d.
\end{eqalign}
The augmented system consists of agent-wise and collective equations.
Individually, we have
\begin{eqalign}{}
    \forall i\in[m],\quad \bL_i\d_i+\bR_i\d_0-\bT_i\blambda_{\subl}&=-(\g_{\mu})_i,
\end{eqalign}
and collectively, we obtain
\begin{eqalign}{eq.method0.collective.newton.system}
    \bL_0\d_0+\smallsum_i\bR_i^\top\d_i+\bPi\blambda_{\subf}&=-(\g_{\mu})_0,\\
    \begin{bmatrix}\bPi\d_0\\-\smallsum_i\bT_i\d_i\end{bmatrix}&=\tfrac{1}{\mu+\alpha}\left(\nabla^2B_*\right)^\inv\blambda.
\end{eqalign}
The strategy is to eliminate the personalized price directions $\d_i$ locally, solve the collective system for $\blambda$, and recover the directions from the shared quantities $[\blambda_{\subl};\d_0]$.
\Cref{fig.method0.agent.planner} summarizes these three major steps.

\myparagraph{Agent-level operations.}
Since $\bL_i\succeq(\mu+\alpha)\bI$, the agent equation determines the personalized price direction
\begin{eqalign}{eq.method0.agent.direction.recovery}
    \d_i&=\bL_i^\inv\left(\bT_i\blambda_{\subl}-\bR_i\d_0-(\g_{\mu})_i\right).
\end{eqalign}
Each agent forms the following quantities for the planner
\begin{eqalign}{eq.method0.local.blocks}
    \bQ_i&:=\bT_i\bL_i^\inv\bT_i,\qquad {\bJ_i}:=\bT_i\bL_i^\inv\bR_i,\\
    {\bK_i}&:={w_i(\bB_{v_{i,*}})_{\subf\subf}}-\bR_i^\top\bL_i^\inv\bR_i,\\
    \a_i&:=\bT_i\bL_i^\inv(\g_{\mu})_i,\qquad \b_i:=\bR_i^\top\bL_i^\inv(\g_{\mu})_i.
\end{eqalign}
All applications of $\bL_i^\inv$ use the same factorization of $\bL_i$.

\myparagraph{The collective operations.}
The planner aggregates the agents' contributions as
\begin{eqalign}{eq.method0.aggregation}
    \bQ&:=\smallsum_i\bQ_i,\qquad {\bJ}:=\smallsum_i{\bJ_i},\qquad \bT:=(\mu+\alpha)\bI+\smallsum_i{\bK_i}=\bL_0-\smallsum_i\bR_i^\top\bL_i^\inv\bR_i,\\
    \a&:=\smallsum_i\a_i,\qquad \b:=-(\g_{\mu})_0+\smallsum_i\b_i,\qquad \bE:=\begin{bmatrix}\bPi\\{\bJ}\end{bmatrix}.
\end{eqalign}
After substitution of \eqref{eq.method0.agent.direction.recovery}, the collective equations \eqref{eq.method0.collective.newton.system} become
\begin{eqalign}{}
    \bT\d_0+\bE^\top\blambda&=\b,\\
    \left(\tfrac{1}{\mu+\alpha}\left(\nabla^2B_*\right)^\inv+\begin{bmatrix}\zero&\zero\\\zero&\bQ\end{bmatrix}\right)\blambda-\bE\d_0&=\begin{bmatrix}\zero\\\a\end{bmatrix}.
\end{eqalign}
The matrix $\bT$ is positive definite because it is the Schur complement of $\operatorname{diag}(\bL_1,\ldots,\bL_m)$ in $\bG_{\mu+\alpha}\succ\zero$.
The first equation therefore determines the common price direction
\begin{eqalign}{eq.method0.common.direction.recovery}
    \d_0&=\bT^\inv(\b-\bE^\top\blambda).
\end{eqalign}
Substitution into the second equation yields the $n$-dimensional system \eqref{eq.method0.newton.condensed.system} in the form
\begin{eqalign}{eq.method0.collective.solve}
    \bM&=\tfrac{1}{\mu+\alpha}\left(\nabla^2B_*\right)^\inv+\begin{bmatrix}\zero&\zero\\\zero&\bQ\end{bmatrix}+\bE\bT^\inv\bE^\top,\\
    \bM\blambda&=[\zero;\a]+\bE\bT^\inv\b.
\end{eqalign}
The planner solves for $\blambda$, recovers $\d_0$ from \eqref{eq.method0.common.direction.recovery} and broadcasts $[\blambda_{\subl};\d_0]$ to the agents.

\myparagraph{Recovery.}
Each agent recovers $\d_i$ from \eqref{eq.method0.agent.direction.recovery}.
Together with $\d_0$, these directions form the solution $\d$ of \eqref{eq.method0.scaled.newton.direction}.
In summary, given the gradient and Hessian evaluations, one regularized Newton step requires the following operations.
\begin{itemize}
    \item Each agent $i$ factors $\bL_i\in\real^{d\times d}$ and forms the matrices and vectors in \eqref{eq.method0.local.blocks}, at a cost of $\cO(d^3+nd(n-d)+(n-d)^2)$ operations.
          Once the planner returns $\blambda_{\subl}$ and $\d_0$, agent $i$ reuses this factorization to recover $\d_i$ in $\cO(nd)$ operations.
    \item The planner uses $\cO(mn^2)$ operations to sum the agents' contributions as in \eqref{eq.method0.aggregation}.
          In $\cO(n^3)$ further operations it factors $\nabla^2B_*\in\real^{n\times n}$ and $\bT\in\real^{(n-d)\times(n-d)}$, forms and factors $\bM\in\real^{n\times n}$, and solves for $\blambda$ and $\d_0$.
\end{itemize}
\begin{remark}[Computing the proximity measure.]
    In scaled coordinates, \eqref{eq.method0.residual} becomes
    \begin{eqalign}{}
        \mu\left(\bI+\bA\nabla^2B_*\bA^\top\right)\bD^\inv\h
        &=\g_\mu.
    \end{eqalign}
    For this system, take $\blambda=\mu\nabla^2B_*(\v)(\nabla\zeta)^\top\h$.
    Eliminating $\bD^\inv\h$ gives the planner's system and the recovery formula
    \begin{eqalign}{eq.method0.residual.condensed.system}
        \left((\nabla^2B_*)^\inv+\bA^\top\bA\right)\blambda
        &=\bA^\top\g_\mu,\\
        \mu\bD^\inv\h&=\g_\mu-\bA\blambda,\qquad
        \mu\chi(\q,\mu)^2=\inner{\g_\mu}{\bD^\inv\h}.
    \end{eqalign}
    To form this system, the planner uses
    \begin{eqalign}{}
        \bA^\top\bA
        &=\begin{bmatrix}\bPi^2&\zero\\\zero&\smallsum_i\bT_i^2\end{bmatrix},\qquad
        \bA^\top\g_\mu
        =\begin{bmatrix}\bPi(\g_\mu)_0\\-\smallsum_i\bT_i(\g_\mu)_i\end{bmatrix}.
    \end{eqalign}
    Once the planner broadcasts $\blambda_{\subl}$, each agent computes its own block and its contribution to the inner product in \eqref{eq.method0.residual.condensed.system}.
    At termination, the planner uses the same $\blambda$ to recover $[\r;\y]=\blambda-\mu\nabla B_*(\v)$.
\end{remark}
Hence, the total number of arithmetic operations per Newton step is $\cO\big(m(d^3+nd(n-d)+(n-d)^2)+n^3\big)$, compared with $\cO(M^3)$ for directly factorizing the original system.
Given $\g_\mu$ and $\nabla^2B_*$, computing the proximity measure $\chi(\q,\mu)$ by \eqref{eq.method0.residual.condensed.system} requires $\cO(mn+n^3)$ arithmetic operations.
\space
\section{The primal-dual algorithm for the conic model of preferences}\label{sec.interior.point.method.conic}
In this section, we discuss how to compute a Lindahl equilibrium under the conic model as described in \Cref{sec.correspondence.preference.cone}.
By reformulating \eqref{eq.primal.problem} as a standard linear conic program, we can apply a general-purpose interior-point algorithm for the non-symmetric cones \citep{pappInteriorpointAlgorithmsFull2025}.
Thus, the iteration complexity depends on the size of the barrier parameters.
Similar as the dual algorithm, we show that the Newton directions of a primal-dual algorithm can be decomposed into agent-level operations and collective ones by the planner.

\subsection{Setup}\label{sec.correspondence.lindahl}
Throughout this section, we make the following assumption.
\begin{assumption}\label{asm.method2.regularity}
    \Cref{asm.production.technology,asm.regular.preferences,asm.preference.cone.barrier} hold, and the gradients and Hessians of $U_1,\ldots,U_m$ can be evaluated.
    The cone $\cC$ admits a $\vartheta_B$-logarithmically homogeneous self-concordant barrier $B:\intp{\cC}\to\real$ with $\vartheta_B>0$, whose gradient and Hessian can be evaluated.
\end{assumption}

\subsubsection{Reformulation as a linear conic program}
Now we reformulate the problem \eqref{eq.primal.problem} as a standard linear conic program. To do so, for each $i\in[m]$, we introduce $\y_i \in \real_+^d$ as agent $i$'s personal provision of the public good, which should agree with $\y$. Then the welfare program in the primal space is equivalent to the following linear conic program:
\begin{eqalign}{eq.correspondence.primal.problem}
    \min\quad &\inner{\1}{\y}-\sum_{i\in[m]}w_i\ell_i\\
    \st\quad &[\s_i; \y_i; \theta_i]\in\cU_i,\quad [\eta_i;\xi_i;\ell_i]\in\cE,\qquad i\in[m],\\
    &\y_i = \y, \quad \eta_i = \theta_i, \quad \xi_i = 1, \quad i\in[m], \\
    &\r = \1 - \sum_{i\in[m]}\s_i, \quad [\r; \y]\in\cC.
\end{eqalign}
where $\cE$ is the exponential cone:
\begin{eqalign}{}
    \cE&:=\Big\{[a;b;c]\in\real^3:b>0,\ a\ge b\exp(\tfrac cb)\Big\} \cup \Big\{[a;0;c]:a\ge0,\ c\le0\Big\}.
\end{eqalign}
Since $w_i>0$, every optimum satisfies $\ell_i=\log\theta_i$ and $\theta_i=u_i(\x_i)$.
We can summarize the variables of \eqref{eq.correspondence.primal.problem} as $\v=[\v_0;\v_1;\ldots;\v_m]$ where
\begin{eqalign}{eq.method2.lifted.coordinates}
    \v_0&:=[\r;\y]\in\real^n,\quad \v_i:=[\s_i;\y_i;\theta_i;\eta_i;\xi_i;\ell_i]\in\real^{n+4}, ~\forall i\in[m].
\end{eqalign}
Thus, we have $\v \in \cK=\cC\times\prod_{i\in[m]}(\cU_i\times\cE)$.
Notice that the exponential cone $\cE$ admits the following $3$-\LHSCB{}; see, for example, \cite{dahlPrimaldualInteriorpointAlgorithm2022}:
\begin{eqalign}{}
    E(a,b,c)&:=-\log\left(b\log\tfrac ab-c\right)-\log b-\log a.
\end{eqalign}
To proceed, we write the problem in standard form as
\begin{eqalign}{eq.method2.standard.form}
    \min\quad &\inner{\c}{\v} \\
    \st\quad &\bA\v=\b, \quad \v\in\cK.
\end{eqalign}
Here, we setup the data $(\c,\bA,\b)$ in the following way,
\begin{eqalign}{}
    \c&:=[\c_0;\c_1;\ldots;\c_m],\qquad \c_0:=[\zero_{n-d};\1_d],\qquad \c_i:=[\zero_{n+3};-w_i].
\end{eqalign}
and
\begingroup
\begin{eqalign}{eq.method2.constraint.matrix}
    \bA&:=\begin{bmatrix}
        \bA_0  & \bA_1  & \cdots & \bA_1  \\
        \bD_0  & \bD_1  & \cdots & \zero  \\
        \vdots & \vdots & \ddots & \vdots \\
        \bD_0  & \zero  & \cdots & \bD_1
    \end{bmatrix},\qquad
    \b:=\begin{bmatrix}
        -\1_{n-d}      \\
        [\zero_d;0;-1] \\
        \vdots         \\
        [\zero_d;0;-1]
    \end{bmatrix},%
\end{eqalign}
\endgroup
where except for the first row block, there are $m$ row blocks in $\bA$. The submatrices are defined as follows (the subscript indicates the dimension):
\begingroup
\begin{eqalign}{}
    \begin{array}{ll}
        \bA_0 :=\begin{bmatrix}-\bI_{n-d}&\zero_{(n-d)\times d}\end{bmatrix}, & \bA_1 :=\begin{bmatrix}-\bI_{n-d}&\zero_{(n-d)\times d}&\zero_{(n-d)\times 4}\end{bmatrix}, \\[0.5em]
        \bD_0 :=\begin{bmatrix}
                    \zero_{d\times(n-d)} & \bI_d        \\
                    \zero_{n-d}^\top     & \zero_d^\top \\
                    \zero_{n-d}^\top     & \zero_d^\top
                \end{bmatrix},
                                                                              & \bD_1 :=\begin{bmatrix}
                                                                                            \zero_{d\times(n-d)} & -\bI_d       & \zero_d & \zero_d & \zero_d & \zero_d \\
                                                                                            \zero_{n-d}^\top     & \zero_d^\top & 1       & -1      & 0       & 0       \\
                                                                                            \zero_{n-d}^\top     & \zero_d^\top & 0       & 0       & -1      & 0
                                                                                        \end{bmatrix}.
    \end{array}
\end{eqalign}
\endgroup
So, $\bA$ has full row rank and, has an angular form that preserves the block structure of the equilibrium problem.
The size of matrix $\bA$ is $(M+2m)\times(n+m(n+4))$ where $M=n-d+md$. For simplicity of notations, the size of matrices $(\bA_0,\bA_1,\bD_0,\bD_1)$ are omitted and can be inferred from the right-hand-side $\b$ and $\v$.
It is helpful to investigate the dual problem. Let the Lagrangian multiplier be $\bomega=[\bomega_0;\bomega_1;\ldots;\bomega_m]$, following the same row blocks of $\bA$, viz.
\begin{eqalign}{}
    \bomega_0&:=\bpi\in\real^{n-d},\qquad \bomega_i:=[\t_i;\lambda_i;\beta_i]\in\real^{d+2}.
\end{eqalign}
Besides, let the slack variable be $\h=[\h_0;\h_1;\ldots;\h_m] \in \cK_*$ in the same size of $\v$.
This specifies the dual problem
\begin{eqalign}{}
    \max\quad &\inner{\b}{\bomega}\\
    \st\quad &\bA^\top\bomega+\h=\c,\quad\h\in\cK_*.
\end{eqalign}
Using the block structure of $(\c,\bA, \b)$, a dual feasible solution satisfies the following conditions:
\begin{eqalign}{}
    \bpi_i&=\bpi,\qquad i\in[m],\\
    \h_0&=[\bpi;\1-\smallsum_{i\in[m]}\t_i]=\zeta(\q) \in \cC_*, \\
    \forall i\in[m], \quad \h_i&=[\underbrace{\bpi_i;\t_i;-\lambda_i}_{\widehat \p_i};\lambda_i;\beta_i;-w_i]=[\widehat\p_i;\lambda_i;\beta_i;-w_i] \in \cU_{i,*} \times \cE_*.
\end{eqalign}
In the dual program, each agent $i$ has an own copy of ``market price'' for the private goods: $\bpi_i=(\h_i)_{1:n-d}\in\real_+^{n-d}$, which reaches to an agreement, $\bpi_i = \bpi$, if $[\bomega; \h_1; ...; \h_m]$ is feasible.
We will later find both programs useful when we apply a primal-dual algorithm.

\subsection{Overview of the algorithm}\label{sec.method2.overview}
We briefly discuss the primal-dual method introduced in \citet{pappInteriorpointAlgorithmsFull2025}.
The method only assumes access to barrier functions of the primal cone $\cK$ (i.e., for $\cU_{1},\ldots,\cU_{m},\cC$), while avoiding the knowledge of the barrier for the dual cone, which can be difficult for $\cU_i$ in many cases.
To proceed, we consider the strictly feasible primal-dual set
\begin{eqalign}{}
    \rF&:=\left\{[\v;\bomega;\h]\in\intp{\cK}\times\real^{M+2m}\times\intp{\cK_*}:\bA\v=\b,\ \bA^\top\bomega+\h=\c\right\}.
\end{eqalign}
The cone $\cK$ admits the $\vartheta_K$-\LHSCB{}
\begin{eqalign}{eq.method2.product.cone}
    K(\v)&:=B(\r,\y)+\sum_{i\in[m]}\left(U_i(\s_i,\y_i,\theta_i)+E(\eta_i,\xi_i,\ell_i)\right),\\
    \vartheta_K&:=\vartheta_B+\smallsum_{i\in[m]}\vartheta_{U_i}+3m.
\end{eqalign}
The central path is parameterized by $\mu>0$ through
\begin{eqalign}{}
    [\v;\bomega;\h]&\in\rF,\qquad \h+\mu\nabla K(\v)=\zero.
\end{eqalign}
Thus, we form a homotopy path to the optimal solution as $\mu\to0$.
Also, we consider the neighborhood of the central path
\begin{eqalign}{}
    \cQ(\mu,Q)&:=\left\{[\v;\bomega;\h]\in\rF:\tfrac1\mu\left\|\h+\mu\nabla K(\v)\right\|_{[\nabla^2K(\v)]^{-1}}\le Q\right\},\qquad Q\in(0,1).
\end{eqalign}
We present the procedure in \Cref{alg.method2.primal.dual}, in which we update the allocation and price system simultaneously.
\begin{myalgo}[alg.method2.primal.dual]{A feasible primal-dual algorithm with full Newton steps}
    \small
    \KwIn{$0<\epsilon<1$, $\mu^0>0$, $0<Q\le\tfrac14$.}
    \tcp{Initialization}
    Initialize $[\v;\bomega;\h]$ satisfying: $[\v^0;\bomega^0;\h^0] \in\cQ(\mu^0,Q)$\;
    Set $\mu\gets\mu^0$ and $\sigma\gets1-\tfrac{Q}{2(\sqrt{\vartheta_K}+1)}$\;
    \tcp{Main phase}
    \While{$\cR(\v,\bomega,\h)>\epsilon$}{
        Compute $[\Delta\v;\Delta\bomega;\Delta\h]$ from \eqref{eq.method2.newton.system}\;
        Update $[\v;\bomega;\h]$ and $\mu$ with \eqref{eq.method2.stepsize}\;
    }
    \KwOut{$[\v;\bomega;\h]$.}
\end{myalgo}
The algorithm starts from a strictly feasible point such that $[\v^0;\bomega^0;\h^0] \in\cQ(\mu^0,Q).$
Obtaining such a point has been \begingroup thoroughly\endgroup{} discussed in \cite[\S 4]{pappInteriorpointAlgorithmsFull2025}, also see \cite{nesterovInteriorpointPolynomialAlgorithms1994,nesterovInfeasiblestartPrimaldualMethods1999}.
Starting from an iterate in $\cQ(\mu,Q)$, we consider the following Newton step at the current $\mu$:
\begin{eqalign}{eq.method2.newton.system}
    \bA\Delta\v&=\zero,\\
    \bA^\top\Delta\bomega+\Delta\h&=\zero,\\
    \mu\nabla^2K(\v)\Delta\v+\Delta\h&=-\h-\mu\nabla K(\v).
\end{eqalign}
We take a full step and then reduce the path parameter:
\begin{eqalign}{eq.method2.stepsize}
    [\v_+;\bomega_+;\h_+]&:=[\v;\bomega;\h]+[\Delta\v;\Delta\bomega;\Delta\h],\\
    \mu_+&:=\sigma\mu.
\end{eqalign}
The residuals is measured as follows
\begin{eqalign}{}
    \cR(\v,\bomega,\h)&:=\max\left\{\|\bA\v-\b\|,\ \|\bA^\top\bomega+\h-\c\|,\ \inner{\v}{\h}\right\}.
\end{eqalign}
Since every iterate is primal-dual feasible, this residual equals $\inner{\v}{\h}$. The iteration complexity follows directly from Theorem~3.4 in \citet{pappInteriorpointAlgorithmsFull2025}.
\begin{fact}\label{thm.method2.complexity}
    Under \Cref{asm.method2.regularity}, fix $0<Q\le\tfrac14$ and $\sigma:=1-\tfrac{Q}{2(\sqrt{\vartheta_K}+1)}$, then the number of iterations required by
    \Cref{alg.method2.primal.dual} to return a feasible point with $\cR(\v,\bomega,\h)\le\epsilon$ is
    \begin{eqalign}{}
        \cO\left(\sqrt{\vartheta_K}\left[1+\log\left(\max\left\{1,\tfrac{\vartheta_K\mu^0}{\epsilon}\right\}\right)\right]\right).
    \end{eqalign}
\end{fact}
\subsubsection{Recovering allocations and prices}
From the conic variables $[\v;\bomega;\h]$, we extract the allocation and price systems as follows:
\begin{equation}\label{eq.method2.extracted.variables}
    \begin{array}{rlrl}
        \widehat\x_i & :=(\v_i)_{1:n+1},                & \widehat\p_i & :=(\h_i)_{1:n+1},\qquad i\in[m], \\
        \y           & :=(\v_0)_{n-d+1:n},              & \bpi         & :=(\h_0)_{1:n-d},                \\
        \z           & :=(\s_1,\ldots,\s_m,  \y), \quad & \q           & :=(\bpi,\t_1,\ldots,\t_m).
    \end{array}
\end{equation}
\begin{theorem}\label{thm.method2.equilibrium.recovery}
    Let $[\v;\bomega;\h]$ be the output of \Cref{alg.method2.primal.dual}, let the allocation and price system be assigned as \eqref{eq.method2.extracted.variables}.
    The pair $(\z,\q)$ is an $(\epsilon_1,\epsilon_2)$-approximate Lindahl equilibrium with
    \begin{eqalign}{eq.method2.recovered.accuracies}
        \epsilon_1&:=\epsilon+\sqrt{\epsilon^2+2\epsilon\max_{i\in[m]}w_i},\quad
        \epsilon_2:=\max\left\{\epsilon,\sqrt{\tfrac{2\epsilon}{\min_{i\in[m]}w_i}}\right\}.
    \end{eqalign}
\end{theorem}

\subsubsection{Computing Newton steps}
Similar to \Cref{sec.method0}, the Newton system here \eqref{eq.method2.newton.system} retains a block of variables for each agent.
The total dimension is as well $\Theta(mn)$, so dense factorization costs $\cO(m^3n^3)$ arithmetic operations.
Given the barrier gradients and Hessians, we can decompose the operations into independent agent calculations and an $n$-dimensional system for the planner.
This reduces the solve to $\cO(mn^3)$ operations similar to the dual algorithm. Since the idea is similar, we leave the details to \Cref{sec.correspondence.newton}.

\subsection{Proof of \Cref{thm.method2.equilibrium.recovery}}\label{sec.method2.proofs}
\begingroup
The output of \Cref{alg.method2.primal.dual} is primal-dual feasible and satisfies
\begin{eqalign}{eq.method2.primal.dual.feasible.abs}
    \bA\v&=\b,\qquad \bA^\top\bomega+\h=\c,\qquad \cR(\v,\bomega,\h)=\inner{\v}{\h}\le\epsilon.
\end{eqalign}
We observe that the extracted variables satisfy the following conditions:
\begin{subalign}{eq.method2.approximate.equilibrium}
    \widehat\x_i&=[\x_i;\theta_i]\in\cU_i,\quad \widehat\p_i=[\p_i;-\lambda_i]\in\cU_{i,*},\qquad i\in[m],\label{eq.method2.residual.cone}\\
    \x_i&=[\s_i;\y],\quad \p_i=[\bpi;\t_i],\qquad \y_i=\y,\quad \bpi_i=\bpi,\qquad i\in[m],\label{eq.method2.residual.agreement}\\
    \r&=\1-\smallsum_{i\in[m]}\s_i,\quad \u=\1-\smallsum_{i\in[m]}\t_i,\qquad [\r;\y]\in\cC,\quad [\bpi;\u]\in\cC_*,\label{eq.method2.residual.production}\\
    &0\le\inner{[\r;\y]}{[\bpi;\u]}\le\epsilon_2,\label{eq.method2.residual.production.gap} \\
    &0\le\inner{\widehat\x_i}{\widehat\p_i}\le\epsilon_2,\qquad i\in[m],\label{eq.method2.residual.preference.gap}\\
    &\max\left\{1-\tfrac{\lambda_i\theta_i}{w_i},0\right\}\le\epsilon_2,\qquad i\in[m].\label{eq.method2.residual.shortfall}
\end{subalign}
By \eqref{eq.method2.primal.dual.feasible.abs}, \crefrange{eq.method2.residual.cone}{eq.method2.residual.production} hold.
By setting
\begin{eqalign}{}
    \r&:=(\v_0)_{1:n-d},\qquad \u:=(\h_0)_{n-d+1:n},\\
    \v_{i,E}&:=[\theta_i;1;\ell_i]\in\cE,\qquad \h_{i,E}:=[\lambda_i;\beta_i;-w_i]\in\cE_*,
\end{eqalign}
we have
\begin{eqalign}{}
    \inner{\v}{\h}&=\inner{[\r;\y]}{[\bpi;\u]}+\sum_{i\in[m]}\left(\inner{\widehat\x_i}{\widehat\p_i}+\inner{\v_{i,E}}{\h_{i,E}}\right)\le\epsilon.
\end{eqalign}
This proves \cref{eq.method2.residual.preference.gap,eq.method2.residual.production.gap}, since $\epsilon\le\epsilon_2$.
For \eqref{eq.method2.residual.shortfall}, from the exponential cone, we have  $\theta_i>0$ and
\begin{eqalign}{}
    \ell_i&\le\log\theta_i,\qquad \lambda_i\exp(t)+\beta_i-w_it\ge0,\quad \forall t\in\real.
\end{eqalign}
Since $w_i>0$, the latter inequality forces $\lambda_i>0$; taking $t=\log\tfrac{w_i}{\lambda_i}$ yields
\begin{eqalign}{eq.method2.exponential.block.bounds}
    \beta_i&\ge w_i\left(\log\tfrac{w_i}{\lambda_i}-1\right).
\end{eqalign}
Set $r_i=\tfrac{\lambda_i\theta_i}{w_i}.$ Then,
\begin{eqalign}{eq.method2.exponential.gap}
    \epsilon&\ge\inner{\v_{i,E}}{\h_{i,E}}=\lambda_i\theta_i+\beta_i-w_i\ell_i\\
    &\ge\lambda_i\theta_i+w_i\left(\log\tfrac{w_i}{\lambda_i}-1\right)-w_i\log\theta_i\\
    &=w_i(r_i-1-\log r_i)\ge\tfrac{w_i}{2}\max\{1-r_i,0\}^2.
\end{eqalign}
For $0<r_i\le1$, we have
\begin{eqalign}{}
    r_i-1-\log r_i&=\int_{r_i}^1\tfrac{1-s}{s}\diff s\ge\int_{r_i}^1(1-s)\diff s=\tfrac{(1-r_i)^2}{2};
\end{eqalign}
for $r_i\ge1$, the bound follows from $\log r_i\le r_i-1$.
Consequently,
\begin{eqalign}{}
    \max\{1-r_i,0\}&\le\sqrt{\tfrac{2\epsilon}{w_i}}\le\epsilon_2,
\end{eqalign}
which proves \eqref{eq.method2.residual.shortfall}.

\myparagraph{Connection to equilibrium}
We now verify that \eqref{eq.method2.approximate.equilibrium} is sufficient to satisfy the conditions of \Cref{def.method0.approximate.equilibrium}:
\begin{subalign}{eq.method2.economic.recovery.targets}
    (1-\epsilon_2)u_i(\x')&\le u_i(\x_i)\quad\text{for every }\x'\in\cB_i(\p_i),\qquad i\in[m],\label{eq.method2.recovery.demand}\\
    \left|\inner{\p_i}{\x_i}-w_i\right|&\le\epsilon_1,\qquad i\in[m],\label{eq.method2.recovery.budget}\\
    &[\1-\smallsum_{i\in[m]}\s_i;\y]\in\cC,\qquad [\bpi;\1-\smallsum_{i\in[m]}\t_i]\in\cC_*,\label{eq.method2.recovery.feasibility}\\
    0\le\inner{\1-\smallsum_{i\in[m]}\s_i}{\bpi}&+\inner{\y}{\1-\smallsum_{i\in[m]}\t_i}\le\epsilon_2.\label{eq.method2.recovery.supply}
\end{subalign}
\Cref{eq.method2.recovery.feasibility,eq.method2.recovery.supply} follow from \cref{eq.method2.residual.production,eq.method2.residual.production.gap}.
For \eqref{eq.method2.recovery.demand}, if $\epsilon_2<1$, \Cref{lem.correspondence.scalar.lift} implies, for every $\x'\in\cB_i(\p_i)$,
\begin{eqalign}{}
    (1-\epsilon_2)u_i(\x')&\le(1-\epsilon_2)\tfrac{\inner{\p_i}{\x'}}{\lambda_i}\\
    &\le(1-\epsilon_2)\tfrac{w_i}{\lambda_i}\le\theta_i\le u_i(\x_i).
\end{eqalign}
For $\epsilon_2\ge1$, \eqref{eq.method2.recovery.demand} holds because utilities are nonnegative.
For \eqref{eq.method2.recovery.budget}, set
\begin{eqalign}{}
    \rho_i&:=\tfrac{\inner{\p_i}{\x_i}}{w_i}=r_i+\tfrac{\inner{\widehat\x_i}{\widehat\p_i}}{w_i}\ge r_i>0.
\end{eqalign}
Then
\begin{eqalign}{eq.method2.budget.gap}
    w_i(\rho_i-1-\log\rho_i)&=\inner{\widehat\x_i}{\widehat\p_i}+w_i(r_i-1-\log r_i)-w_i\log\tfrac{\rho_i}{r_i}\\
    &\le\inner{\widehat\x_i}{\widehat\p_i}+\inner{\v_{i,E}}{\h_{i,E}}\le\epsilon.
\end{eqalign}
For $0<\rho_i\le1$, it holds that
\begin{eqalign}{}
    \tfrac{\epsilon}{w_i}&\ge\rho_i-1-\log\rho_i=\int_{\rho_i}^1\tfrac{1-s}{s}\diff s\ge\int_{\rho_i}^1(1-s)\diff s=\tfrac{(1-\rho_i)^2}{2}.
\end{eqalign}
Thus, $w_i(1-\rho_i)\le\sqrt{2w_i\epsilon}$.
For $\rho_i\ge1$, it holds that
\begin{eqalign}{}
    \tfrac{\epsilon}{w_i}&\ge\rho_i-1-\log\rho_i=\smallint_1^{\rho_i}\tfrac{s-1}{s}\diff s\ge\tfrac1{\rho_i}\smallint_1^{\rho_i}(s-1)\diff s=\tfrac{(\rho_i-1)^2}{2\rho_i}.
\end{eqalign}
Multiplying by $2w_i\rho_i$ and expanding terms, it yields
\begin{eqalign}{}
    w_i(\rho_i-1)^2&\le2\epsilon\rho_i,\\
    w_i\rho_i^2-2(w_i+\epsilon)\rho_i+w_i&\le0.
\end{eqalign}
Since $w_i>0$, $\rho_i$ lies between the two roots, so
\begin{eqalign}{}
    \rho_i&\le\tfrac{2(w_i+\epsilon)+\sqrt{4(w_i+\epsilon)^2-4w_i^2}}{2w_i}=1+\tfrac{\epsilon+\sqrt{\epsilon^2+2w_i\epsilon}}{w_i}.
\end{eqalign}
Consequently,
\begin{eqalign}{}
    \inner{\p_i}{\x_i}-w_i&=w_i(\rho_i-1)\\
    &\le\epsilon+\sqrt{\epsilon^2+2w_i\epsilon}.
\end{eqalign}
Combining the two cases yields
\begingroup
\begin{eqalign}{eq.method2.recovery.individual.budget}
    -\sqrt{2w_i\epsilon}&\le\inner{\p_i}{\x_i}-w_i\le\epsilon+\sqrt{\epsilon^2+2w_i\epsilon}\le\epsilon_1.
\end{eqalign}
\endgroup
Thus, \eqref{eq.method2.recovery.budget} holds, completing the proof. \myqed
\endgroup
\begin{remark}[Individual error bounds]\label{rem.method2.individual.bounds}
    In fact, the error bounds for the individuals can be improved.
    For each $i\in[m]$, it follows from \eqref{eq.method2.exponential.gap} and \eqref{eq.method2.budget.gap} that
    \begin{eqalign}{}
        w_i(\rho_i-1-\log\rho_i)
        &\le\inner{\widehat\x_i}{\widehat\p_i}+\inner{\v_{i,E}}{\h_{i,E}}
        =\inner{\v_i}{\h_i}\le\epsilon,\\
        \tfrac{w_i}{2}\max\{1-r_i,0\}^2
        &\le\inner{\v_{i,E}}{\h_{i,E}}\le\inner{\v_i}{\h_i}.
    \end{eqalign}
    Thus, for each agent $i$, only $\inner{\v_i}{\h_i}$ contributes to these errors.
    In particular,
    \begin{eqalign}{eq.method2.budget.contribution}
        \left|\inner{\p_i}{\x_i}-w_i\right|
        &\le\inner{\v_i}{\h_i}+\sqrt{\inner{\v_i}{\h_i}^2+2w_i\inner{\v_i}{\h_i}}.
    \end{eqalign}
    Similarly, the argument for \eqref{eq.method2.recovery.demand} gives
    \begin{eqalign}{}
        \left(1-\sqrt{\tfrac{2\inner{\v_{i,E}}{\h_{i,E}}}{w_i}}\right)u_i(\x')
        &\le u_i(\x_i),\qquad \forall\,\x'\in\cB_i(\p_i).
    \end{eqalign}
\end{remark}
\space
\section{Comparison}\label{sec.comparison.ces}\label{ex.ces.relative.elasticity}
A related question whether there is a certain advantage of using either algorithm over the other. Indeed, the primal-dual algorithm, if facilitated with the access of barrier functions, can be applied beyond economies with single-valued demand functions.
Now we compare the two interior-point algorithms for an economy with $m$ agents, incomes $w_i>0$ satisfying $\sum_{i\in[m]}w_i=1$, and constant elasticity of substitution (CES) utilities.
We first derive the curvature coefficient for the dual algorithm.
For $i\in[m]$, let
\begin{eqalign}{}
    u_i(\x_i)&=\left(\smallsum_{j\in[n]}a_{ij}x_{ij}^r\right)^{1/r},\qquad
    a_{ij}>0,\quad r<1,\quad r\ne0,\qquad \sigma:=\tfrac1{1-r}.
\end{eqalign}
Here $\sigma$ denotes the Hicksian elasticity of substitution.
For $r<0$, we take $u_i(\x_i)=0$ if any coordinate of $\x_i$ is zero.
For $\p_i\in\preal^n$, demand and log unit expenditure are given by (see, e.g., \citep{mas-colellMicroeconomicTheory1995})
\begin{eqalign}{eq.ces.demand}
    \x_i(\p_i)&=\tfrac{w_i}{\smallsum_{k\in[n]}a_{ik}^\sigma p_{ik}^{1-\sigma}}\left[\left(\tfrac{a_{ij}}{p_{ij}}\right)^\sigma\right]_{j\in[n]},\\
    e_i(\p_i)&=\tfrac1{1-\sigma}\log\left(\smallsum_{j\in[n]}a_{ij}^\sigma p_{ij}^{1-\sigma}\right).
\end{eqalign}
Let us first derive the results to facilitate application of \IPAs.
\myparagraph{The curvature bound.}
In \citep{zhangSecondorderTatonnementDecentralized2025}, the authors showed that \Cref{asm.individual.primal.scaled.regularity,asm.method0.curvature} hold. Here, let us use the analysis in this paper, which turns out to provide a slightly better estimate for $c_{v_{i,*}}$.
\begin{lemma}[Curvature bound of a CES utility]\label{lem.ces.curvature}
    For the CES demand in \eqref{eq.ces.demand}, \Cref{asm.method0.curvature} holds with
    \begin{eqalign}{eq.ces.curvature}
        c_{v_{i,*}}&=L+2\sqrt L,\qquad L=\begin{cases}
            2,                    & r<0,   \\
            \sqrt{2(1+\sigma^2)}, & 0<r<1.
        \end{cases}
    \end{eqalign}
\end{lemma}
Since $r$ is the same among the agents, we have $c_{\varphi_*} = c_{v_{i,*}}$,
The proof is given in \Cref{sec.appendix.proof.ces.curvature}.
\Needspace{9\baselineskip}
\myparagraph{The preference cone.}
We can also find the preference cone of a CES utility. For the purpose of comparison here, let us only consider $r > 0$.
\begin{lemma}[Preference cone of a CES utility]\label{lem.ces.preference.cone}
    Suppose that $0<r<1$. For each agent $i\in[m]$, the preference cone and its dual are
    \begin{eqalign}{}
        \cU_i&=\left\{\widehat \x_i=[\x_i;\theta_i]\in\real_+^n\times\real_+:\smallsum_{j\in[n]}a_{ij}x_{ij}^r\ge\theta_i^r\right\},\\
        \cU_{i,*}&=\left\{\widehat \p_i=[\p_i;-\lambda_i]\in\real_+^n\times\real:\lambda_i\le\left(\smallsum_{j\in[n]}a_{ij}^\sigma p_{ij}^{1-\sigma}\right)^{\tfrac{1}{1-\sigma}}\right\}.
    \end{eqalign}
    The following function is an $(n+2)$-$\LHSCB$ for $\intp{\cU_i}$.
    \begin{eqalign}{eq.ces.preference.barrier}
        s_i(\x_i,\theta_i)&:=\theta_i^{1-r}\smallsum_{j\in[n]}a_{ij}x_{ij}^r-\theta_i,\\
        U_i(\x_i,\theta_i)&:=-\log s_i(\x_i,\theta_i)-\log\theta_i-\smallsum_{j\in[n]}\log x_{ij}.
    \end{eqalign}
\end{lemma}
Note that if $r < 0$, the above barrier function \eqref{eq.ces.preference.barrier} may not be standard self-concordant. Now, suppose that for some $\omega\in(0,1]$ the agents' incomes satisfy
\begin{eqalign}{}
    \min_{i\in[m]}w_i&\ge\frac{\omega}{m},\qquad \omega\text{ independent of }m.
\end{eqalign}
Every agent has an income that is at least $\omega$ times the average income.
For a target accuracy $0<\varepsilon<1$, we require the pair $(\z,\q)$ returned by either algorithm to satisfy
\begin{eqalign}{eq.comparison.relative.targets}
    |\inner{\p_i}{\x_i}-w_i|&\le\varepsilon w_i,\qquad i\in[m],\\
    (1-\varepsilon)u_i(\x_i') &\le u_i(\x_i),\qquad\forall\x_i'\in\cB_i(\p_i),\quad i\in[m],\\
    0\le\inner{\delta(\z)}{\zeta(\q)}&\le\varepsilon.
\end{eqalign}
For each algorithm, we choose the stopping tolerance $\epsilon$ to meet the target accuracy $\varepsilon$.
\begin{corollary}\label{cor.comparison.relative.accuracy}
    Suppose $0<\varepsilon<1$ and $\min_{i\in[m]}w_i\ge\tfrac{\omega}{m}$ for some $\omega\in(0,1]$.
    The recovered pair $(\z,\q)$ satisfies \eqref{eq.comparison.relative.targets} under the following stopping tolerances:
    \begin{enumerate}
        \item For \Cref{alg.method0.short.step}, take $\epsilon=\tfrac{4\omega\varepsilon\beta}{9\vartheta_\Phi}$, where $\beta$ is given by \eqref{eq.method0.cutoff}.
        \item For \Cref{alg.method2.primal.dual}, take $\epsilon=\tfrac{3\omega\varepsilon^2}{10(1+\varepsilon)}$.
    \end{enumerate}
\end{corollary}
The proof is given in \Cref{sec.appendix.proof.comparison.relative.accuracy}.
Using the prescribed tolerances give the following iteration complexity:
\begin{itemize}
    \item For $m$ agents, $d$ public goods and $n-d$ private goods, the iteration bounds are
          \begingroup
          \begin{eqalign}{}
              \text{\Cref{alg.method0.short.step}:}\quad&\cO\left(\sqrt{2(1+\sigma^2)}\left(1+\sqrt{\vartheta_{\Phi}}\log\tfrac{9\mu^0\vartheta_{\Phi}}{4\omega\varepsilon}\right)\right),\\
              &\qquad\vartheta_{\Phi}=\vartheta_B+(n-d)+md, \\
              \text{\Cref{alg.method2.primal.dual}:}\quad&\cO\left(\sqrt{\vartheta_K}\left[1+\log\left(\max\left\{1,\tfrac{10(1+\varepsilon)\vartheta_K\mu^0}{3\omega\varepsilon^2}\right\}\right)\right]\right),\\
              &\qquad\vartheta_K=\vartheta_B+m(n+5).
          \end{eqalign}
          Hence, both algorithms require $\cO(\log(\tfrac1\varepsilon))$ iterations. However, the two algorithms bear different features. If we take $\vartheta_B$ as a constant, the dual algorithm has a smaller dependence on the number of agents $m$. Furthermore, the complexity bound of the primal-dual algorithm is independent of $d$ -- the number of public goods.
          \endgroup
    \item Consequently, for a private-only economy ($d=0$) where the production set simplifies to $\cC=\real_+^n$, we have $\vartheta_B=n$ and $\vartheta_{\Phi}=2n$.
          If we take $n,r,\omega,\mu^0$ as constants, the bound for \Cref{alg.method0.short.step} is independent of $m$\footnote{For related bounds in a private economy with CES preferences, see \cite{taoFisherMeetsLindahl2026,zhangSecondorderTatonnementDecentralized2025}.}:
          \begin{eqalign}{}
              &\cO\left(\sqrt{2(1+\sigma^2)}\left(1+\sqrt n\log\tfrac{9\mu^0n}{2\omega\varepsilon}\right)\right).
          \end{eqalign}
          By contrast, \Cref{alg.method2.primal.dual} gives an iteration bound of $\cO(\sqrt{mn}(1+\log m))$.
\end{itemize}
Thus, \Cref{alg.method0.short.step} that takes advantage of the economic structure may provide an improvement over the primal-dual algorithm when $m$ grows large while $d$ and $\sigma$ are relatively small. As an analogue, we expect that the same conclusion holds for a primal method if similar Lipschitz and curvature conditions are met in the primal space.
\section{Conclusion}\label{sec.conclusion}
This paper develops convex optimization approaches to the computation of Lindahl equilibria for economies with private and public goods. We demonstrate how to use interior-point algorithms to compute approximate equilibria.

This work forms a foundation for further research on computational aspects of Lindahl equilibria.
Future work could explore the following directions.
The dual algorithm in \Cref{sec.method0} uses bounds on the scaled derivatives to regularize the Newton equation. It is our future work to design a method that adapts to these bounds without requiring them as input.
It is also interesting to see whether this convex optimization approach can be applied to design public-good allocation mechanisms such as \cite{grovesOptimalAllocationPublic1977} and to help solve resource allocation problems in AI.
\space

\section*{Acknowledgements}
Part of this work was done while Chuwen Zhang was a postdoctoral scholar at the University of Chicago. He thanks Dr. Zhenwei Lin for helpful discussions.
\section*{Declarations}
\paragraph{Conflict of interest}
The authors have no competing interests to declare that are relevant to the content of this article.

\appendix

\normalsize
\clearpage
\phantomsection
\providecommand{\tocheading}[1]{\section*{#1}}
\tocheading{Appendix}
\addcontentsline{toc}{section}{Appendix}
\etocdepthtag.toc{appendix}
\begingroup
\small
\etocsettagdepth{main}{none}
\etocsettagdepth{appendix}{subsection}
\etocsettocstyle{}{}
\tableofcontents
\endgroup

\section{\texorpdfstring{Additional proofs in \Cref{sec.preliminaries}}{Additional proofs in Section 2}}\label{sec.appendix.preliminaries}

\subsection{\texorpdfstring{Proof of \Cref{lem.individual.conjugacy}}{Proof of the conjugacy lemma}}\label{sec.appendix.proof.individual.conjugacy}
We first introduce the following result.
\begin{lemma}\label{lem.individual.euler}
    For each $i\in[m]$, if $\g_i\in\partial v_i(\x_i)$ and $\h_i\in\partial v_{i,*}(\p_i)$, then
    \begin{eqalign}{}
        -\g_i\in\real_+^n,&\quad -\h_i\in\real_+^n, \\
        \inner{\g_i}{\x_i}=-1,&\quad\inner{\h_i}{\p_i}=-1.
    \end{eqalign}
\end{lemma}
\begin{myproof}
    Fix $i\in[m]$ and omit the index $i$ throughout the proof.
    We first show $-\g\in\real_+^n$.
    Since $u$ is concave and nonnegative on $\real_+^n$, it is nondecreasing: for any $\x',\d\in\real_+^n$, the concave function $t\mapsto u(\x'+t\d)$ is bounded below on $[0,\infty)$ and hence nondecreasing.
    Thus $v$ is nonincreasing on $\real_+^n$, and for any $\d\in\real_+^n$ and $t>0$,
    \begin{eqalign}{}
        v(\x)\ge v(\x+t\d)\ge v(\x)+t\inner{\g}{\d},
    \end{eqalign}
    so $\inner{\g}{\d}\le0$ for all $\d\in\real_+^n$; that is, $-\g\in\real_+^n$.
    Similarly, $v_*$ is nonincreasing on $\real_+^n$ by \eqref{eq.def.conjugate} since $\x\in\real_+^n$ there, which gives $-\h\in\real_+^n$.
    Next, since $\g\in\partial v(\x)$, then for every $\alpha>1$, we have
    \begin{eqalign}{}
        -\log\alpha&=v(\alpha\x)-v(\x)\ge(\alpha-1)\inner{\g}{\x},\\
        \log\alpha&=v(\alpha^{-1}\x)-v(\x)\ge(\alpha^{-1}-1)\inner{\g}{\x}.
    \end{eqalign}
    Since $\alpha-1>0$ and $\alpha^{-1}-1<0$, these inequalities give
    \begin{eqalign}{}
        -\frac{\alpha\log\alpha}{\alpha-1}&\le\inner{\g}{\x}\le-\frac{\log\alpha}{\alpha-1},\qquad\alpha>1.
    \end{eqalign}
    Taking $\alpha\searrow1$ and using
    \begin{eqalign}{}
        \lim_{\alpha\searrow1}-\frac{\alpha\log\alpha}{\alpha-1}&=\lim_{\alpha\searrow1}-\frac{\log\alpha}{\alpha-1}=-1
    \end{eqalign}
    gives $\inner{\g}{\x}=-1$.
    The second identity for $v_*$ follows similarly so we omit the details.
\end{myproof}

\begin{myproof}[Proof of \Cref{lem.individual.conjugacy}]
    Fix $i\in[m]$ and omit the index $i$ throughout the proof.
    Because of non-satiation, $\inner{\p}{\bar\x}=w$ for any $\bar\x \in \x(\p)$.
    The first equality of \eqref{eq.full.conjugate.demand} holds because the demand is preserved under monotone transformations of the utility function.
    To see the second equality, first let $\bar\x \in \argmin{\x\in\real_+^n}\left\{wv(\x)+\inner{\p}{\x}\right\}$.
    By the optimality condition, $-\tfrac1w\p\in\partial v(\bar\x)$, so $\inner{\p}{\bar\x}=w$ by \Cref{lem.individual.euler}; that is, $\bar\x \in \cB(\p)$ is a feasible bundle.
    For every $\x'\in\cB(\p)$, by convexity,
    \begin{eqalign}{}
        v(\x')&\ge v(\bar\x)+\inner{-\tfrac1w\p}{\x'-\bar\x}\ge v(\bar\x).
    \end{eqalign}
    This proves $\bar \x \in \x(\p)$.
    Conversely, let $\bar \x\in\x(\p)$, by optimality condition, there exists $\eta>0$ and $\g\in\partial v(\bar \x)$ such that
    \begin{eqalign}{}
        \g+\eta\p&=\zero,\qquad\inner{\p}{\bar \x}=w.
    \end{eqalign}
    Again by \Cref{lem.individual.euler}, we have $\eta=\tfrac{1}{w}$,
    and so $-\tfrac1w\p\in\partial v(\bar \x)$; that is, $\bar \x$ also solves the unconstrained minimization.
    By the definition of $v_*$ and its logarithmic homogeneity,
    \begin{eqalign}{}
        {\inf_{\x\in\real_+^n}}\Big\{wv(\x)+\inner{\p}{\x}\Big\}&=-wv_*\left(\tfrac1w\p\right)=-w\left(v_*(\p)-\log\tfrac1w\right),
    \end{eqalign}
    which proves \eqref{eq.full.conjugate.minimum}.
    Finally, \eqref{eq.individual.conjugacy} follows from \citet[Proposition 11.3]{rockafellarVariationalAnalysis2009}.
\end{myproof}

\subsection{\texorpdfstring{Proof of \Cref{lem.individual.expenditure.share}}{Proof of the expenditure-share lemma}}\label{sec.appendix.proof.individual.expenditure.share}
Fix $i\in[m]$ and omit the index $i$ throughout the proof.
Note that
\begin{subalign}{eq.individual.expenditure.conjugate.proof}
    v_*(\p)&=-\inf_{\x\in\real_+^n}\Big\{\inner{\p}{\x}-\log u(\x)\Big\}
    =-\inf_{u(\x)=1}\inf_{\alpha>0}\Big\{\alpha\inner{\p}{\x}-\log u(\alpha\x)\Big\} \nonumber\\
    &=-\inf_{u(\x)=1}\inf_{\alpha>0}\Big\{\alpha\inner{\p}{\x}-\log\alpha\Big\} \nonumber\\
    \label{eq.iecp.1} &=-\inf_{u(\x)=1}\Big\{1+\log\left(\inner{\p}{\x}\right)\Big\}=-1-\log\left(\inf_{u(\x)=1}\inner{\p}{\x}\right)\\
    \label{eq.iecp.2} &=-1-\log\left({\inf_{u(\x)\ge1}}\inner{\p}{\x}\right)=-1-e(\p).
\end{subalign}
Here, \eqref{eq.iecp.1} follows by minimizing over $\alpha$ at $\alpha=\tfrac1{\inner{\p}{\x}}$ given $\inner{\p}{\x}>0$; if $\inner{\p}{\x}=0$, the infimum over $\alpha$ is $-\infty$.
For \eqref{eq.iecp.2}, we first note that by the definition of $e(\p)$, both the objective and constraint are homogeneous of degree one.
Therefore, every bundle with positive utility has the unique representation $\alpha\x$ with $u(\x)=1$ and $\alpha>0$. Then it follows because any bundle with utility greater than one can be scaled down to unit utility at a lower expenditure. This proves \eqref{eq.individual.expenditure.conjugate}, which also implies that $e$ is concave.
For $\p\in\preal^n$, by \eqref{eq.individual.expenditure.conjugate}, logarithmic homogeneity, and \eqref{eq.individual.conjugacy},
\begin{eqalign}{}
    -\partial(-e)(\p)=-\partial v_*(\p)=-\tfrac1w\partial v_*(\tfrac1w\p)=\tfrac1w\x(\p).
\end{eqalign}
this gives $\bgamma(\p)=-\bP\partial(-e)(\p)$.
Finally, for any $\bar\x\in\x(\p)$, $\tfrac1w\bP\bar\x\ge\zero$ and $\inner{\1}{\tfrac1w\bP\bar\x}=\tfrac1w\inner{\p}{\bar\x}=1$, so $\bgamma(\p)\subseteq\Delta_n$.
This proves \eqref{eq.individual.expenditure.share.subgradient}.
\myqed

\subsection{\texorpdfstring{Proof of \Cref{lem.primal.feasibility.attainment}}{Proof of primal feasibility and attainment}}\label{sec.appendix.proof.primal.feasibility.attainment}
\myparagraph{Part~\ref{item.primal.slater}.}
By \Cref{asm.production.technology}, there exists some $[\r^0;\y^0]\in\intp{\cC}$ with $\y^0>\zero$.
Choose $\alpha\in(0,1)$ sufficiently small such that $\alpha\r^0<\1$, and define
\begin{eqalign}{}
    \bar\s_i&:=\frac{\1-\alpha\r^0}{m}>\zero,\quad i\in[m],\qquad \bar\y:=\alpha\y^0>\zero,\\
    \bar\z&:=(\bar\s_1,\ldots,\bar\s_m,\bar\y).
\end{eqalign}
The production plan induced by $\bar\z$ satisfies
\begin{eqalign}{}
    \left[\1-\smallsum_{i\in[m]}\bar\s_i;\bar\y\right]&=\left[\1-\smallsum_{i\in[m]}\tfrac{\1-\alpha\r^0}{m};\alpha\y^0\right]\\
    &=\left[\1-(\1-\alpha\r^0);\alpha\y^0\right]\\
    &=\alpha[\r^0;\y^0]\in\intp{\cC}.
\end{eqalign}
The last inclusion holds because $\cC$ is a cone.
Thus, $\bar\z$ is strictly feasible.

\myparagraph{Part~\ref{item.primal.sublevel}.}
For a feasible allocation $\z$, write $S:=\sum_i\|\s_i\|_1$ and $Y:=\|\y\|_1$.
We first claim that there exists a finite constant $K\ge1$ such that every feasible allocation satisfies
\begin{eqalign}{eq.production.allocation.bound}
    \sum_i\|\s_i\|_1&\le K\left(1+\|\y\|_1\right).
\end{eqalign}
We prove this by contradiction.
If no such $K$ exists, there is a feasible sequence $\z^k$ with $\tfrac{S_k}{1+Y_k}\to\infty$, i.e., $S_k\to\infty$ and $\tfrac{1}{S_k}\y^k\to\zero$.
Let $\a^k:=\tfrac1{S_k}\sum_i\s_i^k$, then $\a^k\ge\zero$ and $\|\a^k\|_1=1$;
that is, $\a^k \in \Delta_{n-d}$.
By compactness of $\Delta_{n-d}$, there is a subsequence, relabeled $(\a^k)$, that converges to some $\a\in \Delta_{n-d}$.
Next, note that
\begin{eqalign}{}
    \left[\frac{\1}{S_k}-\a^k;\frac{\y^k}{S_k}\right]&=\tfrac1{S_k}\left[\1-\sum_i\s_i^k;\y^k\right]\in\cC,
\end{eqalign}
so passing to the limit and using closedness of $\cC$, we obtain $[-\a;\zero]\in\cC$,
contradicting \eqref{eq.production.no.free.output} because $\a\ne\zero$.
This proves \eqref{eq.production.allocation.bound}.

\noindent Next, let $M_i:=(K+1)u_i(\1)>0$ and $W:=\sum_iw_i$.
By \eqref{eq.production.allocation.bound} and monotonicity of $u_i$,
\begin{eqalign}{}
    \x_i&\le(S+Y)\1\le(K+1)(1+Y)\1,\\
    u_i(\x_i)&\le(K+1)(1+Y)u_i(\1)=M_i(1+Y).
\end{eqalign}
Consequently,
\begin{eqalign}{eq.primal.objective.lower.bound}
    \varphi(\z)&=Y-\smallsum_iw_i\log u_i(\x_i)\\
    &\ge Y-W\log(1+Y)-\smallsum_iw_i\log M_i.
\end{eqalign}
The right-hand side is bounded below for $Y\ge0$, so $\varphi$ is bounded below on $\cZ$.
Moreover, the right-hand side tends to $+\infty$ as $Y\to\infty$.
Thus, $Y$ is bounded on every finite sublevel set, by \eqref{eq.production.allocation.bound} so is $S$.
Since $\cZ$ is closed and $\varphi$ is lower semicontinuous, these sublevel sets are also closed, hence compact.
Finally, as the allocation $\bar\z$ constructed in part~\ref{item.primal.slater} has strictly positive components, $u_i([\bar\s_i;\bar\y])>0$ for every $i\in[m]$ and $\varphi(\bar\z)\in(-\infty,\infty)$.
By continuity of the utilities, $\bar\z$ lies in the interior of the domain of $\varphi$.
The sublevel set at $\varphi(\bar\z)$ is nonempty and compact, so $\varphi$ attains a finite minimum on $\cZ$.
\myqed

\subsection{\texorpdfstring{Proof of \Cref{thm.primal.equilibrium}}{Proof of the primal equilibrium theorem}}\label{sec.appendix.proof.primal.equilibrium}
By \Cref{lem.primal.feasibility.attainment}, Slater's condition holds and the minimum is attained.
For $[\bpi;\u]\in\cC_*$, the Lagrangian is
\begin{eqalign}{}
    L(\z;\bpi,\u)&:=\varphi(\s_1,\ldots,\s_m,\y)-\inner{\bpi}{\1-\smallsum_{i\in[m]}\s_i}-\inner{\u}{\y}\\
    &=-\inner{\1}{\bpi}+\sum_{i\in[m]}\left(w_iv_i(\x_i)+\inner{\bpi}{\s_i}\right)+\inner{\1-\u}{\y}.
\end{eqalign}
The point in part~\ref{item.primal.slater} of \Cref{lem.primal.feasibility.attainment} satisfies $[\bar\s_i;\bar\y]\in\intp{\operatorname{dom}v_i}$ for all $i$. Writing the first-order stationary condition, we obtain,
\begin{eqalign}{eq.kkt.conditions.decentralized}
    \zero\in\partial_\z L&\Longleftrightarrow\exists\g_i\in\partial v_i(\x_i),\quad i\in[m]:\\
    &\qquad\begin{cases}
        w_i(\g_i)_{\subf}+\bpi=\zero,\quad i\in[m], \\
        \sum_{i\in[m]}w_i(\g_i)_{\subl}+\1-\u=\zero.
    \end{cases}
\end{eqalign}
Define the personalized prices by
\begin{eqalign}{}
    \t_i&:=-w_i(\g_i)_{\subl},\qquad i\in[m].
\end{eqalign}
Hence, we have $\sum_{i\in[m]}\t_i=\1-\u$, and $\g_i=-\tfrac1{w_i}[\bpi;\t_i]$.
By \Cref{lem.individual.euler}, $[\bpi;\t_i]=-w_i\g_i\in\real_+^n$, and by \eqref{eq.full.conjugate.demand}, for every $i\in[m]$,
\begin{eqalign}{}
    [\s_i;\y]&\in\x_i([\bpi;\t_i]).
\end{eqalign}
The complementary slackness condition can be written as
\begin{eqalign}{}
    \cC&\ni[\1-\smallsum_{i\in[m]}\s_i;\y]\perp[\bpi;\1-\smallsum_{i\in[m]}\t_i]\in\cC_*.
\end{eqalign}
Hence, the allocation $(\s_1,\ldots,\s_m,\y)$ and price system $(\bpi,\t_1,\ldots,\t_m)$ form a Lindahl equilibrium.
Conversely, at a Lindahl equilibrium, the demand condition $\x_i\in\x_i(\p_i)$ and \eqref{eq.individual.conjugacy} imply $-\tfrac1{w_i}\p_i\in\partial v_i(\x_i)$ for every $i\in[m]$.
Together with \eqref{eq.lindahl.complementarity} and $\u(\q)=\1-\smallsum_{i\in[m]}\t_i$, these relations are the KKT conditions \eqref{eq.kkt.conditions.decentralized} and complementary slackness.
This proves the theorem.
\myqed

\subsection{\texorpdfstring{Proof of \Cref{lem.dual.strict.feasibility}}{Proof of dual strict feasibility}}\label{sec.appendix.proof.dual.strict.feasibility}
For $n>d$, \eqref{eq.production.no.free.output} and strict separation of $\cC$ from $\{[-\a;\zero]:\a\ge\zero,\ \inner{\1}{\a}=1\}$, followed by a small interior perturbation, yield $[\bpi;\u]\in\intp{\cC_*}$ with $\bpi>\zero$.
For $n=d$, choose any point in $\intp{\cC_*}$.
As in the proof of part~\ref{item.primal.slater} of \Cref{lem.primal.feasibility.attainment}, choose $\alpha>0$ with $\alpha\u<\1$ and set
\begin{eqalign}{}
    \q&:=(\alpha\bpi,\t_1,\ldots,\t_m),\qquad \t_i:=\frac{\1-\alpha\u}{m}>\zero.
\end{eqalign}
Since $[\alpha\bpi;\1-\smallsum_{i\in[m]}\t_i]=\alpha[\bpi;\u]\in\intp{\cC_*}$, this completes the proof.
\myqed

\subsection{\texorpdfstring{Proof of \Cref{thm.primal.dual.value}}{Proof of the primal-dual value corollary}}\label{sec.appendix.proof.primal.dual.value}
For any feasible allocation $\z$ and price system $\q$, by Fenchel's inequality and feasibility of the conic constraints, we obtain,
\begin{eqalign}{}
    \varphi(\z)+\varphi_*(\q)&=\inner{\1}{\y}+\inner{\1}{\bpi}+\sum_{i\in[m]}w_i\left(v_i(\x_i)+v_{i,*}\left(\tfrac1{w_i}\p_i\right)\right)\\
    &=\sum_{i\in[m]}w_i\left(v_i(\x_i)+v_{i,*}\left(\tfrac1{w_i}\p_i\right)+\inner{\tfrac1{w_i}\p_i}{\x_i}\right)\\
    &\quad+\inner{\1-\smallsum_{i\in[m]}\s_i}{\bpi}+\inner{\y}{\1-\smallsum_{i\in[m]}\t_i}\\
    &\ge0.
\end{eqalign}
By \Cref{lem.primal.feasibility.attainment}, there is a primal optimizer $\z^*$ with finite objective value.
The KKT construction in the proof of \Cref{thm.primal.equilibrium} yields a feasible price system $\q^*$ satisfying $-\tfrac1{w_i}\p_i^*\in\partial v_i(\x_i^*)$ for every $i\in[m]$ and \eqref{eq.lindahl.complementarity}.
By \Cref{lem.individual.conjugacy} and \eqref{eq.lindahl.complementarity},
\begin{eqalign}{}
    v_i(\x_i^*)+v_{i,*}\left(\tfrac1{w_i}\p_i^*\right)+\inner{\tfrac1{w_i}\p_i^*}{\x_i^*}&=-1+1=0,\qquad i\in[m],\\
    \inner{\1-\smallsum_{i\in[m]}\s_i^*}{\bpi^*}+\inner{\y^*}{\1-\smallsum_{i\in[m]}\t_i^*}&=0.
\end{eqalign}
Thus every term in the preceding decomposition vanishes at $(\z^*,\q^*)$.
Applying the inequality with $\z=\z^*$ and any feasible $\q$ then shows
\begin{eqalign}{}
    \varphi_*(\q^*)&=-\varphi(\z^*)\le\varphi_*(\q),\qquad\forall\q\in\cD.
\end{eqalign}
Hence, $\q^*$ minimizes \eqref{eq.price.problem}, and its value is $\varphi_*(\q^*) = -\varphi(\z^*)$.
\myqed

\section{\texorpdfstring{Additional proofs in \Cref{sec.demand.homothetic}}{Additional proofs in Section 3}}\label{sec.appendix.demand}

\subsection{\texorpdfstring{Proof of \Cref{lem.individual.dual.curvature}}{Proof of the dual curvature lemma}}\label{sec.appendix.proof.individual.dual.curvature}
We first note that by \eqref{eq.individual.expenditure.share.subgradient}
\begin{eqalign}{}
    \bgamma(\p)=-\bP\nabla(-e)(\p) = \nabla_{\log\p}e(\p).
\end{eqalign}
Hence, it holds that
\begin{eqalign}{}
    \bG&=\nabla_{\log\p}\bgamma=\nabla_{\log\p}\left(\tfrac1w\bP\x\right)=\nabla_{\p}\left(\tfrac1w\bP\x\right)\bP\\
    &=\bP\tfrac1w\nabla_{\p}\x\bP+\bP\bX\tfrac1w\underset{\eqref{eq.individual.conjugacy.repeated}}{=}\bGamma-\bB_{v_*}.
\end{eqalign}
By logarithmic homogeneity, $\nabla^2v_*(\p)\p=-\nabla v_*(\p)$, so $\bB_{v_*}\1=-\bP\nabla v_*=\bgamma$.
\myqed

\subsection{\texorpdfstring{Proof of \Cref{lem.individual.primal.dual.curvature}}{Proof of the primal-dual curvature lemma}}\label{sec.appendix.proof.individual.primal.dual.curvature}
By logarithmic homogeneity, we have
\begin{eqalign}{}
    \nabla^2v\x&=-\nabla v.
\end{eqalign}
Using the definitions of $\bB_v$ and $\bgamma$, we conclude
\begin{eqalign}{}
    \bB_v\1&=\bX\nabla^2v\x=-\bX\nabla v=\tfrac1w\bX\p=\bgamma.
\end{eqalign}
This proves \eqref{eq.individual.utility.share.simplex}.
By \Cref{lem.individual.conjugacy}, differentiability of $v$, and interiority of $\x(\p)$, it holds that
\begin{eqalign}{}
    \nabla v(\x(\p))&=-\tfrac1w\p,\quad \nabla v_*(\p)=\tfrac1w\nabla v_*\left(\tfrac1w\p\right)=-\tfrac1w\x(\p).
\end{eqalign}
Differentiating both identities with respect to $\p$ gives
\begin{eqalign}{}
    \nabla^2v\nabla\x(\p)&=-\tfrac1w\bI,\quad \nabla^2v_*=-\tfrac1w\nabla\x(\p).
\end{eqalign}
Since $\nabla^2v$ and $\nabla\x(\p)$ are square matrices, the first identity implies that both are nonsingular; by convexity, $\nabla^2v$ must be positive definite, and thus $\nabla^2v_*$ is also positive definite.
Eliminating $\nabla\x(\p)$ from above, it follows
\begin{eqalign}{}
    \bI=w^2\nabla^2v\nabla^2v_*.
\end{eqalign}
This proves both identities in \eqref{eq.individual.primal.dual.hessian}.
By definition, we note
\begin{eqalign}{}
    \bB_{v_*}
    &=\tfrac{1}{w^2}\bP\left(\nabla^2v\right)^\inv\bP
    =\bGamma\bX^\inv\left(\nabla^2v\right)^\inv\bX^\inv\bGamma
    =\bGamma\bB_v^\inv\bGamma.
\end{eqalign}
This gives the first part of \eqref{eq.individual.primal.dual.scaled.hessian} and taking the inversion proves the second identity.
\myqed

\subsection{\texorpdfstring{Proof of \Cref{thm.individual.primal.scaled.lipschitz}}{Proof of scaled Lipschitz continuity of the dual gradient}}\label{sec.appendix.proof.individual.primal.scaled.lipschitz}
For $\eta\in[0,1]$, define
\begin{eqalign}{}
    \p(\eta)&:=\p+\eta\b,\qquad\bP(\eta):=\diag(\p(\eta)).
\end{eqalign}
Since $\bP(\eta)=\bP\left(\bI+\eta\diag(\bP^\inv\b)\right)$ and $\|\diag(\bP^\inv\b)\|\le\varrho<1$, it holds that
\begin{eqalign}{}
    \bI+\eta\diag(\bP^\inv\b)&\succeq(1-\eta\varrho)\bI\succ\zero,\\
    \|\bP(\eta)^\inv\bP\|&=\|(\bI+\eta\diag(\bP^\inv\b))^\inv\|\le(1-\eta\varrho)^\inv.
\end{eqalign}
By \eqref{eq.individual.scaled.constants}, it holds that
\begin{eqalign}{}
    \sup_{\|\h\|\le1}\left|\nabla^3v_*(\p(\eta))[\b,\b,\bP\h]\right|&\le T_{v_*,3}\|\bP(\eta)^\inv\b\|^2\|\bP(\eta)^\inv\bP\|\\
    &\le\tfrac{T_{v_*,3}\varrho^2}{(1-\eta\varrho)^3}.
\end{eqalign}
Using Taylor's formula with integral remainder, we have
\begin{eqalign}{}
    \left\|\bP\left(\nabla v_*(\p+\b)-\nabla v_*(\p)-\nabla^2v_*(\p)\b\right)\right\|&\le\int_0^1(1-\eta)\sup_{\|\h\|\le1}\left|\nabla^3v_*(\p(\eta))[\b,\b,\bP\h]\right|\diff\eta\\
    &\le T_{v_*,3}\varrho^2\int_0^1\tfrac{1-\eta}{(1-\eta\varrho)^3}\diff\eta=\tfrac{T_{v_*,3}\varrho^2}{2(1-\varrho)}.
\end{eqalign}
This proves \eqref{eq.individual.dual.slc}.
\myqed

\subsection{\texorpdfstring{Proof of \Cref{rem.individual.slc.without.curvature}}{Proof of the example separating scaled Lipschitz continuity and the curvature bound}}\label{sec.appendix.proof.individual.slc.without.curvature}
We first verify the utility \eqref{eq.individual.slc.example.utility} is concave.
Let $s:=x_1+x_2$ and $d:=x_1-x_2$.
For $\theta\ge0$, its hypograph is described by
\begin{eqalign}{}
    u(\x)\ge\theta&\quad\Longleftrightarrow\quad s\ge\left(|d|^{4/3}+\theta^{4/3}\right)^{3/4}.
\end{eqalign}
The right-hand side is the epigraph of the $\ell_{4/3}$ norm, so the hypograph is convex and $u$ is concave.
Continuity and homogeneity of $u$ follow directly from its definition.
On $\preal^2$, its partial derivatives are nonnegative since $s^{1/3}\ge|d|^{1/3}$, and continuity extends monotonicity to $\real_+^2$.
Moreover, $u(\x+\delta\1)>u(\x)$ for every $\delta>0$, so the induced preferences are locally nonsatiated.

\noindent For $\p\in\preal^2$, set $\alpha:=\tfrac12(p_1+p_2)$ and $\beta:=\tfrac12(p_1-p_2)$, so $\alpha>|\beta|$.
The unit expenditure is
\begin{eqalign}{}
    \inf_{u(\x)\ge1}\inner{\p}{\x}
    &=\min_{d\in\real}\left\{\alpha\left(1+|d|^{4/3}\right)^{3/4}+\beta d\right\}\\
    &=(\alpha^4-\beta^4)^{1/4}
    =\left(\tfrac{p_1p_2(p_1^2+p_2^2)}{2}\right)^{1/4},
\end{eqalign}
where the minimum is attained at $d=-\beta^3/(\alpha^4-\beta^4)^{3/4}$.
By \Cref{lem.individual.expenditure.share}, this proves \eqref{eq.individual.slc.example.conjugate}.

\noindent To bound the scaled third derivative, write
\begin{eqalign}{}
    v_*(\p)&=-1+\tfrac14\log2-\tfrac14\log p_1-\tfrac14\log p_2-\tfrac14\ell(\p),
    \qquad\ell(\p):=\log\|\p\|^2.
\end{eqalign}
For arbitrary directions $\b_1,\b_2,\b_3\in\real^2$, successive differentiation yields
\begin{eqalign}{}
    \nabla\ell(\p)[\b_1]
    &=\tfrac{2\inner{\p}{\b_1}}{\|\p\|^2},\\
    \nabla^2\ell(\p)[\b_1,\b_2]
    &=\tfrac{2\inner{\b_1}{\b_2}}{\|\p\|^2}
    -\tfrac{4\inner{\p}{\b_1}\inner{\p}{\b_2}}{\|\p\|^4},\\
    \nabla^3\ell(\p)[\b_1,\b_2,\b_3]
    &=\tfrac{16}{\|\p\|^6}\smallprod_{j=1}^3\inner{\p}{\b_j}
    -\tfrac{4\inner{\p}{\b_1}\inner{\b_2}{\b_3}}{\|\p\|^4}\\
    &\quad-\tfrac{4\inner{\p}{\b_2}\inner{\b_1}{\b_3}}{\|\p\|^4}
    -\tfrac{4\inner{\p}{\b_3}\inner{\b_1}{\b_2}}{\|\p\|^4}.
\end{eqalign}
Since $|\inner{\p}{\b_j}|\le\|\p\|\|\b_j\|$ and $|\inner{\b_j}{\b_k}|\le\|\b_j\|\|\b_k\|$.
Moreover,
\begin{eqalign}{}
    \|\b_j\|&=\|\bP\bP^\inv\b_j\|
    \le\|\bP\|\|\bP^\inv\b_j\|
    \le\|\p\|\|\bP^\inv\b_j\|.
\end{eqalign}
Applying these bounds to the four terms above, we obtain
\begin{eqalign}{}
    \left|\nabla^3\ell(\p)[\b_1,\b_2,\b_3]\right|
    &\le\tfrac{16+4+4+4}{\|\p\|^3}\smallprod_{j=1}^3\|\b_j\|\\
    &=28\smallprod_{j=1}^3\tfrac{\|\b_j\|}{\|\p\|}
    \le28\smallprod_{j=1}^3\|\bP^\inv\b_j\|.
\end{eqalign}
Each term $\log p_k$ has scaled third derivative bounded by $2$, so $T_{v_*,3}\le\tfrac14(2+2+28)=8$.
Thus \Cref{asm.individual.primal.scaled.regularity} holds.

\noindent Finally, we verify that the curvature bound fails.
Set $\p(t):=[1+t;1-t]$, $\b:=[1;-1]$, and $\bP(t):=\diag(\p(t))$ for $|t|<1$.
Along this line, \eqref{eq.individual.slc.example.conjugate} reads
\begin{eqalign}{}
    g(t)=v_*(\p(t))&=-1-\tfrac14\log(1-t^4),\\
    g''(t)&=\tfrac{t^2(3+t^4)}{(1-t^4)^2},\qquad
    g'''(t)=\tfrac{2t(3+12t^4+t^8)}{(1-t^4)^3}.
\end{eqalign}
Since $g''(t)=\nabla^2v_*(\p(t))[\b,\b]$, $g'''(t)=\nabla^3v_*(\p(t))[\b,\b,\b]$, and $\|\bP(t)^\inv\b\|=\tfrac{\sqrt{2(1+t^2)}}{1-t^2}$, for $0<|t|<1$ it holds that
\begin{eqalign}{}
    \tfrac{|\nabla^3v_*(\p(t))[\b,\b,\b]|}
    {\nabla^2v_*(\p(t))[\b,\b]\|\bP(t)^\inv\b\|}
    &=\tfrac{\sqrt2(3+12t^4+t^8)}{|t|(3+t^4)(1+t^2)^{3/2}}
    \ge\tfrac1{2|t|},
\end{eqalign}
where the inequality uses $3+12t^4+t^8\ge3+t^4$ and $(1+t^2)^{3/2}\le2\sqrt2$.
Since $\lim_{t\to 0}\tfrac1{2|t|}=+\infty$, no finite $c_{v_*}$ satisfies \eqref{eq.method0.individual.curvature}.
\myqed

\subsection{\texorpdfstring{Proof of \Cref{thm.individual.curvature.segment}}{Proof of the curvature bounds for the dual Hessian and gradient}}\label{sec.appendix.proof.individual.curvature.segment}
Fix $\bxi\in\real^n$ and set $\p(t)=\p+t\b$ with $\bP(t)=\diag(\p(t))$.
Consider the scalar function
\begin{eqalign}{eq.individual.curvature.log}
    g(t)&:=\ln\inner{\nabla^2v_*(\p(t))\bxi}{\bxi},\qquad t\in[0,1].
\end{eqalign}
First suppose the quadratic form is positive along the segment.
Differentiating and applying \eqref{eq.method0.individual.curvature} at $\p(t)$ with repeated direction $\bxi$ and free direction $\b$,
\begin{eqalign}{eq.individual.curvature.log.derivative}
    |g'(t)|&=\tfrac{|\nabla^3v_*(\p(t))[\bxi,\bxi,\b]|}{\inner{\nabla^2v_*(\p(t))\bxi}{\bxi}}\le c_{v_*}\|\bP(t)^\inv\b\|.
\end{eqalign}
Since $\|t\diag(\bP^\inv\b)\|\le t\varrho<1$,
\begin{eqalign}{eq.individual.curvature.price.norm}
    \|\bP(t)^\inv\b\|&=\|(\bI+t\diag(\bP^\inv\b))^\inv\bP^\inv\b\|\le\tfrac{\varrho}{1-t\varrho}.
\end{eqalign}
Integrating \eqref{eq.individual.curvature.log.derivative} over $[0,1]$ and substituting \eqref{eq.individual.curvature.price.norm},
\begin{eqalign}{}
    |g(1)-g(0)|&\le c_{v_*}\int_0^1\tfrac{\varrho}{1-t\varrho}\diff t=-c_{v_*}\ln(1-\varrho).
\end{eqalign}
By \eqref{eq.individual.curvature.log}, exponentiating gives
\begin{eqalign}{}
    (1-\varrho)^{c_{v_*}}\inner{\nabla^2v_*(\p)\bxi}{\bxi}
    &\le\inner{\nabla^2v_*(\p+\b)\bxi}{\bxi}\le(1-\varrho)^{-c_{v_*}}\inner{\nabla^2v_*(\p)\bxi}{\bxi}.
\end{eqalign}
If the quadratic form vanishes, add $\eta>0$ inside the logarithm in \eqref{eq.individual.curvature.log} and let $\eta\downarrow0$ after exponentiating. The bound on $|g'(t)|$ still holds since only its denominator increases.
As $\bxi$ is arbitrary, this proves \eqref{eq.individual.curvature.hessian}.

Note that the segment from $\p$ to $\p+t\b$ has scaled length $\|\bP^\inv(t\b)\|=t\varrho$.
For every $t\in[0,1]$, applying \eqref{eq.individual.curvature.hessian} at $\p$ with perturbation $t\b$ implies that
\begin{eqalign}{eq.individual.curvature.hesspath}
    \nabla^2v_*(\p+t\b)[\b,\b]&\le(1-t\varrho)^{-c_{v_*}}\nabla^2v_*(\p)[\b,\b].
\end{eqalign}
Now write $\e_{v_*}:=\nabla v_*(\p+\b)-\nabla v_*(\p)-\nabla^2v_*(\p)\b$ and consider a unit vector $\bxi\in\real^n$.
By Taylor's theorem,
\begin{eqalign}{}
    \inner{\bP\e_{v_*}}{\bxi}&=\inner{\e_{v_*}}{\bP\bxi}=\int_0^1(1-t)\nabla^3v_*(\p+t\b)[\b,\b,\bP\bxi]\diff t.
\end{eqalign}
Since $\|\bP(t)^\inv\bP\bxi\|=\|(\bI+t\diag(\bP^\inv\b))^\inv\bxi\|\le(1-t\varrho)^{-1}$, bounding the integrand gives
\begin{eqalign}{}
    |\inner{\bP\e_{v_*}}{\bxi}|&\stackrel{\eqref{eq.method0.individual.curvature}}{\le}c_{v_*}\int_0^1(1-t)\nabla^2v_*(\p+t\b)[\b,\b]\|\bP(t)^\inv\bP\bxi\|\diff t\\
    &\stackrel{\eqref{eq.individual.curvature.hesspath}}{\le}c_{v_*}\nabla^2v_*(\p)[\b,\b]\int_0^1(1-t)(1-t\varrho)^{-c_{v_*}-1}\diff t\\
    &\le\tfrac{c_{v_*}}{2(1-\varrho)^{c_{v_*}+1}}\nabla^2v_*(\p)[\b,\b],
\end{eqalign}
where the last line uses $\int_0^1(1-t)\diff t=\tfrac12$.
Taking the supremum over $\|\bxi\|=1$ proves \eqref{eq.individual.curvature.gradient}.
\myqed

\subsection{\texorpdfstring{Proof of \Cref{lem.correspondence.scalar.lift}}{Proof of the scalar lift lemma}}\label{sec.appendix.proof.correspondence.scalar.lift}
For $\lambda<0$, both sides of \eqref{eq.correspondence.scalar.lift.cone} hold automatically, since $\p,\x\in\real_+^n$ and $u(\x)\ge0$.
For $\lambda\ge0$ and any fixed $\x\in\real_+^n$, it holds that
\begin{eqalign}{}
    \min_{0\le\theta\le u(\x)}\inner{\widehat \p}{\widehat \x}&=\min_{0\le\theta\le u(\x)}\Big\{\inner{\p}{\x}-\lambda\theta\Big\}=\inner{\p}{\x}-\lambda u(\x),
\end{eqalign}
where the minimum is attained at $\theta=u(\x)$.
Requiring the last expression to be nonnegative for every $\x\in\real_+^n$ gives \eqref{eq.correspondence.scalar.lift.cone}.
Since both sides of that inequality are homogeneous of degree one in $\x$, it suffices to consider the unit-utility bundles, which gives
\begin{eqalign}{}
    \lambda&\le{\inf_{u(\x)\ge1}\inner{\p}{\x}}\underset{\eqref{eq.individual.log.unit.expenditure}}{=}\exp\left(e(\p)\right),
\end{eqalign}
and hence \eqref{eq.correspondence.scalar.lift.expenditure}.
Finally, the objective in \eqref{eq.correspondence.conjugate.lift} is decreasing in $\lambda$, so that, using \eqref{eq.correspondence.scalar.lift.expenditure} and \Cref{lem.individual.expenditure.share},
\begin{eqalign}{}
    {\inf_{\substack{\lambda>0\\{}[\p;-\lambda]\in\cU_*}}\Big\{-\log\lambda+\log w-1\Big\}}&=-e(\p)+\log w-1\\
    &\underset{\eqref{eq.individual.expenditure.conjugate}}{=}v_*(\p)+\log w=v_*\left(\tfrac1w\p\right),
\end{eqalign}
where the last equality uses the logarithmic homogeneity of $v_*$.
\myqed

\subsection{\texorpdfstring{Proof of \Cref{lem.correspondence.central.demand}}{Proof of the barrier-perturbed demand lemma}}\label{sec.appendix.proof.correspondence.central.demand}
{
For $\widehat\x=[\x;\theta]\in\intp{\cU}$, define
\begin{eqalign}{}
    t&:=\inner{\p}{\x}>0,\qquad \widehat\z:=[\z;\eta]:=t^{-1}\widehat\x.
\end{eqalign}
Since $\p\in\preal^n$, the slice $\{[\z;\eta]\in\cU:\inner{\p}{\z}=1\}$ is compact, and continuity of $u$ implies that $\eta\le C$ on this slice for some $C>0$.
A supporting affine function of the convex function $U$ therefore supplies a finite lower bound $L$ for $U(\widehat\z)$ on its interior points.
By logarithmic homogeneity, it holds that
\begin{eqalign}{}
    \inner{\p}{\x}-w\log\theta+\mu U(\widehat\x)&=t-(w+\mu\vartheta)\log t-w\log\eta+\mu U(\widehat\z)\\
    &\ge t-(w+\mu\vartheta)\log t-w\log C+\mu L.
\end{eqalign}
The last expression tends to $+\infty$ as $t\downarrow0$ or $t\uparrow\infty$, so every sublevel set is bounded.
Along a bounded sequence approaching the boundary of $\cU$, the barrier tends to $+\infty$, while $-w\log\theta$ is bounded below.
Thus the sublevel sets are compact subsets of $\intp{\cU}$, and a minimizer exists.
Strict convexity of $U$ and $\mu>0$ imply uniqueness.
}
Consider the first-order conditions,
\begin{eqalign}{eq.perturbed.kkt}
    \widehat \p^\#+\mu\nabla U(\widehat \x^\#)&=\zero, \quad \lambda^\#\theta^\#&=w.
\end{eqalign}
Using logarithmic homogeneity, we have
\begin{eqalign}{}
    \inner{\widehat \p^\#}{\widehat \x^\#}&=-\mu\inner{\nabla U(\widehat \x^\#)}{\widehat \x^\#}=\mu\vartheta,
\end{eqalign}
giving \eqref{eq.correspondence.central.expenditure}. Since $U$ is a \LHSCB{}, we have $-\nabla U(\widehat \x^\#)\in\intp{\cU_*}$, so that \eqref{eq.perturbed.kkt} implies that $\widehat \p^\#\in\intp{\cU_*}$.
By \Cref{lem.correspondence.scalar.lift}, it follows that
\begin{eqalign}{}
    \inner{\p}{\x'}\ge\lambda^\# u(\x'),
    \qquad
    \x'\in\real_+^n.
\end{eqalign}
Hence, $u(\x^*)\le\tfrac{w}{\lambda^\#}=\theta^\#\le u(\x^\#)$;
furthermore
\begin{eqalign}{}
    u\left(\tfrac{w}{w+\mu\vartheta}\x^\#\right)=\tfrac{w}{w+\mu\vartheta}u(\x^\#)\ge\tfrac{w}{w+\mu\vartheta}u(\x^*).
\end{eqalign}
Applying $-\log$ to \eqref{eq.correspondence.central.utility.ratio} proves \eqref{eq.correspondence.central.log.gap}. \myqed

\subsection{\texorpdfstring{Proof of \Cref{lem.individual.substitution.elasticity.share}}{Proof of the substitution elasticity lemma}}\label{sec.appendix.proof.individual.substitution.elasticity.share}
By \eqref{eq.individual.expenditure.share.subgradient},
\begin{eqalign}{}
    \bgamma&=\nabla_{\log\p}e=\bP\nabla e(\p),\qquad
    \bGamma=\bP\diag(\nabla e(\p)).
\end{eqalign}
Differentiating with respect to $\log\p$ gives
\begin{eqalign}{}
    \bG&=\bGamma+\bP\nabla^2e(\p)\bP\underset{\eqref{eq.individual.substitution.elasticity.matrix}}{=}
    \bGamma+\bGamma(\bSigma-\1\1^\top)\bGamma\\
    &=\bGamma+\bGamma\bSigma\bGamma-\bgamma\bgamma^\top,
\end{eqalign}
which proves \eqref{eq.individual.substitution.elasticity.share}. \myqed

\subsection{\texorpdfstring{Proof of \Cref{thm.elasticity.characterization}}{Proof of the elasticity characterization}}\label{sec.appendix.proof.elasticity.characterization}
\myparagraph{For part~\ref{item.elasticity.scaled.order}.}
For every $\alpha>0$ and $\b_1,\b_2\in\real^n$, logarithmic homogeneity implies
\begin{eqalign}{}
    \nabla^2v_*(\alpha\p)[\b_1,\b_2]&=\alpha^{-2}\nabla^2v_*(\p)[\b_1,\b_2].
\end{eqalign}
Differentiating with respect to $\alpha$ at $\alpha=1$, it holds that
\begin{eqalign}{}
    \nabla^3v_*(\p)[\p,\b_1,\b_2]&=-2\nabla^2v_*(\p)[\b_1,\b_2].
\end{eqalign}
Since $\bP^\inv\p=\1$, it holds that
\begin{eqalign}{}
    \left|\nabla^2v_*(\p)[\bP\b_1,\bP\b_2]\right|&=\tfrac12\left|\nabla^3v_*(\p)[\p,\bP\b_1,\bP\b_2]\right|\\
    &\underset{\eqref{eq.individual.scaled.directional.derivatives}}{\le}\tfrac12 T_{v_*,3}\|\bP^\inv\p\|\|\b_1\|\|\b_2\|\\
    &=\tfrac{\sqrt n}{2}T_{v_*,3}\|\b_1\|\|\b_2\|.
\end{eqalign}
{Taking the supremum over $\p\in\preal^n$ and $\|\b_1\|,\|\b_2\|\le1$ proves \eqref{eq.individual.scaled.order.comparison}.}

\myparagraph{For part~\ref{item.elasticity.expenditure}.}
\begingroup
For $\b_1,\b_2,\b_3\in\real^n$, by \eqref{eq.individual.scaled.hessians}, \eqref{eq.individual.expenditure.conjugate}, and the chain rule, it holds that
\begin{eqalign}{eq.individual.log.price.third}
    -\inner{\nabla_{\log\p}\bG[\b_1,\b_2]}{\b_3}&=-\nabla_{\log\p}^3e[\b_1,\b_2,\b_3]=\nabla_{\log\p}^3v_*[\b_1,\b_2,\b_3]\\
    &=\nabla^3v_*[\bP\b_1,\bP\b_2,\bP\b_3] +\nabla^2v_*[\bP(\b_1\circ\b_2),\bP\b_3]\\
    &\quad +\nabla^2v_*[\bP(\b_1\circ\b_3),\bP\b_2] +\nabla^2v_*[\bP(\b_2\circ\b_3),\bP\b_1]\\
    &\quad +\nabla v_*[\bP(\b_1\circ\b_2\circ\b_3)].
\end{eqalign}
\endgroup
Since $v_*$ is logarithmically homogeneous, for every $\alpha>0$, $t\in\{1,2,3\}$, and $\b_1,\ldots,\b_t\in\real^n$, it holds that
\begin{eqalign}{}
    \nabla^t v_*(\alpha\p)[\alpha\bP\b_1,\ldots,\alpha\bP\b_t]&=\nabla^t v_*(\p)[\bP\b_1,\ldots,\bP\b_t].
\end{eqalign}
Thus, the supremum in \eqref{eq.individual.scaled.constants} can be restricted to $\p\in\intp{\Delta_n}$.
By \eqref{eq.individual.conjugacy.repeated} and the homogeneity of $v_*$, it holds that
\begin{eqalign}{}
    \bP\nabla v_*(\p)&=-\tfrac1w\bP\x=-\bgamma.
\end{eqalign}
Consequently,
\begin{eqalign}{}
    T_{v_*,1}&=\sup_{\p\in\intp{\Delta_n}}\|\bP\nabla v_*(\p)\|=\sup_{\p\in\intp{\Delta_n}}\|\bgamma\|\le1.
\end{eqalign}
In view of \eqref{eq.individual.expenditure.hessian}, it holds that
\begin{eqalign}{}
    \bB_{v_*}&=\bGamma-\bG,\qquad \bG=\bGamma-\bB_{v_*}.
\end{eqalign}
Since $\bgamma\in\Delta_n$, $\|\bGamma\|=\|\bgamma\|_\infty\le1$.
Therefore,
\begin{eqalign}{}
    \|\bB_{v_*}\|&\le\|\bGamma\|+\|\bG\|\le1+\|\bG\|,\\
    \|\bG\|&\le\|\bGamma\|+\|\bB_{v_*}\|\le1+\|\bB_{v_*}\|.
\end{eqalign}
Taking the supremum over $\p\in\intp{\Delta_n}$ proves \eqref{eq.individual.share.second.comparison}.
Fix $\b_1,\b_2,\b_3$ with $\|\b_1\|,\|\b_2\|,\|\b_3\|\le1$, and define
\begin{eqalign}{}
    \ddagger&:=\nabla^2v_*[\bP(\b_1\circ\b_2),\bP\b_3]+\nabla^2v_*[\bP(\b_1\circ\b_3),\bP\b_2]\\
    &\quad+\nabla^2v_*[\bP(\b_2\circ\b_3),\bP\b_1]+\nabla v_*[\bP(\b_1\circ\b_2\circ\b_3)].
\end{eqalign}
By \eqref{eq.individual.scaled.directional.derivatives}, it holds that
\begin{eqalign}{}
    |\ddagger|&\le T_{v_*,2}\left(\|\b_1\circ\b_2\|\|\b_3\|+\|\b_1\circ\b_3\|\|\b_2\|+\|\b_2\circ\b_3\|\|\b_1\|\right)\\
    &\qquad+T_{v_*,1}\|\b_1\circ\b_2\circ\b_3\|\\
    &\le3T_{v_*,2}+T_{v_*,1}.
\end{eqalign}
In view of \eqref{eq.individual.log.price.third}, it holds that
\begin{eqalign}{}
    \left|\nabla^3v_*[\bP\b_1,\bP\b_2,\bP\b_3]\right|&=\left|-\nabla_{\log\p}^3e[\b_1,\b_2,\b_3]-\ddagger\right|\\
    &\le\left|\nabla_{\log\p}^3e[\b_1,\b_2,\b_3]\right|+|\ddagger|\\
    &\underset{\eqref{eq.individual.share.constants}}{\le} G_3+3T_{v_*,2}+T_{v_*,1};
\end{eqalign}
as well,
\begin{eqalign}{}
    \left|\nabla_{\log\p}^3e[\b_1,\b_2,\b_3]\right|&=\left|-\nabla^3v_*[\bP\b_1,\bP\b_2,\bP\b_3]-\ddagger\right|\\
    &\le\left|\nabla^3v_*[\bP\b_1,\bP\b_2,\bP\b_3]\right|+|\ddagger|\\
    &\le T_{v_*,3}+3T_{v_*,2}+T_{v_*,1}.
\end{eqalign}
Taking the supremum proves \eqref{eq.individual.share.third.comparison}.

\myparagraph{For part~\ref{item.elasticity.omega}.}
{By \eqref{eq.individual.substitution.weighted}, $\bG=\bGamma-\bgamma\bgamma^\top+\bOmega$.}
Since $\bgamma\in\Delta_n$, for every $\b\in\real^n$, it holds that
\begin{eqalign}{}
    \inner{(\bGamma-\bgamma\bgamma^\top)\b}{\b}&=\inner{\bGamma\b}{\b}-\inner{\bgamma}{\b}^2=\|\bGamma^{1/2}\b\|^2-\inner{\bGamma^{1/2}\1}{\bGamma^{1/2}\b}^2\\
    &\ge\|\bGamma^{1/2}\b\|^2-\|\bGamma^{1/2}\1\|^2\|\bGamma^{1/2}\b\|^2\\
    &=\left(1-\|\bGamma^{1/2}\1\|^2\right)\|\bGamma^{1/2}\b\|^2\\
    &=\left(1-\1^\top\bgamma\right)\|\bGamma^{1/2}\b\|^2=0.
\end{eqalign}
Thus, $0\preceq\bGamma-\bgamma\bgamma^\top\preceq\bGamma$, and
\begin{eqalign}{}
    \|\bG-\bOmega\|&=\|\bGamma-\bgamma\bgamma^\top\|\le\|\bGamma\|\le1.
\end{eqalign}
Hence, it holds that
\begin{eqalign}{}
    \|\bG\|&\le\|\bOmega\|+\|\bG-\bOmega\|\le\|\bOmega\|+1,\\
    \|\bOmega\|&\le\|\bG\|+\|\bG-\bOmega\|\le\|\bG\|+1.
\end{eqalign}
Now, for $\b_1$ with $\|\b_1\|\le1$, it holds that
\begin{eqalign}{}
    \nabla_{\log\p}\bgamma[\b_1]&\underset{\eqref{eq.individual.expenditure.hessian}}{=}\bG\b_1,\\
    \nabla_{\log\p}\bGamma[\b_1]&=\diag\left(\nabla_{\log\p}\bgamma[\b_1]\right){\underset{\eqref{eq.individual.expenditure.hessian}}{=}}\diag(\bG\b_1),\\
    \nabla_{\log\p}(\bgamma\bgamma^\top)[\b_1]&=\left(\nabla_{\log\p}\bgamma[\b_1]\right)\bgamma^\top+\bgamma\left(\nabla_{\log\p}\bgamma[\b_1]\right)^\top\\
    &=(\bG\b_1)\bgamma^\top+\bgamma(\bG\b_1)^\top.
\end{eqalign}
Since $\|\bgamma\|\le1$, $\|\b_1\|\le1$, and $\|\bG\|\le G_2$, it holds that
\begin{eqalign}{}
    &\left\|\nabla_{\log\p}\bG[\b_1]-\nabla_{\log\p}\bOmega[\b_1]\right\|=\left\|\nabla_{\log\p}\left(\bGamma-\bgamma\bgamma^\top\right)[\b_1]\right\|\\
    &=\left\|\diag(\bG\b_1)-(\bG\b_1)\bgamma^\top-\bgamma(\bG\b_1)^\top\right\|\\
    &\le\|\diag(\bG\b_1)\|+\|(\bG\b_1)\bgamma^\top\|+\|\bgamma(\bG\b_1)^\top\|\le3\|\bG\b_1\|\le3G_2.
\end{eqalign}
Consequently,
\begin{eqalign}{}
    \|\nabla_{\log\p}\bG[\b_1]\|&\le\|\nabla_{\log\p}\bOmega[\b_1]\|+3G_2,\\
    \|\nabla_{\log\p}\bOmega[\b_1]\|&\le\|\nabla_{\log\p}\bG[\b_1]\|+3G_2.
\end{eqalign}
{Since $\bG=\nabla_{\log\p}^2e$, taking the suprema over $\p\in\intp{\Delta_n}$ and $\|\b_1\|\le1$ proves the second pair of inequalities in \eqref{eq.individual.omega.equivalence}.}

\myparagraph{For part~\ref{item.elasticity.omega.bound}.}
The bound is immediate if $\Omega_1=\infty$; otherwise, for $\p\in\preal^n$ and $\|\b\|=1$, define
\begin{eqalign}{}
    \p(t)&:=\exp(\log\p+t\b),\qquad t\in\real.
\end{eqalign}
Homogeneity and the definition of $\Omega_1$ imply $\|\bOmega(\p(t))-\bOmega(\p)\|\le\Omega_1|t|$.
Since $\|\bgamma\|\le1$ and $0\preceq\bGamma-\bgamma\bgamma^\top\preceq\bI$, for every $a>0$ it holds that
\begin{eqalign}{}
    -2&\le\inner{\bgamma(\p(a))-\bgamma(\p(-a))}{\b}\\
    &=\smallint_{-a}^a\inner{\bG(\p(t))\b}{\b}\diff t\\
    &\underset{\eqref{eq.individual.substitution.weighted}}{\le}2a\left(1+\inner{\bOmega(\p)\b}{\b}\right)+\Omega_1a^2.
\end{eqalign}
The unit expenditure $\exp(e(\p))$ is concave in $\p$, so \eqref{eq.individual.substitution.weighted} gives $\bOmega\preceq0$.
Rearranging, minimizing over $a>0$, we have $\Omega_0\le\inf_{a>0}\left(1+\tfrac1a+\tfrac12\Omega_1a\right)=1+\sqrt{2\Omega_1}$.
\myqed

\subsection{\texorpdfstring{Proof of \Cref{thm.method0.elasticity.curvature}}{Proof of the characterization by the Slutsky matrix}}\label{sec.appendix.proof.elasticity.curvature}
By \eqref{eq.individual.expenditure.conjugate} and \eqref{eq.individual.slutsky}, for every $\p\in\preal^n$ and $\b\in\real^n$, we have
\begin{eqalign}{eq.slutsky.hessian}
    -\bS[\b,\b]&=\nabla^2v_*(\p)[\b,\b]-\big(\nabla v_*(\p)[\b]\big)^2.
\end{eqalign}
If $\inner{\x(\p)}{\b}=0$, then $\nabla v_*(\p)[\b]=0$ by \eqref{eq.individual.conjugacy.repeated}.
Thus, differentiating \eqref{eq.slutsky.hessian} with respect to $\log\p$ while holding $\b$ fixed, we obtain
\begin{eqalign}{eq.slutsky.tangent}
    -\big(\nabla_{\log\p}\bS[\h]\big)[\b,\b]&=\nabla^3v_*(\p)[\b,\b,\bP\h].
\end{eqalign}

\myparagraph{Necessity.}
Suppose that \eqref{eq.method0.individual.curvature} holds with constant $c_{v_*}$.
For $\inner{\x(\p)}{\b}=0$, we have
\begin{eqalign}{}
    \left\|\nabla_{\log\p}\big(\bS[\b,\b]\big)\right\|
    &\underset{\eqref{eq.slutsky.tangent}}{=}\sup_{\|\h\|=1}\left|\nabla^3v_*(\p)[\b,\b,\bP\h]\right|\\
    &\underset{\eqref{eq.method0.individual.curvature}}{\le}c_{v_*}\nabla^2v_*(\p)[\b,\b]
    \underset{\eqref{eq.slutsky.hessian}}{=}-c_{v_*}\bS[\b,\b].
\end{eqalign}
Thus, \eqref{eq.slutsky.scalar} holds with $L=c_{v_*}$.

\myparagraph{Sufficiency.}
Suppose that \eqref{eq.slutsky.scalar} holds with constant $L$.
We first show that $\Omega_0\le L$.
Fix $\p\in\preal^n$ and $j\in[n]$. Let $\1_j$ be the $j$th coordinate vector and define
\begin{eqalign}{}
    \p(t)&:=\exp(\log\p+t\1_j),\quad
    g(t):=\gamma_j(\p(t)),\quad d(t):=-\Omega_{jj}(\p(t)),\qquad t\ge0.
\end{eqalign}
Since $\tfrac{\diff}{\diff t}\log\p(t)=\1_j$ and $\bG=\bGamma+\bOmega-\bgamma\bgamma^\top$, we have
\begin{eqalign}{}
    g'(t)&=\tfrac{\diff}{\diff t}\gamma_j(\p(t))
    =\nabla_{\log\p}\gamma_j(\p(t))[\1_j]
    \underset{\eqref{eq.individual.expenditure.hessian}}{=}\inner{\bG(\p(t))\1_j}{\1_j}\\
    &=\gamma_j(\p(t))+\Omega_{jj}(\p(t))-\gamma_j(\p(t))^2\\
    &=g(t)(1-g(t))-d(t).
\end{eqalign}
To apply \eqref{eq.slutsky.scalar}, let $\b(t):=\p'(t)-g(t)\p(t)$.
Since $\p'(t)=p_j(t)\1_j$ and $\inner{\x(\p(t))}{\p(t)}=w$, we have
\begin{eqalign}{}
    \inner{\x(\p(t))}{\b(t)}
    &=\inner{\x(\p(t))}{\p'(t)}-g(t)\inner{\x(\p(t))}{\p(t)}\\
    &=p_j(t)x_j(\p(t))-wg(t)\\
    &=w\gamma_j(\p(t))-wg(t)=0.
\end{eqalign}

We next show that $\bS\p=\zero$ for every $\p\in\preal^n$.
By \eqref{eq.individual.log.unit.expenditure}, for every $\alpha>0$, we have
\begin{eqalign}{}
    \exp(e(\alpha\p))&=\inf_{u(\x)\ge1}\inner{\alpha\p}{\x}=\alpha\exp(e(\p)).
\end{eqalign}
Differentiating this identity with respect to $\alpha$ at $\alpha=1$ and then with respect to $\p$, we obtain
\begin{eqalign}{}
    \inner{\nabla\exp(e(\p))}{\p}&=\exp(e(\p)),\\
    \nabla^2\exp(e(\p))\p+\nabla\exp(e(\p))&=\nabla\exp(e(\p)).
\end{eqalign}
Hence, $\nabla^2\exp(e(\p))\p=\zero$, and by \eqref{eq.individual.slutsky},
\begin{eqalign}{}
    \bS\p&=\exp(-e(\p))\nabla^2\exp(e(\p))\p=\zero.
\end{eqalign}

Evaluating $\bOmega$ and $\bS$ at $\p(t)$ and using $\bP(t)\1_j=\p'(t)$, we have
\begin{eqalign}{}
    d(t)&=-\bOmega[\1_j,\1_j]
    \underset{\eqref{eq.individual.slutsky}}{=}-\bS[\p'(t),\p'(t)]\\
    &=-\bS[\b(t)+g(t)\p(t),\b(t)+g(t)\p(t)]\\
    &=-\bS[\b(t),\b(t)]-2g(t)\bS[\b(t),\p(t)]-g(t)^2\bS[\p(t),\p(t)]\\
    &=-\bS[\b(t),\b(t)].
\end{eqalign}
Since $\p''(t)=\p'(t)$, substituting the expression for $g'(t)$ yields
\begin{eqalign}{}
    \b'(t)&=\p''(t)-g'(t)\p(t)-g(t)\p'(t)\\
    &=(1-g(t))\p'(t)-\big(g(t)(1-g(t))-d(t)\big)\p(t)\\
    &=(1-g(t))\b(t)+d(t)\p(t).
\end{eqalign}
Differentiating $d(t)=-\bS[\b(t),\b(t)]$ and using $\bS\p(t)=\zero$, we obtain
\begin{eqalign}{}
    d'(t)&=-\big(\nabla_{\log\p}\bS[\1_j]\big)[\b(t),\b(t)]-2\bS[\b'(t),\b(t)]\\
    &=-\big(\nabla_{\log\p}\bS[\1_j]\big)[\b(t),\b(t)]+2(1-g(t))d(t)\\
    &\underset{\eqref{eq.slutsky.scalar}}{\ge}-Ld(t)+2(1-g(t))d(t).
\end{eqalign}
Let $R(t):=\exp(-\int_0^t(1-g(s))\diff s)$. Since $g(t)\in[0,1]$ and $d(t)\ge0$, we have
\begin{eqalign}{}
    \tfrac{\diff}{\diff t}\big(e^{Lt}R(t)d(t)\big)&\ge e^{Lt}R(t)(1-g(t))d(t)\ge0.
\end{eqalign}
Thus, $R(t)d(t)\ge e^{-Lt}d(0)$. Using the expression for $g'(t)$, we obtain
\begin{eqalign}{}
    \tfrac{\diff}{\diff t}\big(R(t)g(t)\big)&=-R(t)d(t)\le-e^{-Lt}d(0).
\end{eqalign}
Integrating over $[0,t]$ gives
\begin{eqalign}{}
    d(0)\int_0^t e^{-Ls}\diff s&\le g(0)-R(t)g(t)\le g(0).
\end{eqalign}
Letting $t\to\infty$ gives $d(0)\le Lg(0)$, including $d(0)=0$ when $L=0$.
Thus, $-\Omega_{jj}(\p)\le L\gamma_j(\p)$ for every $j\in[n]$. Since $-\bOmega\succeq\zero$,
\begin{eqalign}{}
    \|\bOmega(\p)\|&\le\trace\left(-\bOmega(\p)\right)\le L\smallsum_{j\in[n]}\gamma_j(\p)=L.
\end{eqalign}
Taking the supremum over $\p\in\intp{\Delta_n}$ gives $\Omega_0\le L$.

We now prove \eqref{eq.method0.individual.curvature} for arbitrary $\b,\b'\in\real^n$. Let
\begin{eqalign}{}
    a&:=\tfrac1w\inner{\x(\p)}{\b},\qquad \y:=\b-a\p,\qquad
    \h:=\bP^\inv\b',\qquad E:=-\bS[\y,\y].
\end{eqalign}
Since $\inner{\p}{\x(\p)}=w$, we have
\begin{eqalign}{}
    \inner{\x(\p)}{\y}&=\inner{\x(\p)}{\b}-a\inner{\x(\p)}{\p}=wa-aw=0.
\end{eqalign}
By \eqref{eq.slutsky.hessian} and $\bS\p=\zero$, we obtain
\begin{eqalign}{}
    \nabla^2v_*(\p)[\b,\b]&=\big(\nabla v_*(\p)[\b]\big)^2-\bS[\b,\b]\\
    &=a^2-\bS[\y+a\p,\y+a\p]\\
    &=a^2-\bS[\y,\y]=a^2+E,\\
    \left|\nabla^3v_*(\p)[\y,\y,\b']\right|
    &\underset{\eqref{eq.slutsky.tangent}}{=}\left|\big(\nabla_{\log\p}\bS[\h]\big)[\y,\y]\right|
    \underset{\eqref{eq.slutsky.scalar}}{\le}LE\|\h\|.
\end{eqalign}
Logarithmic homogeneity gives $\nabla^3v_*[\p,\b,\b']=-2\nabla^2v_*[\b,\b']$ and $\nabla^2v_*[\p,\b']=\inner{\bgamma}{\h}$.
By Cauchy-Schwarz,
\begin{eqalign}{}
    |\nabla^2v_*[\y,\b']|&=|\bS[\y,\b']|\le\sqrt{E}\sqrt{-\bOmega[\h,\h]}\le\sqrt{\Omega_0 E}\|\h\|.
\end{eqalign}
Expanding in $\b=\y+a\p$ and using $\|\bgamma\|\le1$ and $2|a|\sqrt E\le a^2+E$, we obtain
\begin{eqalign}{eq.slutsky.bound}
    |\nabla^3v_*[\b,\b,\b']|
    &=\left|\nabla^3v_*[\y,\y,\b']-4a\nabla^2v_*[\y,\b']-2a^2\inner{\bgamma}{\h}\right|\\
    &\le\big(LE+4|a|\sqrt{\Omega_0 E}+2a^2\big)\|\h\|\\
    &\le\left(\max\{2,L\}+2\sqrt{\Omega_0}\right)(a^2+E)\|\h\|.
\end{eqalign}
Since $\Omega_0\le L$, \eqref{eq.slutsky.bound} gives \eqref{eq.method0.individual.curvature} with $c_{v_*}=\max\{2,L\}+2\sqrt L$.
\myqed

\subsection{\texorpdfstring{Proof of \Cref{lem.plc.preference.cone}}{Proof of the PLC preference cone lemma}}\label{sec.appendix.proof.plc.preference.cone}
Since $\theta\le u(\x)$, the primal representation is apparent.
By the definition, $\widehat \p\in\cU_*$ if and only if
\begin{eqalign}{}
    \inner{\p}{\x}-\lambda\theta&\ge0,\qquad\forall[\x;\theta]\in\real_+^n\times\real_+\text{ with }\inner{\a_k}{\x}-\theta\ge0,\ k\in[K].
\end{eqalign}
By Farkas' lemma, this is equivalent to the existence of nonnegative multipliers for the defining inequalities such that
\begin{eqalign}{}
    \smallsum_{k\in[K]}\alpha_k\a_k&\le\p,\qquad\smallsum_{k\in[K]}\alpha_k\ge\lambda,\qquad\alpha_k\ge0,\ k\in[K].
\end{eqalign}
This proves \eqref{eq.plc.dual.cone}.
\myqed

\section{\texorpdfstring{Additional proofs in \Cref{sec.method0}}{Additional proofs in Section 4}}\label{sec.appendix.method0}

\subsection{\texorpdfstring{{Proof of \Cref{lem.method0.social.slc}}}{Proof of SLC and curvature of the social objective}}\label{sec.appendix.proof.method0.social.slc}
In the price space, similar to the indexing of $\q$, we write $\h\in \real^M$ using the following form,
\begin{eqalign}{}
    \h=[\h_0;\h_1;\ldots;\h_m],\quad \h_0\in\real^{n-d},\quad \h_i\in\real^d.
\end{eqalign}
That is, $\h_0$ is the perturbation of the common private prices and $\h_i$ is the perturbation of the personalized public prices of agent $i$.
In view of \eqref{eq.individual.scaled.directional.derivatives}, by taking $\bxi_i:=[\h_0;\h_i]$ and $\bP_i:=\diag(\p_i)$, we have
\begin{eqalign}{}
    |\nabla^3\varphi_*(\q)[\h,\h,\h]|&=\left|\smallsum_i w_i\nabla^3v_{i,*}(\p_i)[\bxi_i,\bxi_i,\bxi_i]\right|\\
    &\le\smallsum_i w_iT_{v_{i,*},3}\|\bP_i^\inv\bxi_i\|^3\\
    &\le\smallsum_i w_iT_{v_{i,*},3}\|\bD^\inv\h\|^3.
\end{eqalign}
The last inequality holds because $\bP_i^\inv\bxi_i$ is a subvector of $\bD^\inv\h$.
The same argument with three directions $\h_j$ bounds the absolute mixed derivative by $T_{\varphi_*}\prod_{j=1}^3\|\bD^\inv\h_j\|$.
Since $\|\diag(\q+t\h)^\inv\bD\|\le(1-t\rho)^\inv$ for $t\in[0,1]$, using the same argument in \Cref{thm.individual.primal.scaled.lipschitz}, we have
\begin{eqalign}{}
    \left\|\bD\left(\nabla\varphi_*(\q_+)-\nabla\varphi_*(\q)-\nabla^2\varphi_*(\q)\h\right)\right\|&=\left\|\bD\smallint_0^1(1-t)\nabla^3\varphi_*(\q+t\h)[\h,\h]\diff t\right\|\\
    &\le T_{\varphi_*}\rho^2\smallint_0^1\tfrac{1-t}{(1-t\rho)^3}\diff t=\tfrac{T_{\varphi_*}\rho^2}{2(1-\rho)},
\end{eqalign}
which proves \eqref{eq.method0.social.gradient.remainder}.

Suppose now that each $v_{i,*}$ satisfies \eqref{eq.method0.individual.curvature} with constant $c_{v_{i,*}}$.
For $\h'$ write $\bxi_i'=[\h_0';\h_i']$, so $\|\bP_i^\inv\bxi_i'\|\le\|\bD^\inv\h'\|$.
Applying \eqref{eq.method0.individual.curvature} to each block and summing with weights $w_i$, we have
\begin{eqalign}{}
    |\nabla^3\varphi_*(\q)[\h,\h,\h']|&\le\smallsum_i w_i\left|\nabla^3v_{i,*}(\p_i)[\bxi_i,\bxi_i,\bxi_i']\right|\\
    &\le\smallsum_i w_i c_{v_{i,*}}\nabla^2v_{i,*}(\p_i)[\bxi_i,\bxi_i]\|\bP_i^\inv\bxi_i'\|\\
    &\le c_{\varphi_*}\nabla^2\varphi_*(\q)[\h,\h]\|\bD^\inv\h'\|,
\end{eqalign}
which proves \eqref{eq.method0.social.curvature}.
\myqed

\subsection{\texorpdfstring{{Proof of \Cref{lem.method0.barrier.attainment}}}{Proof of barrier attainment}}\label{sec.appendix.proof.method0.barrier.attainment}
\begingroup
We first claim that there exists a constant $c_0>0$, independent of $\q$, such that
\begin{eqalign}{eq.qmethods.1}
    \|\q\|&\le c_0(1+\inner{\1}{\bpi}),\qquad\forall\q\in\intp{\cD}.
\end{eqalign}
\endgroup
By \eqref{eq.production.strict.feasibility}, we can choose $[\r^0;\y^0]\in\intp{\cC}$ with $\y^0>\zero$.
For every $\q\in{\intp{\cD}}$, conic duality implies
\begin{eqalign}{}
    0&\le\inner{[\r^0;\y^0]}{\zeta(\q)}\\
    &=\inner{\r^0}{\bpi}+\inner{\y^0}{\1}-\smallsum_i\inner{\y^0}{\t_i}.
\end{eqalign}
\begingroup
If $d=0$, then $\q=\bpi$ and $\|\q\|\le\inner{\1}{\bpi}$, so we may take $c_0=1$.
For $d>0$, define
\begin{eqalign}{}
    \eta&:=\min_j y_j^0>0,\qquad c_0:=\max\left\{1+\tfrac{\|\r^0\|_\infty}{\eta},\tfrac{\|\y^0\|_1}{\eta}\right\}.
\end{eqalign}
Since $\bpi,\t_i\ge\zero$ and $\y^0\ge\eta\1$,
\begin{eqalign}{}
    \|\q\|&\le\|\q\|_1=\inner{\1}{\bpi}+\smallsum_i\inner{\1}{\t_i}\\
    &\le\inner{\1}{\bpi}+\tfrac1\eta\smallsum_i\inner{\y^0}{\t_i}\\
    &\le\inner{\1}{\bpi}+\tfrac1\eta\left(\inner{\r^0}{\bpi}+\inner{\y^0}{\1}\right)\\
    &\le\left(1+\tfrac{\|\r^0\|_\infty}{\eta}\right)\inner{\1}{\bpi}+\tfrac{\|\y^0\|_1}{\eta}\le c_0(1+\inner{\1}{\bpi}).
\end{eqalign}
This proves \eqref{eq.qmethods.1}.
In either of the above two cases, set $R:=1+\|\q\|$ and fix $\bar\v\in\intp{\cC_*}$.
Using $\q=(\bpi,\t_1,\ldots,\t_m)$,
\begin{eqalign}{eq.method0.production.map.norm.bound}
    \left\|\tfrac1R\zeta(\q)\right\|&=\tfrac1R\left\|[\bpi;\1-\smallsum_i\t_i]\right\|=\tfrac1R\left\|[\bpi;-\smallsum_i\t_i]+[\zero;\1]\right\|\\
    &\le\tfrac{\left\|[\bpi;-\smallsum_i\t_i]\right\|+\|\1_d\|}{R}=\tfrac{\sqrt{\|\bpi\|^2+\|\smallsum_i\t_i\|^2}+\sqrt d}{R}\\
    &\le\tfrac{\sqrt{\|\bpi\|^2+m\smallsum_i\|\t_i\|^2}+\sqrt d}{R}\le\tfrac{\sqrt{m\left(\|\bpi\|^2+\smallsum_i\|\t_i\|^2\right)}+\sqrt d}{R}\\
    &=\tfrac{\sqrt m\|\q\|+\sqrt d}{1+\|\q\|}\le\sqrt{\max\{d,m\}}.
\end{eqalign}
Letting $c_B:=\sqrt{\max\{d,m\}}\|\nabla B_*(\bar\v)\|-B_*(\bar\v)-\vartheta_B,$ by convexity and logarithmic homogeneity, it holds that
\begin{eqalign}{}
    B_*\left(\tfrac1R\zeta(\q)\right)&\ge B_*(\bar\v)+\inner{\nabla B_*(\bar\v)}{\tfrac1R\zeta(\q)-\bar\v}\\
    &=B_*(\bar\v)+\vartheta_B+\inner{\nabla B_*(\bar\v)}{\tfrac1R\zeta(\q)}\\
    &\underset{\eqref{eq.method0.production.map.norm.bound}}{\ge} B_*(\bar\v)+\vartheta_B-\sqrt{\max\{d,m\}}\|\nabla B_*(\bar\v)\|=-c_B.
\end{eqalign}
\endgroup
We have
\begin{eqalign}{}
    -\inner{\1}{\log\q}&\ge-M\log R,
\end{eqalign}
and
\begin{eqalign}{}
    v_{i,*}\left(\tfrac1{w_i}\p_i\right)&\ge v_{i,*}\left(\tfrac R{w_i}\1\right)=v_{i,*}(\1)+\log w_i-\log R,\\
    B_*(\zeta(\q))&=B_*\left(\tfrac1R\zeta(\q)\right)-\vartheta_B\log R\ge-c_B-\vartheta_B\log R.
\end{eqalign}
\begingroup
Hence, we see that $f_\mu(\q)$ is bounded below:
\begin{eqalign}{}
    f_\mu(\q)&\ge\inner{\1}{\bpi}-\left(\smallsum_iw_i+\mu\vartheta_{\Phi}\right)\log R+\smallsum_iw_i\bigl(v_{i,*}(\1)+\log w_i\bigr)-\mu c_B\\
    &\ge\tfrac{\|\q\|}{c_0}-\left(\smallsum_iw_i+\mu\vartheta_{\Phi}\right)\log(1+\|\q\|)\\
    &\quad+\smallsum_iw_i\bigl(v_{i,*}(\1)+\log w_i\bigr)-\mu c_B-1.
\end{eqalign}
\endgroup
\begingroup
By \Cref{thm.primal.dual.value},
\begin{eqalign}{}
    f_\mu(\q)&\ge-\min_{\z\in\cZ}\varphi(\z)+\mu\Phi(\q).
\end{eqalign}
Consequently,
\begin{eqalign}{}
    \lim_{\substack{\|\q\|\to\infty\\\q\in\intp{\cD}}}f_\mu(\q)&=+\infty,\quad
    \lim_{\substack{\q\to\bar\q\\\q\in\intp{\cD}}}f_\mu(\q)=+\infty,~\forall\bar\q\in\partial\cD.
\end{eqalign}
Thus the sublevel sets of $f_\mu$ are compact, and the minimum is attained in $\intp{\cD}$; since $\nabla^2 f_\mu\succeq\mu\nabla^2\Phi\succ\zero$, it is unique.
\endgroup
\myqed

\subsection{\texorpdfstring{{Proof of \Cref{lem.method0.initialization}}}{Proof of initialization}}\label{sec.appendix.proof.method0.initialization}
Note that $\nabla\psi(\q^0)=[\1;\zero;\ldots;\zero]+\mu^0\nabla\Phi(\q^0)$.
By logarithmic homogeneity, $v_{i,*}(\tfrac{\p_i}{w_i})=v_{i,*}(\p_i)+\log w_i$.
In view of \eqref{eq.method0.central.path}, it holds that
\begingroup
\begin{eqalign}{}
    \nabla f_{\mu^0}(\q^0)&=\nabla\psi(\q^0)+\underbrace{\left[\smallsum_{i\in[m]}w_i(\nabla v_{i,*})_{\subf};w_1(\nabla v_{1,*})_{\subl};\ldots;w_m(\nabla v_{m,*})_{\subl}\right]}_{=:\ddagger},
\end{eqalign}
\endgroup
where $\nabla v_{i,*}$ is evaluated at $\p_i^0$.
\begingroup
Set
\begin{eqalign}{}
    \bD^0&:=\diag(\q^0),\qquad\bP_i^0:=\diag(\p_i^0).
\end{eqalign}
By \eqref{eq.method0.dual.barrier}, $\nabla^2\Phi(\q^0)\succeq(\bD^0)^{-2}$, and by \Cref{lem.individual.euler,lem.individual.conjugacy}, $-\nabla v_{i,*}\ge\zero$, so
\begin{eqalign}{}
    \|\ddagger\|_{(\nabla^2\Phi(\q^0))^\inv}&\le\|\bD^0\ddagger\|\\
    &\le\smallsum_i w_i\|\bP_i^0\nabla v_{i,*}\|\le-\smallsum_i w_i\inner{\nabla v_{i,*}}{\p_i^0}=\smallsum_i w_i.
\end{eqalign}
By \eqref{eq.method0.scaled.proximity} and the triangle inequality,
\begin{eqalign}{}
    \mu^0\chi(\q^0,\mu^0)&=\|\nabla f_{\mu^0}(\q^0)\|_{\bW(\q^0)^\inv}\\
    &\le\|\nabla\psi(\q^0)\|_{\bW(\q^0)^\inv}+\smallsum_iw_i\le\mu^0Q,
\end{eqalign}
where the last inequality follows from \eqref{eq.method0.auxiliary.accuracy} and the choice of $\mu^0$.
\endgroup
\myqed
\subsection{\texorpdfstring{Proof of \Cref{lem.method0.short.step}}{Step length and decrease in the objective function}}\label{sec.appendix.proof.method0.short.step}
\myparagraph{For part (1)} Let $r:=\|\Delta\q\|_{\bW}$. Recall the regularized Newton equation \eqref{eq.update},
\begin{eqalign}{}
    \left(\nabla^2 f_\mu(\q)+\alpha\bW\right)\Delta\q&=-\nabla f_\mu(\q).
\end{eqalign}
Hence, it holds that
\begin{eqalign}{eq.method0.newton.direction.bound}
    \nabla^2 f_\mu(\q)[\Delta\q,\Delta\q]+\alpha r^2
    &=-\inner{\nabla f_\mu(\q)}{\Delta\q}\\
    &\le\|\nabla f_\mu(\q)\|_{\bW^\inv}\|\Delta\q\|_{\bW}
    \underset{\eqref{eq.method0.scaled.proximity}}{=}\mu\chi r.
\end{eqalign}
Hence, $\alpha r^2\le\mu\chi r$.
Since $\chi>\tfrac18$, we have $\nabla f_\mu(\q)\ne\zero$ and hence $r>0$. Dividing by $\alpha r$ gives $r\le\tfrac{\mu\chi}{\alpha}$.
In statement~(1) of \Cref{thm.method0.short.step}, we have $\alpha\ge4\mu\chi$ by definition.
In statement~(2), the same bound follows from $\alpha=4c_{\varphi_*}\mu\chi$ and $c_{\varphi_*}\ge2$.
Thus, in either case, $r\le\tfrac14$.
By self-concordance of $\Phi$, $\q_+\in\intp{\cD}$. This proves part~(1).

\myparagraph{For part (2)} We first estimate the error in the linear approximation of the gradient.
For $\psi=\varphi_*,\Phi$ or $f_\mu$, write
\begin{eqalign}{}
    \e_\psi&:=\nabla\psi(\q_+)-\nabla\psi(\q)-\nabla^2\psi(\q)\Delta\q.
\end{eqalign}
By \eqref{eq.update}, we have
\begin{eqalign}{eq.method0.curvature.objective.remainder}
    \nabla f_\mu(\q_+)+\alpha\bW\Delta\q&=\e_{f_\mu}=\e_{\varphi_*}+\mu\e_\Phi.
\end{eqalign}
We show that $\|\e_{f_\mu}\|_{\bW^\inv}\le\tfrac12\alpha r$ for both choices of $\alpha$.
Recall that by \eqref{eq.method0.metric}, $\bW=\nabla^2\Phi(\q)\succeq\bD^{-2}$ and hence $\bW^\inv\preceq\bD^2$. Thus,
\begin{eqalign}{}
    \|\bD^\inv\Delta\q\|^2
    &=\inner{\bD^{-2}\Delta\q}{\Delta\q}
    \le\inner{\bW\Delta\q}{\Delta\q}=\|\Delta\q\|_{\bW}^2=r^2,\\
    \|\e_{\varphi_*}\|_{\bW^\inv}^2
    &=\inner{\bW^\inv\e_{\varphi_*}}{\e_{\varphi_*}}
    \le\inner{\bD^2\e_{\varphi_*}}{\e_{\varphi_*}}=\|\bD\e_{\varphi_*}\|^2.
\end{eqalign}
By self-concordance of $\Phi$, we also have $\|\e_\Phi\|_{\bW^\inv}\le\tfrac{r^2}{1-r}$.

\noindent Under statement~(1) of \Cref{thm.method0.short.step}, $\alpha^2\ge16(T_{\varphi_*}+2\mu)\mu\chi$.
Since $r\le\tfrac{\mu\chi}{\alpha}$, we have
\begin{eqalign}{}
    (T_{\varphi_*}+2\mu)r\le(T_{\varphi_*}+2\mu)\tfrac{\mu\chi}{\alpha}\le \tfrac{\alpha}{16}.
\end{eqalign}
Hence, by \eqref{eq.method0.social.gradient.remainder},
\begin{eqalign}{}
    \|\e_{f_\mu}\|_{\bW^\inv}
    &\le\|\e_{\varphi_*}\|_{\bW^\inv}+\mu\|\e_\Phi\|_{\bW^\inv}\\
    &\le\frac{T_{\varphi_*}r^2}{2(1-r)}+\frac{\mu r^2}{1-r}
    \le\frac{\alpha r}{32(1-r)}\le\tfrac12\alpha r.
\end{eqalign}
Under statement~(2) of \Cref{thm.method0.short.step}, $\alpha=4c_{\varphi_*}\mu\chi$ and hence $c_{\varphi_*}r\le\tfrac14$.
By Bernoulli's inequality,
\begin{eqalign}{}
    (1-r)^{c_{\varphi_*}+1}&\ge1-c_{\varphi_*}r-r\ge1-\tfrac14-\tfrac14=\tfrac12.
\end{eqalign}
Each agent's scaled price change is a subvector of $\bD^\inv\Delta\q$ and thus has norm at most $r$.
Applying \eqref{eq.individual.curvature.gradient} to each agent and summing with weights $w_i$, we obtain
\begin{eqalign}{}
    \|\e_{\varphi_*}\|_{\bW^\inv}
    &\le\|\bD\e_{\varphi_*}\|
    \le\frac{c_{\varphi_*}}{2(1-r)^{c_{\varphi_*}+1}}\nabla^2\varphi_*(\q)[\Delta\q,\Delta\q]\\
    &\le c_{\varphi_*}\nabla^2\varphi_*(\q)[\Delta\q,\Delta\q].
\end{eqalign}
By \eqref{eq.method0.curvature.objective.remainder} and the triangle inequality, we have
\begin{eqalign}{}
    \|\e_{f_\mu}\|_{\bW^\inv}
    &\le\|\e_{\varphi_*}\|_{\bW^\inv}+\mu\|\e_\Phi\|_{\bW^\inv}\\
    &\le c_{\varphi_*}\nabla^2\varphi_*(\q)[\Delta\q,\Delta\q]+\tfrac{\mu r^2}{1-r}\\
    &\le c_{\varphi_*}\nabla^2 f_\mu(\q)[\Delta\q,\Delta\q]
    \underset{\eqref{eq.method0.newton.direction.bound}}{\le}c_{\varphi_*}\mu\chi r=\tfrac14\alpha r,
\end{eqalign}
where we used $\tfrac1{1-r}\le\tfrac43\le c_{\varphi_*}$ and $\nabla^2\Phi(\q)[\Delta\q,\Delta\q]=r^2$.
Now, by convexity of $f_\mu$ and \eqref{eq.method0.curvature.objective.remainder},
\begin{eqalign}{eq.descent}
    f_\mu(\q)-f_\mu(\q_+)
    &\ge-\inner{\nabla f_\mu(\q_+)}{\Delta\q}
    =\alpha r^2-\inner{\e_{f_\mu}}{\Delta\q}\\
    &\ge\alpha r^2-\|\e_{f_\mu}\|_{\bW^\inv}\|\Delta\q\|_{\bW} \\
    &= \alpha r^2-\|\e_{f_\mu}\|_{\bW^\inv}r \ge\tfrac12\alpha r^2.
\end{eqalign}
By self-concordance of $\Phi$, $\bW(\q_+)\succeq(1-r)^2\bW$. Hence,
\begin{eqalign}{}
    \mu\chi_+&=\|\nabla f_\mu(\q_+)\|_{\bW(\q_+)^\inv}
    \le\frac{\alpha r+\|\e_{f_\mu}\|_{\bW^\inv}}{1-r}
    \le\frac{3\alpha r}{2(1-r)}\le2\alpha r.
\end{eqalign}
That is $r\ge\tfrac{\mu\chi_+}{2\alpha}$. Hence,
\begin{eqalign}{}
    f_\mu(\q)-f_\mu(\q_+)\ge\tfrac12\alpha r^2 \ge \tfrac12\alpha(\tfrac{\mu\chi_+}{2\alpha})^2=\tfrac{\mu^2\chi_+^2}{8\alpha}.
\end{eqalign}
This completes the proof.
\myqed

\subsection{\texorpdfstring{Proof of \Cref{lem.method0.recentering}}{Proof of recentering under scaled smoothness}}\label{sec.appendix.proof.method0.recentering}
\myparagraph{For part (1)} Since $\q\in\cQ(\mu,\tfrac18)$ and $\mu_+=\sigma\mu$, by \eqref{eq.method0.central.path} and \eqref{eq.method0.scaled.proximity}, we have
\begin{eqalign}{eq.method0.parameter.transfer}
    \mu_+\chi(\q,\mu_+)
    &=\|\nabla f_\mu(\q)-(1-\sigma)\mu\nabla\Phi(\q)\|_{\bW^\inv}\\
    &\underset{\eqref{eq.method0.metric}}{\le}\mu\left(\tfrac18+(1-\sigma)\sqrt{\vartheta_\Phi}\right)
    \underset{\eqref{eq.method0.short.step.factor}}{\le}\tfrac{\mu_+}6.
\end{eqalign}
That is, $\q\in\cQ(\mu_+,\tfrac16)$.

\myparagraph{For part (2)} Suppose that $\q\in\cQ(\mu_+,\tfrac16)$ and keep $\mu_+$ fixed. We first show that
\begin{eqalign}{eq.reg.transfer}
    f_{\mu_+}(\q)-f_{\mu_+}(\q_{\mu_+})&\le\tfrac{\mu_+}{30}.
\end{eqalign}
Let $r:=\|\q-\q_{\mu_+}\|_{\bW}$.
By self-concordance of $\Phi$, we have $\|\q-\q_{\mu_+}\|_{\bW(\q-t(\q-\q_{\mu_+}))}\ge \tfrac{r}{1+tr}$ for every $t\in[0,1]$.
Since $\nabla f_{\mu_+}(\q_{\mu_+})=\zero$ and $\nabla^2 f_{\mu_+}\succeq\mu_+\bW$, we obtain
\begin{eqalign}{}
    \tfrac{\mu_+ r}6&\underset{\eqref{eq.method0.scaled.proximity}}{\ge}\inner{\nabla f_{\mu_+}(\q)}{\q-\q_{\mu_+}}
    =\int_0^1\nabla^2 f_{\mu_+}(\q-t(\q-\q_{\mu_+}))[\q-\q_{\mu_+}]^{\otimes 2}\diff t\\
    &\ge\mu_+\int_0^1\frac{r^2}{(1+tr)^2}\diff t=\frac{\mu_+ r^2}{1+r}.
\end{eqalign}
That is, $r\le\tfrac15$. Hence, by convexity of $f_{\mu_+}$,
\begin{eqalign}{}
    f_{\mu_+}(\q)-f_{\mu_+}(\q_{\mu_+})
    &\le\inner{\nabla f_{\mu_+}(\q)}{\q-\q_{\mu_+}}\le\tfrac{\mu_+ r}6\le\tfrac{\mu_+}{30}.
\end{eqalign}
We now calculate the number of Newton steps needed to come back to $\cQ(\mu_+,\tfrac18)$.
Since $\sqrt{\chi}\le\sqrt8\chi$ whenever $\chi>\tfrac18$, the choice of $\alpha$ in statement~(1) of \Cref{thm.method0.short.step} gives
\begin{eqalign}{eq.stage.constant}
    \alpha=4\max\left\{\mu_+\chi,\sqrt{(T_{\varphi_*}+2\mu_+)\mu_+\chi}\right\}&\le4\mu_+\chi\underbrace{\sqrt{8\left(2+\tfrac{T_{\varphi_*}}{\mu_+}\right)}}_{(\ddagger)}.
\end{eqalign}
Indeed, by \eqref{eq.stage.constant}, we have $8\alpha\le32\mu_+\chi(\ddagger)$. Hence,
\begin{eqalign}{}
    f_{\mu_+}(\q)-f_{\mu_+}(\q_+)
    &\underset{\eqref{eq.method0.recentering.bound}}{\ge}\frac{\mu_+^2\chi_+^2}{8\alpha}\ge\frac{\mu_+^2\chi_+^2}{32\mu_+\chi(\ddagger)}
    =\frac{\mu_+\chi}{32(\ddagger)}\left(\frac{\chi_+}{\chi}\right)^2\\
    &\ge\frac{\mu_+}{256(\ddagger)}\left(\frac{\chi_+}{\chi}\right)^2.
\end{eqalign}
The last inequality holds since $\chi>\tfrac18$.
Let $\chi_j$ be the proximity measure after $j$ Newton steps at $\mu_+$. By construction, $\chi_0\le\tfrac16$.
Suppose that after $k\ge1$ Newton steps, a further step is needed. That is, $\chi_k>\tfrac18$ and so $\tfrac{\chi_k}{\chi_0}\ge\tfrac34$.
Summing over the first $k$ Newton steps and using the arithmetic-geometric mean inequality, we obtain
\begin{eqalign}{eq.amgm}
    \frac{\mu_+}{30}&\underset{\eqref{eq.reg.transfer}}{\ge}
    \frac{\mu_+}{256(\ddagger)}\sum_{j=0}^{k-1}\left(\frac{\chi_{j+1}}{\chi_j}\right)^2\\
    &\ge\frac{k\mu_+}{256(\ddagger)}\left(\prod_{j=0}^{k-1}\frac{\chi_{j+1}}{\chi_j}\right)^{\tfrac2k}
    =\frac{k\mu_+}{256(\ddagger)}\left(\frac{\chi_k}{\chi_0}\right)^{\tfrac2k}\\
    &\ge\frac{k\mu_+}{256(\ddagger)}\left(\frac34\right)^{\tfrac2k}
    \ge\frac{k\mu_+}{256(\ddagger)}\left(\frac34\right)^2
    =\frac{9k\mu_+}{4096(\ddagger)}.
\end{eqalign}
Thus $k\le16(\ddagger)$. Hence, we obtain $\q\in\cQ(\mu_+,\tfrac18)$ after at most $1+16(\ddagger)$ Newton steps.
\myqed

\subsection{\texorpdfstring{Proof of \Cref{lem.method0.curvature.recentering}}{Proof of recentering under the curvature bound}}\label{sec.appendix.proof.method0.curvature.recentering}
\myparagraph{For part (1)} Applying \eqref{eq.method0.parameter.transfer} with $\mu_+=\sigma\mu$ gives $\chi(\q,\mu_+)\le\tfrac16$. This part is similar to the proof of part (1) in \Cref{sec.appendix.proof.method0.recentering}.

\myparagraph{For part (2)} Suppose that $\q\in\cQ(\mu_+,\tfrac16)$ and keep $\mu_+$ fixed. Similar to \eqref{eq.reg.transfer}, we again have,
\begin{eqalign}{}
    f_{\mu_+}(\q)-f_{\mu_+}(\q_{\mu_+})&\le\tfrac{\mu_+}{30}.
\end{eqalign}
Let $\q_j$ be the iterate after $j$ Newton steps at $\mu_+$, with $\q_0=\q$, and write $\chi_j=\chi(\q_j,\mu_+)$.
If $\chi_j>\tfrac18$, we choose $\alpha=4c_{\varphi_*}\mu_+\chi_j$ as in statement~(2) of \Cref{thm.method0.short.step} and take the Newton step from $\q_j$ to $\q_{j+1}$.
By \Cref{lem.method0.short.step}, we have
\begin{eqalign}{}
    f_{\mu_+}(\q_j)-f_{\mu_+}(\q_{j+1})
    &\underset{\eqref{eq.method0.recentering.bound}}{\ge}\frac{\mu_+^2\chi_{j+1}^2}{8\alpha}
    =\frac{\mu_+^2\chi_{j+1}^2}{32c_{\varphi_*}\mu_+\chi_j}\\
    &=\frac{\mu_+\chi_j}{32c_{\varphi_*}}\left(\frac{\chi_{j+1}}{\chi_j}\right)^2
    \ge\frac{\mu_+}{256c_{\varphi_*}}\left(\frac{\chi_{j+1}}{\chi_j}\right)^2.
\end{eqalign}
The last inequality holds since $\chi_j>\tfrac18$.
Suppose that after $k\ge1$ Newton steps, a further step is needed.
Since $\chi_0\le\tfrac16$ and $\chi_k>\tfrac18$, summing over the first $k$ steps and applying the arithmetic-geometric mean inequality gives
\begin{eqalign}{}
    \frac{\mu_+}{30}
    &\ge f_{\mu_+}(\q_0)-f_{\mu_+}(\q_k)\ge\frac{\mu_+}{256c_{\varphi_*}}\sum_{j=0}^{k-1}\left(\frac{\chi_{j+1}}{\chi_j}\right)^2\\
    &\ge\frac{k\mu_+}{256c_{\varphi_*}}\left(\frac{\chi_k}{\chi_0}\right)^{\tfrac2k}\\
    &\ge\frac{k\mu_+}{256c_{\varphi_*}}\left(\frac34\right)^{\tfrac2k}
    \ge\frac{k\mu_+}{256c_{\varphi_*}}\left(\frac34\right)^2
    =\frac{9k\mu_+}{4096c_{\varphi_*}}.
\end{eqalign}
Thus $k\le16c_{\varphi_*}$. Hence, we obtain $\q\in\cQ(\mu_+,\tfrac18)$ after at most $1+16c_{\varphi_*}$ Newton steps.
\myqed
\section{\texorpdfstring{Additional proofs in \Cref{sec.comparison.ces}}{Additional proofs in Section 6}}\label{sec.appendix.comparison}

\subsection{\texorpdfstring{Proof of \Cref{lem.ces.curvature}}{Proof of the CES curvature bound}}\label{sec.appendix.proof.ces.curvature}
Let us omit the index $i$. By \eqref{eq.ces.demand}, the expenditure share of good $j$ is
\begin{eqalign}{}
    \gamma_j&=\frac{p_jx_j(\p)}{w}
    =\frac{a_j^\sigma p_j^{1-\sigma}}{\smallsum_{k\in[n]}a_k^\sigma p_k^{1-\sigma}}.
\end{eqalign}
Since $\log\gamma_j=\sigma\log a_j+(1-\sigma)(\log p_j-e(\p))$ and $\nabla_{\log\p}e=\bgamma$, we have
\begin{eqalign}{}
    \nabla_{\log\p}\gamma_j
    &=\gamma_j\nabla_{\log\p}\log\gamma_j=(1-\sigma)\gamma_j(\1_j-\bgamma),\\
    \bG&\underset{\eqref{eq.individual.expenditure.hessian}}{=}\nabla_{\log\p}\bgamma
    =(1-\sigma)(\bGamma-\bgamma\bgamma^\top).
\end{eqalign}
Thus, $\bOmega=\bG-\bGamma+\bgamma\bgamma^\top=-\sigma(\bGamma-\bgamma\bgamma^\top)$.
Let $\h=\bP^\inv\b$. By \eqref{eq.individual.slutsky},
\begin{eqalign}{eq.ces.slutsky}
    -\bS[\b,\b]&=-\bOmega[\h,\h]=\sigma\big(\|\h\|_{\bGamma}^2-\inner{\bgamma}{\h}^2\big).
\end{eqalign}
Holding $\b$ fixed, we have $h_j=b_j/p_j$ and $\nabla_{\log\p}h_j=-h_j\1_j$. Hence,
\begin{eqalign}{}
    \nabla_{\log\p}\|\h\|_{\bGamma}^2
    &=\smallsum_{j\in[n]}\left(h_j^2\nabla_{\log\p}\gamma_j+2\gamma_jh_j\nabla_{\log\p}h_j\right)\\
    &=\smallsum_{j\in[n]}\gamma_jh_j^2\big((1-\sigma)(\1_j-\bgamma)-2\1_j\big)\\
    &=-(1+\sigma)\bGamma\diag(\h)\h-(1-\sigma)\|\h\|_{\bGamma}^2\bgamma.
\end{eqalign}
For $\inner{\x(\p)}{\b}=0$, we have $\inner{\bgamma}{\h}=\tfrac1w\inner{\x(\p)}{\b}=0$.
Thus, the derivative of $\inner{\bgamma}{\h}^2$ vanishes at $\p$. Differentiating \eqref{eq.ces.slutsky}, we obtain
\begin{eqalign}{eq.ces.slutsky.gradient}
    \nabla_{\log\p}\big(\bS[\b,\b]\big)
    &=-\sigma\nabla_{\log\p}\|\h\|_{\bGamma}^2\\
    &=\sigma(1+\sigma)\bGamma\diag(\h)\h-(1-\sigma)\bS[\b,\b]\bgamma.
\end{eqalign}
Since $\bgamma\in\Delta_n$, we have $\|\bgamma\|\le1$ and
\begin{eqalign}{}
    \|\sigma\bGamma\diag(\h)\h\|
    &\le\sigma\smallsum_{j\in[n]}\gamma_jh_j^2
    =\sigma\|\h\|_{\bGamma}^2=-\bS[\b,\b].
\end{eqalign}
For $r<0$, we have $0<\sigma<1$. By the triangle inequality in \eqref{eq.ces.slutsky.gradient},
\begin{eqalign}{}
    \left\|\nabla_{\log\p}\big(\bS[\b,\b]\big)\right\|
    &\le-\big((1+\sigma)+(1-\sigma)\big)\bS[\b,\b]=-2\bS[\b,\b].
\end{eqalign}
For $0<r<1$, we have $\sigma>1$. The first term in \eqref{eq.ces.slutsky.gradient} is componentwise nonnegative and the second is componentwise nonpositive. Thus,
\begin{eqalign}{}
    \left\|\nabla_{\log\p}\big(\bS[\b,\b]\big)\right\|^2
    &\le\big((1+\sigma)^2+(\sigma-1)^2\big)\bS[\b,\b]^2
    =2(1+\sigma^2)\bS[\b,\b]^2.
\end{eqalign}
Hence, \eqref{eq.slutsky.scalar} holds with $L$ given in \eqref{eq.ces.curvature}.
Since $L\ge2$ in both cases, \Cref{thm.method0.elasticity.curvature} gives $c_{v_*}=L+2\sqrt L$.
\myqed

\subsection{\texorpdfstring{Proof of \Cref{lem.ces.preference.cone}}{Proof of the CES preference cone lemma}}\label{sec.appendix.proof.ces.preference.cone}
\myparagraph{The preference cone and its dual.}
Let us omit the index $i$.
By \eqref{eq.correspondence.preference.cone}, we have $[\x;\theta]\in\cU$ if and only if $\x\ge\zero$ and $0\le\theta\le u(\x)$.
Since $t\mapsto t^r$ is increasing, $\theta\le u(\x)$ is equivalent to $\theta^r\le\smallsum_{j\in[n]}a_jx_j^r$.
For any $[\p;-\lambda]\in\cU_*$, by definition (cf. \eqref{eq.correspondence.preference.cone}), taking $\theta=0$  gives $\p\ge\zero$.
For $\theta>0$, by homogeneity of $u$, we have
\begin{eqalign}{}
    \theta\le u(\x)&\quad\Longleftrightarrow\quad u(\tfrac{\x}{\theta})\ge1,\\
    \inner{\p}{\x}-\lambda\theta\ge0&\quad\Longleftrightarrow\quad
    \lambda\le\inner{\p}{\tfrac{\x}{\theta}}.
\end{eqalign}
Thus, for $\p\ge\zero$,
\begin{eqalign}{}
    [\p;-\lambda]\in\cU_*&\quad\Longleftrightarrow\quad
    \lambda\le\inf_{\x\ge\zero,\,u(\x)\ge1}\inner{\p}{\x}
    \underset{\eqref{eq.individual.log.unit.expenditure}}{=}\exp(e(\p)).
\end{eqalign}
For $\p>\zero$, substituting \eqref{eq.ces.demand} gives the stated form of $\cU_*$.
If $p_j=0$ for some $j$, the bundle $\x=a_j^{-1/r}\1_j$ satisfies $u(\x)=1$ and $\inner{\p}{\x}=0$. Thus, $\exp(e(\p))=0$.

\myparagraph{The barrier function.}
For $\x>\zero$ and $\theta>0$, we have
\begin{eqalign}{}
    s(\x,\theta)&=\theta^{1-r}\big(u(\x)^r-\theta^r\big)>0
    \quad\Longleftrightarrow\quad \theta<u(\x).
\end{eqalign}
Fix a direction $(\h,k)$ and let $b_j:=\tfrac{h_j}{x_j}$ and $c:=\tfrac{k}{\theta}$. Along this direction, we have
\begin{eqalign}{}
    s(\x+t\h,\theta+tk)&=\smallsum_{j\in[n]}g_j(t)-(\theta+tk),\\
    g_j(t)&:=a_j(x_j+th_j)^r(\theta+tk)^{1-r}
    =g_j(0)(1+tb_j)^r(1+tc)^{1-r}.
\end{eqalign}
Differentiating with respect to $t$, we obtain
\begin{eqalign}{}
    g_j'(t)&=g_j(t)\left(\frac{rb_j}{1+tb_j}+\frac{(1-r)c}{1+tc}\right),\\
    g_j''(t)&=g_j(t)\left[\left(\frac{rb_j}{1+tb_j}+\frac{(1-r)c}{1+tc}\right)^2
        -\frac{rb_j^2}{(1+tb_j)^2}-\frac{(1-r)c^2}{(1+tc)^2}\right]\\
    &=-r(1-r)g_j(t)\left(\frac{b_j}{1+tb_j}-\frac{c}{1+tc}\right)^2\\
    &=-r(1-r)g_j(0)(b_j-c)^2(1+tb_j)^{r-2}(1+tc)^{-1-r}.
\end{eqalign}
Evaluating the last expression and its derivative at $t=0$, we notice that
\begin{eqalign}{}
    g_j''(0)&=-r(1-r)g_j(0)(b_j-c)^2\le0,\\
    g_j'''(0)&=g_j''(0)\big((r-2)b_j-(1+r)c\big).
\end{eqalign}
Thus, $s$ is concave. If $|h_j|\le x_j$ for all $j$ and $|k|\le\theta$, then $|b_j|,|c|\le1$ and
\begin{eqalign}{}
    |g_j'''(0)|&\le-g_j''(0)\big((2-r)|b_j|+(1+r)|c|\big)\le-3g_j''(0).
\end{eqalign}
Since $\theta+tk$ is affine in $t$, the second and third derivatives of $s$ along $(\h,k)$ satisfy
\begin{eqalign}{}
    |s'''(0)|&=\left|\smallsum_{j\in[n]}g_j'''(0)\right|
    \le\smallsum_{j\in[n]}|g_j'''(0)|
    \le-3\smallsum_{j\in[n]}g_j''(0)=-3s''(0).
\end{eqalign}
Hence, $s$ is $1$-compatible with the logarithmic barrier for the nonnegative orthant.
By \citet[Theorem~5.4.4]{nesterovLecturesConvexOptimization2018}, $U$ in \eqref{eq.ces.preference.barrier} is a self-concordant barrier for $\cU$.
Finally, since $s(\alpha\x,\alpha\theta)=\alpha s(\x,\theta)$ for every $\alpha>0$, we have
\begin{eqalign}{}
    U(\alpha\x,\alpha\theta)
    &=-\log(\alpha s(\x,\theta))-\log(\alpha\theta)-\smallsum_{j\in[n]}\log(\alpha x_j)\\
    &=U(\x,\theta)-(n+2)\log\alpha.
\end{eqalign}
This completes the proof.
\myqed

\subsection{\texorpdfstring{Proof of \Cref{cor.comparison.relative.accuracy}}{Proof of the stopping tolerances for relative accuracy}}\label{sec.appendix.proof.comparison.relative.accuracy}
\myparagraph{For \Cref{alg.method0.short.step},} the choice $\epsilon=\tfrac{4\omega\varepsilon\beta}{9\vartheta_\Phi}$ ensures $\mu\vartheta_\Phi\le\tfrac49\omega\varepsilon$ at termination.
By \eqref{eq.method0.recovery.individual.complementarity} and $M=(n-d)+md\le\vartheta_\Phi$, we have
\begin{eqalign}{}
    0\le\inner{\p_i}{\x_i}-w_i
    &\le\tfrac{9\mu M}{8m}\le\tfrac{\omega\varepsilon}{2m}\le\varepsilon w_i,\qquad i\in[m].
\end{eqalign}
By \eqref{eq.method0.recovery.individual.positive}, $\x_i\ge\x_i(\p_i)$, so monotonicity gives $u_i(\x_i)\ge u_i(\x_i(\p_i))$.
Finally, $\beta\le\tfrac98\vartheta_\Phi$ by \eqref{eq.method0.cutoff}.
Thus, \eqref{eq.method0.recovery.production.complementarity} gives $0\le\inner{\delta(\z)}{\zeta(\q)}\le\mu\beta\le\tfrac12\omega\varepsilon\le\varepsilon$.

\myparagraph{For \Cref{alg.method2.primal.dual},} the final iterate lies in $\cQ(\mu,Q)$ and $Q\le\tfrac14$.
By \Cref{lem.ces.preference.cone} and \eqref{eq.method2.product.cone}, the barrier $U_i+E$ is logarithmically homogeneous with parameter $(n+2)+3=n+5$.
Hence, for every $i\in[m]$, we have
\begin{eqalign}{}
    -\inner{\v_i}{\nabla_{\v_i}K(\v)}
    &=\inner{\v_i}{\nabla_{\v_i}^2K(\v)\v_i}
    =\|\v_i\|_{\nabla_{\v_i}^2K(\v)}^2=n+5.
\end{eqalign}
Since $\nabla^2K(\v)$ is block diagonal, by the definition of $\cQ(\mu,Q)$,
\begin{eqalign}{}
    \|\h_i+\mu\nabla_{\v_i}K(\v)\|_{[\nabla_{\v_i}^2K(\v)]^\inv}
    &\le\|\h+\mu\nabla K(\v)\|_{[\nabla^2K(\v)]^\inv}\le\mu Q.
\end{eqalign}
Thus, it follows that
\begin{eqalign}{}
    \left|\inner{\v_i}{\h_i}-\mu(n+5)\right|
    &=\left|\inner{\v_i}{\h_i+\mu\nabla_{\v_i}K(\v)}\right|\\
    &\le\|\v_i\|_{\nabla_{\v_i}^2K(\v)}
    \|\h_i+\mu\nabla_{\v_i}K(\v)\|_{[\nabla_{\v_i}^2K(\v)]^\inv}\\
    &\le\mu Q\sqrt{n+5}\le\tfrac14\mu(n+5).
\end{eqalign}
Hence $\tfrac34\mu(n+5)\le\inner{\v_i}{\h_i}\le\tfrac54\mu(n+5)$ for every $i\in[m]$.
Summing up,
\begin{eqalign}{}
    \tfrac34m\mu(n+5)\le\inner{\v}{\h}\le\epsilon.
\end{eqalign}
Using the upper bound and $w_i\ge\tfrac{\omega}{m}$, we obtain
\begin{eqalign}{}
    \tfrac{\inner{\v_i}{\h_i}}{w_i}
    &\le\tfrac{5\mu(n+5)}{4w_i}\le\tfrac{5\epsilon}{3mw_i}
    \le\tfrac{5\epsilon}{3\omega}=\tfrac{\varepsilon^2}{2(1+\varepsilon)}.
\end{eqalign}
Dividing \eqref{eq.method2.budget.contribution} in \Cref{rem.method2.individual.bounds} by $w_i$ and using the above bound, we obtain
\begin{eqalign}{}
    \tfrac{\left|\inner{\p_i}{\x_i}-w_i\right|}{w_i}
    &\le\tfrac{\inner{\v_i}{\h_i}}{w_i}
    +\sqrt{\left(\tfrac{\inner{\v_i}{\h_i}}{w_i}\right)^2+\tfrac{2\inner{\v_i}{\h_i}}{w_i}}\\
    &\le\tfrac{\varepsilon^2}{2(1+\varepsilon)}
    +\tfrac{\varepsilon(2+\varepsilon)}{2(1+\varepsilon)}=\varepsilon.
\end{eqalign}
The utility bound follows from \Cref{rem.method2.individual.bounds} since
\begin{eqalign}{}
    \sqrt{\tfrac{2\inner{\v_{i,E}}{\h_{i,E}}}{w_i}}
    &\le\sqrt{\tfrac{2\inner{\v_i}{\h_i}}{w_i}}
    \le\tfrac{\varepsilon}{\sqrt{1+\varepsilon}}\le\varepsilon.
\end{eqalign}
Finally, by \eqref{eq.method2.primal.dual.feasible.abs}, $0\le\inner{\delta(\z)}{\zeta(\q)}=\inner{\v_0}{\h_0}\le\inner{\v}{\h}\le\epsilon\le\varepsilon$.
\myqed
\section{Computing the Newton systems for \Cref{alg.method2.primal.dual}}\label{sec.correspondence.newton}
We now discuss the computations of the Newton systems.
At the current iterate, define
\begin{eqalign}{}
    \bW&:=\mu\nabla^2K(\v).
\end{eqalign}
The complete Newton system \eqref{eq.method2.newton.system} is
\begin{eqalign}{}
    \begin{bmatrix}
        \zero     & \bA   & \zero \\
        -\bA^\top & \zero & -\bI  \\
        \zero     & \bW   & \bI
    \end{bmatrix}
    \begin{bmatrix}\Delta\bomega\\\Delta\v\\\Delta\h\end{bmatrix}
    &=\begin{bmatrix}\zero\\\zero\\-\h-\mu\nabla K(\v)\end{bmatrix}.
\end{eqalign}
The last block of equations is equivalent to
\begin{eqalign}{eq.method2.newton.slack.recovery}
    \Delta\h&=-\h-\mu\nabla K(\v)-\bW\Delta\v
\end{eqalign}
Eliminating $\Delta\h$, we have the augmented system:
\begin{eqalign}{}
    \bN\begin{bmatrix}\Delta\bomega\\\Delta\v\end{bmatrix}&=\begin{bmatrix}\r_p\\\r_d\end{bmatrix}.
\end{eqalign}
where \begin{eqalign}{}
    \bN&:=\begin{bmatrix}\zero&\bA\\-\bA^\top&\bW\end{bmatrix},\qquad \r_p:=\zero,\qquad \r_d:=-\h-\mu\nabla K(\v).
\end{eqalign}
Since $\bA$ has full row rank and $\bW\succ\zero$, the linear operator $\bN$ is nonsingular \citep{benziNumericalSolutionSaddle2005}.
One application of $\bN^\inv$ determines $[\Delta\bomega;\Delta\v]$, after which \eqref{eq.method2.newton.slack.recovery} recovers $\Delta\h$.

\subsection{Decomposing the inverse operators}\label{sec.method2.inverse.newton}
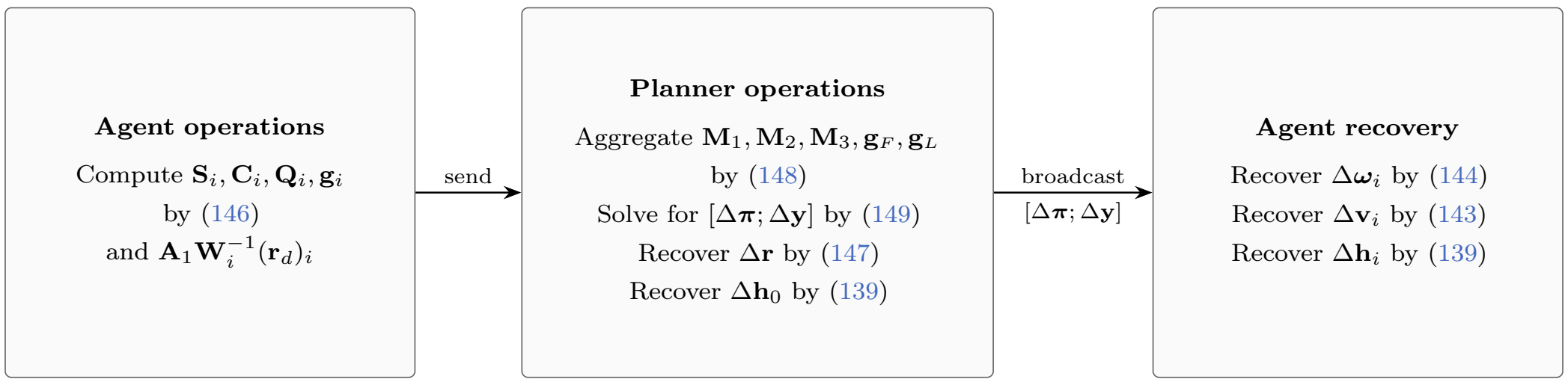
\begin{figure}[!htbp]
    \centering
    \resizebox{0.95\linewidth}{!}{%
\begin{tikzpicture}[
    operation/.style={draw=black!60,fill=black!2,rounded corners=2pt,align=center,inner xsep=5pt,inner ysep=6pt,minimum height=4.2cm},
    flow/.style={-{Stealth[length=2mm]},semithick}
    ]
    \node[operation,text width=4.3cm] (agents) {
        \textbf{Agent operations}\\[6pt]
        Compute $\bS_i,\bC_i,\bQ_i,\g_i$\\[3pt]
        by \eqref{eq.method2.agent.information}\\[3pt]
        and $\bA_1\bW_i^{-1}(\r_d)_i$
    };
    \node[operation,text width=5cm,right=1.2cm of agents] (planner) {
        \textbf{Planner operations}\\[6pt]
        Aggregate $\bM_1,\bM_2,\bM_3,\g_{\subf},\g_{\subl}$\\[3pt]
        by \eqref{eq.method2.planner.aggregation}\\[3pt]
        Solve for $[\Delta\bpi;\Delta\y]$ by \eqref{eq.correspondence.condensed.newton.system}\\[3pt]
        Recover $\Delta\r$ by \eqref{eq.method2.production.direction.recovery}\\[3pt]
        Recover $\Delta\h_0$ by \eqref{eq.method2.newton.slack.recovery}
    };
    \node[operation,text width=4.3cm,right=1.8cm of planner] (recovery) {
        \textbf{Agent recovery}\\[6pt]
        Recover $\Delta\bomega_i$ by \eqref{eq.method2.agent.multiplier.recovery}\\[3pt]
        Recover $\Delta\v_i$ by \eqref{eq.method2.agent.primal.recovery}\\[3pt]
        Recover $\Delta\h_i$ by \eqref{eq.method2.newton.slack.recovery}
    };
    \draw[flow] (agents.east) -- node[above,font=\scriptsize] {send} (planner.west);
    \draw[flow] (planner.east) -- node[above,font=\scriptsize] {broadcast} node[below,font=\scriptsize] {$[\Delta\bpi;\Delta\y]$} (recovery.west);
\end{tikzpicture}%
    }
    \caption{Agent and planner operations for one Newton step.}
    \label{fig.method2.agent.planner}
\end{figure}

The key operation here involves the inverse operator $\bN^\inv$.
Specifically, each application of $\bN^\inv$ is equivalent to solving the following system:
\begin{eqalign}{eq.method2.equality.newton.system}
    \bA\Delta\v&=\r_p,\qquad -\bA^\top\Delta\bomega+\bW\Delta\v=\r_d.
\end{eqalign}
We will take advantage of the block structure to solve the system.
Since $\v \in \cK$ and $\cK$ is a product cone (cf. \eqref{eq.method2.lifted.coordinates}), the barrier is separable in \eqref{eq.method2.product.cone} and the Hessian is block diagonal:
\begingroup
\begin{eqalign}{}
    \bW&=\operatorname{diag}(\bW_0,\bW_1,\ldots,\bW_m), \\
    \bW_0 &:=\mu\nabla^2B(\v_0),
    \quad \bW_i:=\mu\begin{bmatrix}\nabla^2U_i(\s_i,\y_i,\theta_i)&\zero\\\zero&\nabla^2E(\eta_i,\xi_i,\ell_i)\end{bmatrix},~ i\in[m].
\end{eqalign}
We could further partition $\bW_0$ by private and public goods:
\begin{eqalign}{}
    \bW_0&=\begin{bmatrix}\bW_{\subf\subf}&\bW_{\subf\subl}\\\bW_{\subf\subl}^\top&\bW_{\subl\subl}\end{bmatrix},\\
    \bW_{\subf\subf}&:=\mu\nabla_{\r\r}^2B(\r,\y),\qquad \bW_{\subf\subl}:=\mu\nabla_{\r\y}^2B(\r,\y),\qquad \bW_{\subl\subl}:=\mu\nabla_{\y\y}^2B(\r,\y).
\end{eqalign}
\endgroup
Again, as we write $\v = [\v_0;\v_1;\ldots;\v_m]$, and $\bomega = [\bomega_0;\bomega_1;\ldots;\bomega_m]$, the system can be decomposed into agent-wise equations and collective equations about the balance between production and public sides. Using the same ordering, partition the right-hand sides $[\r_p;\r_d]$:
\begin{eqalign}{}
    \r_p&=[(\r_p)_{0};(\r_p)_{1};\ldots;(\r_p)_{m}],\qquad (\r_p)_{0}\in\real^{n-d},\quad (\r_p)_{i}\in\real^{d+2},\\
    \r_d&=[(\r_d)_{0};(\r_d)_{1};\ldots;(\r_d)_{m}],\qquad (\r_d)_{0}=[(\r_d)_{\subf};(\r_d)_{\subl}]\in\real^{n-d}\times\real^d,\quad (\r_d)_{i}\in\real^{n+4}.
\end{eqalign}
All blocks of $\r_p$ are zero because the algorithm preserves primal affine feasibility.
Also note that $\Delta\v_0=[\Delta\r;\Delta\y]$ and $\Delta\bomega_0=\Delta\bpi$.
Define the operator that selects $\Delta \y$ from $\Delta\v_0$:
\begin{eqalign}{}
    \bT&:=\begin{bmatrix}\bI_d\\\zero_{2\times d}\end{bmatrix},\qquad \bD_0\Delta\v_0=\bT\Delta\y.
\end{eqalign}
Now recall that the data $\bA$ has the following angular structure, cf. \eqref{eq.method2.constraint.matrix}:
\begingroup
\small
\begin{eqalign}{}
    \bA = \begin{bmatrix}
        \bA_0  & \bA_1  & \cdots & \bA_1  \\
        \bD_0  & \bD_1  & \cdots & \zero  \\
        \vdots & \vdots & \ddots & \vdots \\
        \bD_0  & \zero  & \cdots & \bD_1
    \end{bmatrix}
\end{eqalign}
\endgroup
The system \eqref{eq.method2.equality.newton.system} consists of agent-wise and collective equations; that is, we have individually,
\begin{eqalign}{eq.method2.agent.newton.system}
    \forall i \in [m], \quad  \bW_i\Delta\v_i-\bA_1^\top\Delta\bpi-\bD_1^\top\Delta\bomega_i&=(\r_d)_{i},\\
    \bD_1\Delta\v_i+\bT\Delta\y&=(\r_p)_{i}.
\end{eqalign}
and collectively, we obtain,
\begin{eqalign}{eq.method2.production.newton.system}
    -\Delta\r+\smallsum_i\bA_1\Delta\v_i&=(\r_p)_{0},\\
    \bW_{\subf\subf}\Delta\r+\bW_{\subf\subl}\Delta\y+\Delta\bpi&=(\r_d)_{\subf},\\
    \bW_{\subf\subl}^\top\Delta\r+\bW_{\subl\subl}\Delta\y-\smallsum_i\bT^\top\Delta\bomega_i&=(\r_d)_{\subl}.
\end{eqalign}
The strategy is to apply block elimination to solve the reduced system in the dimension of $n$ containing only $[\Delta\bpi;\Delta\y]$, the direction of ``shared'' variables.
This procedure follows the ``agent-planner'' pattern as in the dual algorithm.
\Cref{fig.method2.agent.planner} summarizes these three major steps.
We now explain the details in order.
\myparagraph{Agent-level operations.}
The first equation of \eqref{eq.method2.agent.newton.system} implies
\begin{eqalign}{eq.method2.agent.primal.recovery}
    \Delta\v_i&=\bW_i^{-1}\left((\r_d)_{i}+\bA_1^\top\Delta\bpi+\bD_1^\top\Delta\bomega_i\right).
\end{eqalign}
Substituting \eqref{eq.method2.agent.primal.recovery} into the second equation of \eqref{eq.method2.agent.newton.system} and collecting terms yields
\begin{eqalign}{}
    \bD_1\bW_i^{-1}((\r_d)_{i}+\bA_1^\top\Delta\bpi+\bD_1^\top\Delta\bomega_i)+\bT\Delta\y&=(\r_p)_{i},\\
    \underbrace{\bD_1\bW_i^{-1}\bD_1^\top}_{\bS_i}\Delta\bomega_i+\underbrace{\bD_1\bW_i^{-1}\bA_1^\top}_{\bC_i^\top}\Delta\bpi+\bT\Delta\y&=\underbrace{(\r_p)_{i}-\bD_1\bW_i^{-1}(\r_d)_{i}}_{\g_i}.
\end{eqalign}
The matrix $\bS_i\in\real^{(d+2)\times(d+2)}$ is positive definite because $\bD_1$ has full row rank, so
\begin{eqalign}{eq.method2.agent.multiplier.recovery}
    \Delta\bomega_i&=\bS_i^{-1}(\g_i-\bC_i^\top\Delta\bpi-\bT\Delta\y).
\end{eqalign}
Multiplying \eqref{eq.method2.agent.primal.recovery} by $\bA_1$ and substituting \eqref{eq.method2.agent.multiplier.recovery} gives the two contributions needed in the collective equations:
\begin{eqalign}{eq.method2.agent.balance.contribution}
    \bA_1\Delta\v_i&=\bA_1\bW_i^{-1}(\r_d)_{i}+\underbrace{\bA_1\bW_i^{-1}\bA_1^\top}_{\bQ_i}\Delta\bpi+\underbrace{\bA_1\bW_i^{-1}\bD_1^\top}_{\bC_i}\Delta\bomega_i\\
    &=\bA_1\bW_i^{-1}(\r_d)_{i}+\bQ_i\Delta\bpi+\bC_i\bS_i^{-1}(\g_i-\bC_i^\top\Delta\bpi-\bT\Delta\y)\\
    &=\bA_1\bW_i^{-1}(\r_d)_{i}+\bC_i\bS_i^{-1}\g_i+(\bQ_i-\bC_i\bS_i^{-1}\bC_i^\top)\Delta\bpi-\bC_i\bS_i^{-1}\bT\Delta\y,\\
    \bT^\top\Delta\bomega_i&=\bT^\top\bS_i^{-1}(\g_i-\bC_i^\top\Delta\bpi-\bT\Delta\y)\\
    &=\bT^\top\bS_i^{-1}\g_i-\bT^\top\bS_i^{-1}\bC_i^\top\Delta\bpi-\bT^\top\bS_i^{-1}\bT\Delta\y.
\end{eqalign}
Thus, each agent computes the following information:
\begin{eqalign}{eq.method2.agent.information}
    \bS_i&=\bD_1\bW_i^{-1}\bD_1^\top,\qquad \bC_i=\bA_1\bW_i^{-1}\bD_1^\top,\qquad \bQ_i=\bA_1\bW_i^{-1}\bA_1^\top,\\
    \g_i&=(\r_p)_{i}-\bD_1\bW_i^{-1}(\r_d)_{i}.
\end{eqalign}

\myparagraph{The collective operations.}
The second equation of \eqref{eq.method2.production.newton.system} determines the private production direction:
\begin{eqalign}{eq.method2.production.direction.recovery}
    \Delta\r&=\bW_{\subf\subf}^{-1}((\r_d)_{\subf}-\Delta\bpi-\bW_{\subf\subl}\Delta\y).
\end{eqalign}
Substituting \eqref{eq.method2.production.direction.recovery} and \eqref{eq.method2.agent.balance.contribution} into the first and third equations of \eqref{eq.method2.production.newton.system} yields
\begin{eqalign}{}
    &-\bW_{\subf\subf}^{-1}((\r_d)_{\subf}-\Delta\bpi-\bW_{\subf\subl}\Delta\y)\\
    &\quad+\sum_i\left[\bA_1\bW_i^{-1}(\r_d)_{i}+\bC_i\bS_i^{-1}\g_i+(\bQ_i-\bC_i\bS_i^{-1}\bC_i^\top)\Delta\bpi-\bC_i\bS_i^{-1}\bT\Delta\y\right]=(\r_p)_{0},\\
    &\bW_{\subf\subl}^\top\bW_{\subf\subf}^{-1}((\r_d)_{\subf}-\Delta\bpi-\bW_{\subf\subl}\Delta\y)+\bW_{\subl\subl}\Delta\y\\
    &\quad-\sum_i\left[\bT^\top\bS_i^{-1}\g_i-\bT^\top\bS_i^{-1}\bC_i^\top\Delta\bpi-\bT^\top\bS_i^{-1}\bT\Delta\y\right]=(\r_d)_{\subl}.
\end{eqalign}
Collecting the coefficients of $[\Delta\bpi;\Delta\y]$ in the first equation gives
\begin{eqalign}{}
    &\Bigl(\bW_{\subf\subf}^{-1}+\underbrace{\sum_i(\bQ_i-\bC_i\bS_i^{-1}\bC_i^\top)}_{\bM_1}\Bigr)\Delta\bpi+\Bigl(\bW_{\subf\subf}^{-1}\bW_{\subf\subl}\underbrace{-\sum_i\bC_i\bS_i^{-1}\bT}_{\bM_2}\Bigr)\Delta\y\\
    &\qquad=\underbrace{(\r_p)_{0}+\bW_{\subf\subf}^{-1}(\r_d)_{\subf}-\sum_i(\bA_1\bW_i^{-1}(\r_d)_{i}+\bC_i\bS_i^{-1}\g_i)}_{\g_{\subf}}.
\end{eqalign}
Collecting terms in the second equation similarly yields
\begin{eqalign}{}
    &\Bigl(-\bW_{\subf\subl}^\top\bW_{\subf\subf}^{-1}+\underbrace{\sum_i\bT^\top\bS_i^{-1}\bC_i^\top}_{-\bM_2^\top}\Bigr)\Delta\bpi+\Bigl(\bW_{\subl\subl}-\bW_{\subf\subl}^\top\bW_{\subf\subf}^{-1}\bW_{\subf\subl}+\underbrace{\sum_i\bT^\top\bS_i^{-1}\bT}_{\bM_3}\Bigr)\Delta\y\\
    &\qquad=\underbrace{(\r_d)_{\subl}-\bW_{\subf\subl}^\top\bW_{\subf\subf}^{-1}(\r_d)_{\subf}+\sum_i\bT^\top\bS_i^{-1}\g_i}_{\g_{\subl}}.
\end{eqalign}
Thus, the planner aggregates these contributions as
\begin{eqalign}{eq.method2.planner.aggregation}
    \bM_1&=\sum_i(\bQ_i-\bC_i\bS_i^{-1}\bC_i^\top),\qquad \bM_2=-\sum_i\bC_i\bS_i^{-1}\bT,\qquad \bM_3=\sum_i\bT^\top\bS_i^{-1}\bT,\\
    \g_{\subf}&=(\r_p)_{0}+\bW_{\subf\subf}^{-1}(\r_d)_{\subf}-\sum_i\left(\bA_1\bW_i^{-1}(\r_d)_{i}+\bC_i\bS_i^{-1}\g_i\right),\\
    \g_{\subl}&=(\r_d)_{\subl}-\bW_{\subf\subl}^\top\bW_{\subf\subf}^{-1}(\r_d)_{\subf}+\sum_i\bT^\top\bS_i^{-1}\g_i.
\end{eqalign}
With these blocks and right-hand sides, the collective equations become
\begin{eqalign}{}
    (\bW_{\subf\subf}^{-1}+\bM_1)\Delta\bpi+(\bW_{\subf\subf}^{-1}\bW_{\subf\subl}+\bM_2)\Delta\y&=\g_{\subf},\\
    (-\bW_{\subf\subl}^\top\bW_{\subf\subf}^{-1}-\bM_2^\top)\Delta\bpi+(\bW_{\subl\subl}-\bW_{\subf\subl}^\top\bW_{\subf\subf}^{-1}\bW_{\subf\subl}+\bM_3)\Delta\y&=\g_{\subl}.
\end{eqalign}
Multiplying the first equation by $-1$ gives a symmetric system with coefficient matrix
\begin{eqalign}{}
    \bM&:=\begin{bmatrix}
        -\bW_{\subf\subf}^{-1}-\bM_1                           & -\bW_{\subf\subf}^{-1}\bW_{\subf\subl}-\bM_2                                      \\
        -\bW_{\subf\subl}^\top\bW_{\subf\subf}^{-1}-\bM_2^\top & \bW_{\subl\subl}-\bW_{\subf\subl}^\top\bW_{\subf\subf}^{-1}\bW_{\subf\subl}+\bM_3
    \end{bmatrix}.
\end{eqalign}
The planner therefore solves
\begin{eqalign}{eq.correspondence.condensed.newton.system}
    \bM\begin{bmatrix}\Delta\bpi\\\Delta\y\end{bmatrix}&=\begin{bmatrix}-\g_{\subf}\\\g_{\subl}\end{bmatrix}.
\end{eqalign}
This system has dimension $(n-d)+d=n$, independent of the number of agents.
The symmetric matrix $\bM$ is invertible by the Schur complement criterion, since $\bM_1,\bM_3\succeq0$ make its upper-left block negative definite and its lower-right block positive definite. Finally, the planner recovers $\Delta\r$ from \eqref{eq.method2.production.direction.recovery} and broadcasts $[\Delta\bpi;\Delta\y]$ to the agents.

\myparagraph{Recovery.}
Each agent independently recovers $\Delta\bomega_i$ from \eqref{eq.method2.agent.multiplier.recovery} and then $\Delta\v_i$ from \eqref{eq.method2.agent.primal.recovery}.
Together, these directions form the solution $[\Delta\bomega;\Delta\v]$ of \eqref{eq.method2.equality.newton.system}.
Each agent and the planner then recover their slack directions using \eqref{eq.method2.newton.slack.recovery}.
In summary, given the barrier gradients and Hessians, one Newton step requires the following operations.
\begin{itemize}
    \item Each agent $i$ factors $\bW_i\in\real^{(n+4)\times(n+4)}$ and $\bS_i\in\real^{(d+2)\times(d+2)}$ and forms its matrix and vector contributions to \eqref{eq.method2.planner.aggregation}, at a cost of $\cO(n^3)$ operations.
          Once the planner returns $[\Delta\bpi;\Delta\y]$, agent $i$ reuses its factors to recover $\Delta\bomega_i$ and $\Delta\v_i$ and computes $\Delta\h_i$ from \eqref{eq.method2.newton.slack.recovery}, in $\cO(n^2)$ further operations.
    \item The planner uses $\cO(mn^2)$ operations to sum the agents' contributions in \eqref{eq.method2.planner.aggregation}.
          In $\cO(n^3)$ further operations it factors $\bW_{\subf\subf}\in\real^{(n-d)\times(n-d)}$, forms and factors $\bM\in\real^{n\times n}$, solves for $[\Delta\bpi;\Delta\y]$, and recovers $\Delta\r$ and $\Delta\h_0$.
\end{itemize}
The total is $\cO(mn^3)$ arithmetic operations per Newton step, compared with $\cO(m^3n^3)$ for a dense factorization of the original Newton system.
\space

\end{document}